\documentclass[11pt]{article}
\usepackage[a4paper,margin=28mm,headheight=14pt]{geometry}
\usepackage[T1]{fontenc}
\usepackage{lmodern,amsmath,amssymb,amsthm,mathtools,microtype,booktabs,tabularx,array,enumitem,xcolor}
\usepackage{tikz}
\usetikzlibrary{arrows.meta,positioning,calc,decorations.pathreplacing,fit,backgrounds,shapes.geometric,patterns}
\usepackage{pgfplots}
\pgfplotsset{compat=1.18}
\usepackage[font=small,labelfont=bf,labelsep=period,skip=6pt]{caption}

\definecolor{ink}{HTML}{173D55}
\definecolor{inklight}{HTML}{EBF3F7}
\definecolor{accent}{HTML}{B45309}
\definecolor{accentlight}{HTML}{FEF3E7}
\definecolor{sage}{HTML}{246148}
\definecolor{sagelight}{HTML}{EAF5EF}
\definecolor{slate}{HTML}{526575}
\definecolor{slatelight}{HTML}{F4F6F8}

\usepackage[colorlinks=true,allcolors=ink]{hyperref}
\hypersetup{
  pdftitle={Universal rotational invariance of three-dimensional spin models},
  pdfauthor={Zhongpu Qiu},
  pdfsubject={Mathematical physics, 16 December 2026}
}

\newtheorem{theorem}{Theorem}[section]
\newtheorem{lemma}[theorem]{Lemma}
\newtheorem{proposition}[theorem]{Proposition}
\newtheorem{corollary}[theorem]{Corollary}
\theoremstyle{definition}
\newtheorem{remark}[theorem]{Remark}

\newcommand{\R}{\mathbb R}
\newcommand{\Z}{\mathbb Z}

\newcommand{\E}{\mathbb E}
\newcommand{\PP}{\mathbb P}
\newcommand{\cH}{\mathcal H}
\newcommand{\dd}{\,\mathrm d}
\newcommand{\supp}{\operatorname{supp}}

\newcommand{\diag}{\operatorname{diag}}
\newcommand{\one}{\mathbf 1}
\newcommand{\OO}{\mathrm O}
\newcommand{\ip}[2]{\langle #1,#2\rangle}
\DeclareMathOperator{\Var}{Var}
\DeclareMathOperator{\Cov}{Cov}

\setlist{leftmargin=*,itemsep=2pt,topsep=4pt}

\newcommand{\panel}[1]{{\footnotesize\bfseries\color{ink}#1}\par\smallskip}
\tikzset{
  every picture/.append style={font=\footnotesize, >=Stealth},
  lbl/.style={font=\footnotesize},
  slbl/.style={font=\scriptsize},
}

\title{\color{ink}\textbf{Universal rotational invariance of three-dimensional spin models}}
\author{Zhongpu Qiu\thanks{Beijing Normal University, Beijing, China; and Shanghai Artificial Intelligence Laboratory, Shanghai, China. Email: \texttt{slszqzp@outlook.com}}}
\date{16 December 2026}

\begin{document}
\maketitle

\begin{abstract}
A spin model on the cubic lattice $\Z^3$ has only cubic symmetry, yet its large-scale behaviour is expected to be invariant under all rotations. We prove this for a broad class of three-dimensional ferromagnets, for correlation functions of every order. The core result is a statement about continuum limits. A stationary random field on $\R^3$ with cubic symmetry is invariant in law under the full orthogonal group $\OO(3)$, provided it is reflection positive across both the coordinate planes and the face-diagonal planes and satisfies a local exponential moment bound. The conclusion covers odd and even correlations and configurations with coinciding points. The proof rests on two ideas. Cubic symmetry alone still allows a fourth angular harmonic, and the two families of reflection planes together remove it. A local quadratic observable then reduces correlations at coinciding points to correlations with fewer points.

For nearest-neighbour ferromagnets the hypotheses hold at every finite inverse temperature, including the critical point, for zero-field periodic limits of sphere spins with one to four components. This covers the Ising, XY and Heisenberg models. They also hold for the free Ising and XY states and for aligned states with two to four components. For spins of arbitrary dimension we obtain the same conclusion at high temperature and whenever correlations are summable, and for free Potts models away from criticality. In the remaining critical cases the results are conditional. It suffices to control the moments of a single box magnetization. For Potts this is equivalent to a bound on the largest cluster in the box, and its uniform version is equivalent to a disconnection bound for two auxiliary vertices attached to separated boxes. All statements concern each subsequential scaling limit separately.
\end{abstract}

\setcounter{tocdepth}{1}
\begingroup
\small
\tableofcontents
\endgroup
\medskip

\section{Introduction and results}
\subsection{Background}
A lattice spin model has only the symmetries of its lattice. On $\Z^3$ these are the translations and the $48$ signed coordinate permutations. Near a continuous phase transition, however, correlations extend over many lattice spacings, and physics predicts that the large-scale behaviour no longer feels the lattice. The scaling limit should be invariant under all rotations, and at criticality even under conformal maps \cite{Polyakov}. This emergent symmetry underlies the universality of critical behaviour. It is also an input to modern approaches such as the conformal bootstrap, which has produced precise predictions for the three-dimensional Ising model \cite{EPPRSV}.

Mathematically the picture is clearest outside dimension three. In two dimensions, discrete holomorphic observables made it possible to prove conformal invariance of critical site percolation on the triangular lattice \cite{Smirnov01} and of the critical Ising model \cite{Smirnov10,CS}. Rotational invariance is now known for a wide class of critical planar random-cluster models \cite{DKKMO}. In dimensions four and higher the critical Ising scaling limit is Gaussian \cite{Aizenman82,AD21}, so its law is determined by the two-point function. In dimension three neither mechanism is available. There is no discrete complex analysis, and the limit is expected to be non-Gaussian, so rotation invariance has to be proved for correlation functions of every order.

The difficulty can already be seen in one angular variable. Rotate a configuration of points by a common angle $\theta$ in a coordinate plane. For a field with cubic symmetry every correlation function is then a function of $\theta$ with period $\pi/2$. Its Fourier series contains only frequencies in $4\Z$, so the obstruction to rotation invariance consists of the harmonics $e^{4in\theta}$ with $n\neq0$, the lowest being $e^{\pm4i\theta}$. Symmetry alone cannot remove them.

Our source of additional information is reflection positivity, a positivity property of the law with respect to reflection in a plane.\footnote{For a reflection $\Theta$ in a plane, the law is reflection positive if $\E[(\Theta\overline A)A]\ge0$ for every observable $A$ that depends only on the field on one side of the plane. The precise form used here is stated in Section~\ref{sec:rp}.} It goes back to the Osterwalder--Schrader axioms of Euclidean field theory \cite{OS} and was developed for lattice models by Fr\"ohlich, Simon and Spencer \cite{FSS} and by Fr\"ohlich, Israel, Lieb and Simon \cite{FILS}. For the nearest-neighbour models considered here, suitable infinite-volume states are reflection positive across the coordinate planes and also across the face-diagonal planes such as $x_1=x_2$. Reflection positivity turns translations normal to a plane into a contraction semigroup, and this gives analyticity and growth bounds in a complex rotation angle. The key observation of this paper is that the planes at angles $0$ and $\pi/4$ see the fourth harmonic with opposite signs, so that together they eliminate it.

\subsection{Relation to previous work}
Qiu \cite{Qiu} proved rotation invariance of two-point functions in several cubic models. For the critical Ising field, Chang, Liu, Ma and Xu \cite[Sec.~3.2, around (3.4)]{CLMX} describe the decisive induction over all even orders: two labels are placed in the middle of a time ordering, and both outer groups are estimated at the preceding even order. We adopt their induction. Wang \cite[Sec.~13]{Wang} proposes a different all-order argument for Ising, based on convexity of the extremal angular frequency across orders. In the present paper the fourth harmonic that remains at the current order is removed by the two-plane argument of Lemma~\ref{lem:two-mirrors}. We work directly with a continuum field. We bound powers of truncated insertions on disjoint slabs, retain a single middle label at odd orders, and use a local quadratic observable to recover the diagonal terms. In particular the continuum theorem uses no pointwise inequality for spin correlations, so it applies to any field with the stated symmetry, positivity and moment bound.

\subsection{Main results}
The following theorem is a convenient special case of Theorems~\ref{thm:sep} and~\ref{thm:full}. The general statement replaces the linear $L^p$ growth below by the separated product bound \eqref{eq:polar}, which stays stable when colliding slots are merged in Section~\ref{sec:contact}. For $O\in\OO(3)$ write $O f(x)=f(O^{-1}x)$.\footnote{Rotations act only on the spatial variable. For vector spins they do not rotate the spin components, and the internal $\OO(N)$ symmetry plays no role in this statement.}
\begin{theorem}\label{thm:intro}
Let $X$ be a real vector-valued random distribution on $\R^3$ invariant in law under translations and signed coordinate permutations. Assume reflection positivity for the full field in coordinate and face-diagonal planes. If for every compact $K$ and every component $j$,
\[
 \|X_j(f)\|_{L^p(\PP)}\le C_K p\,\|f\|_\infty
 \quad (p\ge2,\ \supp f\subset K),
\]
then $(X_j(Of))_{j,f}$ has the same law as $(X_j(f))_{j,f}$. All mixed moment distributions are invariant. Away from collisions they have real analytic densities.
\end{theorem}

\begin{proof}
Lemma~\ref{lem:sparse} gives the separated product bound. Apply Theorems~\ref{thm:sep} and~\ref{thm:full}. Each finite real linear combination of test evaluations has a finite exponential moment near zero by the triangle inequality and the factorial bound $p!\ge(p/e)^p$. Its moments determine its law, so the joint assertion follows by Cram\'er--Wold and a countable determining set of tests.
\end{proof}

The remaining results verify these hypotheses for lattice models. A sphere spin model with $N$ components is the Ising model for $N=1$, the XY model for $N=2$ and the Heisenberg model for $N=3$. For nearest-neighbour ferromagnets on $\Z^3$, put $Q_n=[-n,n]^3\cap\Z^3$ and use
\begin{equation}\label{eq:norm}
 g(x)=\E(S_0\cdot S_x),\quad \chi_n=\sum_{x\in Q_n}g(x),\quad
 a_n=\chi_n/n^3,\quad \Phi_n(f)=\frac{\sum_x f(x/n)S_x}{\sqrt{n^3\chi_n}} .
\end{equation}
Here $S_x$ is a unit spin, with the uncentered dot product even in an ordered state. For Potts spins use the centered unit simplex representation. Tests are smooth with compact support. Field convergence means weak convergence of random distributions locally. A nonzero limit means that its law differs from the point mass at the zero distribution.

\begin{theorem}[Sphere spins]\label{thm:models}
For interactions $\exp(\beta S_x\cdot S_y)$ with uniform single-site measure on $\mathbb S^{N-1}$, the fields in \eqref{eq:norm} are tight and every limit\footnote{Tightness gives limits only along subsequences of scales. We do not show that different subsequences have the same limit, and every statement applies to each subsequential limit.} is nonzero and spatially $\OO(3)$ invariant in the following cases.
\begin{enumerate}[label=(\roman*)]
\item The free zero-field Ising and XY states at any finite $\beta\ge0$, also obtained from free boxes with $0\le\beta_n\le\beta$ tending to $\beta$.
\item For $2\le N\le4$ and every finite $\beta\ge0$, fix all exterior spins
to the same unit vector $e$ and retain the crossing bonds. The resulting
state is independent of the exhaustion. A uniform field $h e$, $h\ge0$,
may be kept fixed. At $h=0$ the same state is obtained with any sequence
of uniform fields $h_n e$ with $h_n\ge0$ and $h_n\to0$ along the exhaustion.
\item For $1\le N\le4$, every zero-field periodic cube limit\footnote{That is, a local weak limit of zero-field Gibbs measures on discrete cubic tori whose side lengths tend to infinity.} at any finite $\beta\ge0$. More generally this holds for all stationary cubically invariant limits of finite zero-field ferromagnets with the incident couplings converging in row $\ell^1$ to the nearest-neighbour interaction, as specified in Section~\ref{sec:oblique}. This includes the auxiliary-coupling construction of \cite{Qiu} and limits of unique zero-field Gibbs states along convergent inverse temperatures, including approach from below to a uniqueness endpoint.
\item For every finite $N$, the unique zero-field state when $6\min\{\tanh\beta,\beta/\sqrt N\}<1$, or any stationary state with $\liminf_n a_n>0$.
\end{enumerate}
Along each convergent subsequence all joint smeared moments converge. In cases (i)--(iii) the normalized separated lattice moments also have vanishing angular defect, uniformly on compact separated sets and along the full sequence of integer scales. For order $k$ put $F_n(X)=a_n^{-k/2}\E\prod_i S_{x_i}^{j_i}$. On each compact set of pairwise distinct scaled configurations $X/n$, the same cases satisfy
\[
 n^{|\alpha|}|\Delta^\alpha F_n(X)|\le C^{|\alpha|+1}|\alpha|!
 \quad (|\alpha|\le \sigma n)
\]
for forward coordinate differences, with $C,\sigma>0$ depending on the compact set and the order. In particular a bounded change in the rounding costs $O(n^{-1})$.
\end{theorem}

\begin{table}[tbp]
\centering
\caption{\textbf{Coverage of the main results.} Each conclusion holds for every subsequential scaling limit of $\Phi_n$, at all orders and including collision diagonals. ``Lattice'' means that the pointwise estimates \eqref{eq:defect} and \eqref{eq:rawdiff} also hold on compact separated sets.}
\label{tab:coverage}
\renewcommand{\arraystretch}{1.15}
\footnotesize
\begin{tabularx}{\textwidth}{@{}>{\raggedright\arraybackslash}p{50mm}>{\raggedright\arraybackslash}p{27mm}>{\raggedright\arraybackslash}X>{\raggedright\arraybackslash}p{25mm}@{}}
\toprule
\textbf{State} & \textbf{Regime} & \textbf{Result} & \textbf{Reference} \\
\midrule
\multicolumn{4}{@{}l}{\textit{Sphere spins with $1\le N\le4$}}\\
Free Ising and XY, also with $\beta_n\uparrow\beta$ & all finite $\beta$ & \textcolor{sage}{\textbf{unconditional}}; lattice & Thm.~\ref{thm:models}(i) \\
Aligned exterior, $2\le N\le4$, field $h\ge0$ or $h_n\downarrow0$ & all finite $\beta$ & \textcolor{sage}{\textbf{unconditional}}, odd moments included; lattice & Thm.~\ref{thm:models}(ii) \\
Periodic cube limits and row-$\ell^1$ ferromagnetic limits & all finite $\beta$ & \textcolor{sage}{\textbf{unconditional}}; lattice & Thm.~\ref{thm:models}(iii), Prop.~\ref{prop:oblique} \\
\addlinespace[3pt]
\multicolumn{4}{@{}l}{\textit{Sphere spins with arbitrary finite $N$, zero-field ferromagnetic limits}}\\
High temperature & $D_*>6$ or $6c_N<1$ & \textcolor{sage}{\textbf{unconditional}}; white noise; lattice & Thms.~\ref{thm:models}(iv), \ref{thm:generalN}(ii) \\
Summable correlations & $\chi<\infty$ & \textcolor{sage}{\textbf{unconditional}}; white-noise mixture & Thm.~\ref{thm:generalN}(i) \\
Macroscopic order, e.g.\ even periodic limits at $\beta>NG(0,0)$ & $\liminf a_n>0$ & \textcolor{sage}{\textbf{unconditional}}; random constant & Thms.~\ref{thm:models}(iv), \ref{thm:generalN}(iii) \\
General nonsummable case, $N\ge5$ & $\chi=\infty$, $a_n\to0$ & \textcolor{accent}{\textbf{conditional}} on $\chi_n\ge\delta n^2$ or the one-box bound \eqref{eq:endpointbox} & Prop.~\ref{prop:infrared-input}, Thm.~\ref{thm:endpoint} \\
\addlinespace[3pt]
\multicolumn{4}{@{}l}{\textit{Free Potts states}}\\
$q=2$ (Ising) & all finite $\beta$ & \textcolor{sage}{\textbf{unconditional}}; lattice & Thm.~\ref{thm:models}(i) \\
$q\ge3$, off criticality or $q$ large & $\chi<\infty$ or $\theta_{\rm f}>0$ & \textcolor{sage}{\textbf{unconditional}}; white noise or random constant & Thm.~\ref{thm:potts}(i),(ii) \\
$q\ge3$, general critical case & $\theta_{\rm f}=0$, $\chi=\infty$ & \textcolor{accent}{\textbf{conditional}} on the largest cluster \eqref{eq:maxlimsup}, two boxes \eqref{eq:twobox}, the wired arm \eqref{eq:arm} or $\chi_n\ge\delta n^2$ & Thms.~\ref{thm:endpoint}, \ref{thm:twobox}, Props.~\ref{prop:arm}, \ref{prop:infrared-input} \\
\bottomrule
\end{tabularx}
\end{table}

\begin{theorem}[Arbitrary spin dimension]\label{thm:generalN}
Consider the zero-field ferromagnetic limits of Section~\ref{sec:oblique} for any finite $N$. Let $u_N(\beta)$ be the first-coordinate mean of a uniform unit spin tilted by $\exp(\beta S^1)$.\footnote{Explicitly $u_N(\beta)=I_{N/2}(\beta)/I_{N/2-1}(\beta)$, a ratio of modified Bessel functions; see Section~\ref{sec:gnsummable}. For $N=1$ this is $\tanh\beta$.}
\begin{enumerate}[label=(\roman*)]
\item If $\chi=\sum_x g(x)<\infty$, the full sequence converges in law and second moments to a scalar mixture of vector white noises. In an ergodic state the variance per component is $1/N$.
\item If the improved star-comparison constant satisfies $D_*>6$ (defined in \eqref{eq:gnstarplus}), summability holds, all mixed test moments converge and the separated lattice comparison and difference estimates hold. This includes $0\le\beta\le\beta_N+N/(20N+400)$, where $u_N(\beta_N)=1/5$. Corollary~\ref{cor:gnstarrange} gives larger intervals. For example, for $N=5$ it gives $0\le\beta\le 1.0428$. These bounds are sufficient conditions at high temperature.
\item For even periodic cube limits with $a_n\to0$, Proposition~\ref{prop:transfer} applies on scales with $\chi_n\ge\delta n^2$, $\delta>0$. For $\beta>N G(0,0)$ every even periodic cube limit has $\lim a_n>0$ and the field tends to a random constant. Here $G$ is the lattice Green kernel in Section~\ref{sec:infrared}.
\end{enumerate}
\end{theorem}

\begin{theorem}[Potts fields]\label{thm:potts}
For integer $q\ge2$, use the infinite-volume free state and bond weights $\exp(\beta\one_{\sigma_x=\sigma_y})$. Write $\chi=\lim_n\chi_n$ and $\theta_{\rm f}$ for the free random-cluster percolation probability.
\begin{enumerate}[label=(\roman*)]
\item If $\chi<\infty$, the full sequence converges to vector white noise. If the cluster size has moments of every order then all joint smeared moments converge as well.
\item If $\theta_{\rm f}>0$, the full sequence converges in every finite test moment to a random spatial constant with uniform colour. The separated lattice moments have the same constant-field limit.
\item The local weighted block estimate in Proposition~\ref{prop:transfer} is equivalent to an exponential moment bound on one weighted cluster maximum, \eqref{eq:large}. It gives all-order rotation invariance and the lattice estimates. Sufficient conditions include the wired one-arm bound $r^3\alpha(r)^2\le C\chi_r$ at every radius $r$, with $\alpha$ the wired one-arm probability, or, at criticality, $\chi_n\ge\delta n^2$ along the scales under consideration. Proposition~\ref{prop:small} gives a separate Gaussian criterion.
\end{enumerate}
The first two cases cover all noncritical temperatures and, for sufficiently large $q$, also criticality. The case $q=2$ is included at every temperature by Theorem~\ref{thm:models}.
\end{theorem}

\paragraph{Criteria for the critical cases.}
For the zero-field sphere limits of Theorem~\ref{thm:generalN} and for the free Potts states, Theorem~\ref{thm:endpoint} gives a simpler criterion. It suffices that the sum of one spin component over $Q_n$, suitably normalized, has $p$-norm with upper limit at most $Cp$ at each fixed even order $p$. For free Potts the same test may be applied to the largest whole-lattice cluster mass inside $Q_n$. For both models the uniform version of this test needs only one field strength per box (Corollary~\ref{cor:tilt}). For free Potts on all scales, Theorem~\ref{thm:twobox} shows that the uniform condition is equivalent to a lower bound on the disconnection probability of two auxiliary vertices attached to cubes of side $L$ separated by $L/8$ empty layers.

Lemma~\ref{lem:quantile} reduces one sufficient condition to a single conditional tail bound, uniform in the cube size. For Potts this conditional bound is equivalent to the wired one-arm estimate \eqref{eq:arm}. Proposition~\ref{prop:probes} gives a two-point test in an augmented model that is equivalent to the block bound \eqref{eq:blockbound}, and Proposition~\ref{prop:pressure} gives a sufficient condition in terms of the pressure in a uniform field.

For $q\ge3$ we leave open the general free case $\theta_{\rm f}=0$, $\chi=\infty$. For $N>4$ the general nonsummable case without macroscopic order also remains open. The choice of infinite-volume state is explained in Section~\ref{sec:limits}. Our results do not identify limits along different sequences of scales, and a dilation law or a special conformal transformation law would require further arguments. Table~\ref{tab:coverage} summarizes which cases are covered unconditionally and which conditionally.

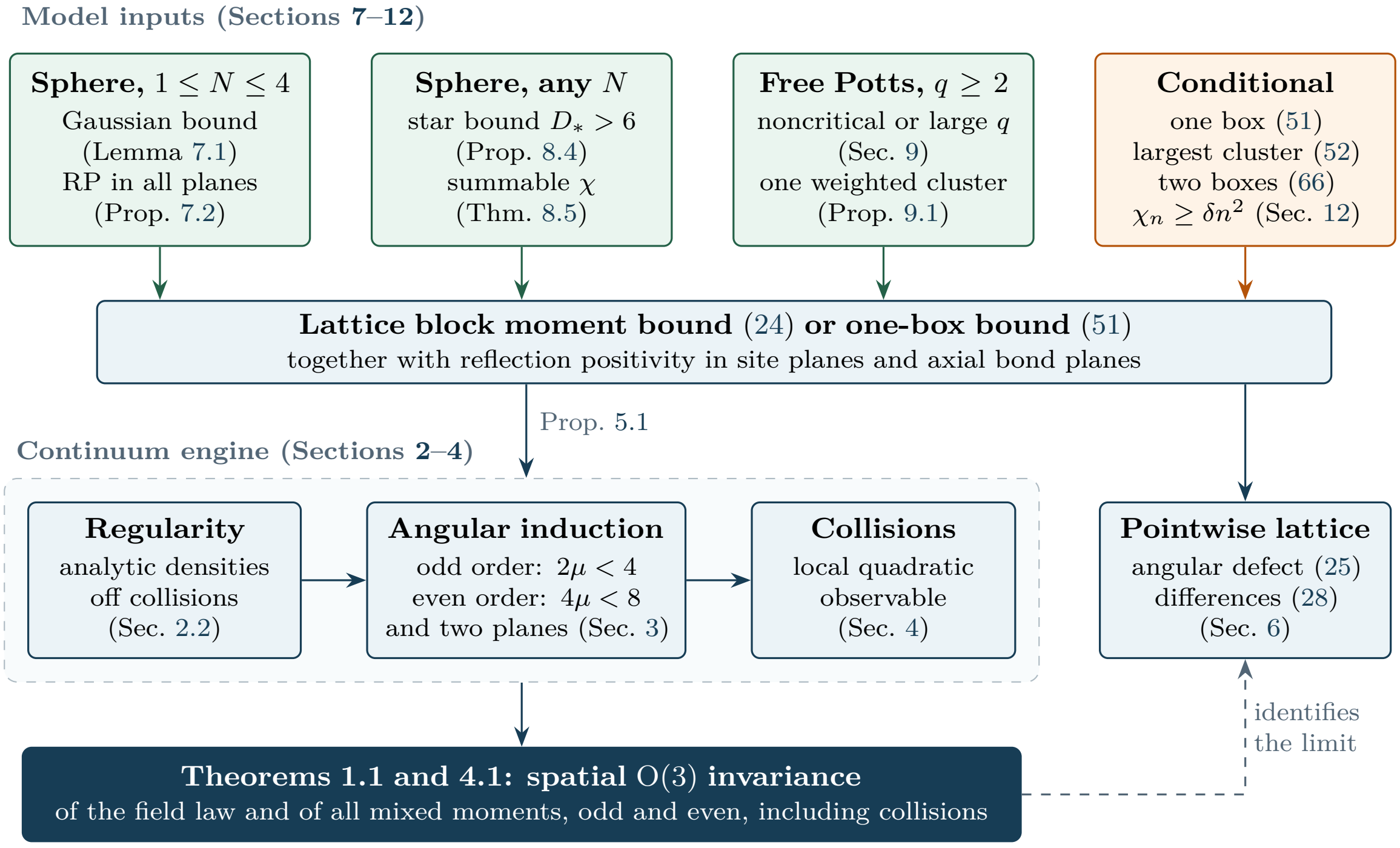
\begin{figure}[tbp]
\centering
\begin{tikzpicture}[
  x=1mm, y=1mm,
  base/.style={rectangle, rounded corners=2.5pt, semithick, align=center,
               inner sep=2.5pt, font=\scriptsize},
  model/.style={base, draw=sage, fill=sagelight, text width=31mm, minimum height=21mm},
  cond/.style={base, draw=accent, fill=accentlight, text width=31mm, minimum height=21mm},
  engbox/.style={base, draw=ink, fill=inklight},
  final/.style={base, draw=ink, fill=ink, text=white, very thick},
  arr/.style={-{Stealth[length=2.2mm]}, semithick, draw=ink},
  tag/.style={font=\scriptsize, text=slate, fill=white, inner sep=1pt},
  group/.style={font=\scriptsize\bfseries, text=slate, anchor=south west},
]
\node[group] at (0,1) {Model inputs (Sections~\ref{sec:limits}--\ref{sec:infrared})};
\node[model, anchor=north west] (m1) at (0,0)
  {{\footnotesize\bfseries Sphere, \mbox{$1\le N\le4$}}\\[2pt]
   Gaussian bound\\(Lemma~\ref{lem:pairing})\\
   RP in all planes\\(Prop.~\ref{prop:oblique})};
\node[model, anchor=north west] (m2) at (39.5,0)
  {{\footnotesize\bfseries Sphere, any $N$}\\[2pt]
   star bound \mbox{$D_*>6$}\\(Prop.~\ref{prop:gnwalk})\\
   summable $\chi$\\(Thm.~\ref{thm:gnnoise})};
\node[model, anchor=north west] (m3) at (79,0)
  {{\footnotesize\bfseries Free Potts, $q\ge2$}\\[2pt]
   noncritical or large $q$\\(Sec.~\ref{sec:potts})\\
   one weighted cluster\\(Prop.~\ref{prop:largest})};
\node[cond, anchor=north west] (m4) at (118.5,0)
  {{\footnotesize\bfseries Conditional}\\[2pt]
   one box \eqref{eq:endpointbox}\\
   largest cluster \eqref{eq:maxlimsup}\\
   two boxes \eqref{eq:twobox}\\
   \mbox{$\chi_n\ge\delta n^2$} (Sec.~\ref{sec:infrared})};

\node[engbox, anchor=north, text width=133mm, minimum height=9mm] (block) at (77,-27)
  {{\footnotesize\bfseries Lattice block moment bound \eqref{eq:blockbound} or one-box bound \eqref{eq:endpointbox}}\\[1pt]
   together with reflection positivity in site planes and axial bond planes};

\foreach \m in {m1,m2,m3} \draw[arr, draw=sage] (\m.south) -- (\m.south |- block.north);
\draw[arr, draw=accent] (m4.south) -- (m4.south |- block.north);

\node[engbox, anchor=north west, text width=28mm, minimum height=17mm] (reg) at (2,-49)
  {{\footnotesize\bfseries Regularity}\\[2pt]
   analytic densities\\off collisions\\(Sec.~\ref{sec:regularity})};
\node[engbox, anchor=north west, text width=33mm, minimum height=17mm] (ind) at (39,-49)
  {{\footnotesize\bfseries Angular induction}\\[2pt]
   odd order: \mbox{$2\mu<4$}\\even order: \mbox{$4\mu<8$}\\and two planes (Sec.~\ref{sec:ang})};
\node[engbox, anchor=north west, text width=27mm, minimum height=17mm] (diag) at (81,-49)
  {{\footnotesize\bfseries Collisions}\\[2pt]
   local quadratic\\observable\\(Sec.~\ref{sec:contact})};
\node[engbox, anchor=north west, text width=30mm, minimum height=17mm] (raw) at (119,-49)
  {{\footnotesize\bfseries Pointwise lattice}\\[2pt]
   angular defect \eqref{eq:defect}\\
   differences \eqref{eq:rawdiff}\\(Sec.~\ref{sec:raw})};

\begin{scope}[on background layer]
  \node[rounded corners=4pt, draw=ink!35, dashed, fill=inklight!35, inner sep=2.5mm,
        fit=(reg)(ind)(diag)] (engine) {};
\end{scope}
\node[group, anchor=south west] at (engine.north west) {Continuum engine (Sections~\ref{sec:rp}--\ref{sec:contact})};

\draw[arr] (reg.east) -- (ind.west);
\draw[arr] (ind.east) -- (diag.west);
\draw[arr] (block.south -| ind.north) -- node[tag, right=1mm, pos=0.42] {Prop.~\ref{prop:transfer}} (engine.north -| ind.north);
\draw[arr] (block.south -| raw.north) -- (raw.north);

\node[final, anchor=north, text width=107mm, minimum height=10mm] (main) at ($(engine.south)+(0,-7)$)
  {\hypersetup{hidelinks}{\footnotesize\bfseries Theorems~\ref{thm:intro} and~\ref{thm:full}: spatial $\OO(3)$ invariance}\\[1pt]
   of the field law and of all mixed moments, odd and even, including collisions};
\draw[arr] (engine.south) -- (main.north);

\draw[arr, dashed, draw=slate] (main.east) -| node[tag, pos=0.75, right=0.5mm, align=left]
  {identifies\\the limit} (raw.south);
\end{tikzpicture}
\caption{\textbf{Structure of the proof.}
Green boxes are unconditional model inputs. The amber box collects the conditional criteria for critical Potts states with $q\ge3$ and sphere spins with $N\ge5$. Each input yields the block bound in the second row. Proposition~\ref{prop:transfer} then produces limit fields that satisfy the hypotheses of the continuum engine, which uses no pointwise spin pairing inequality. The dashed arrow indicates that the identified limit is used again in Section~\ref{sec:raw} for the pointwise lattice estimates. The white-noise and constant limits of Sections~\ref{sec:gnsummable} and~\ref{sec:potts} are also identified directly.}
\label{fig:architecture}
\end{figure}

\subsection{Strategy of the proof}
The proof of Theorem~\ref{thm:intro} has three steps, shown in Figure~\ref{fig:architecture}. First, reflection positivity across a plane turns translations normal to the plane into a contraction semigroup $e^{-tH}$. Cuts with coordinate and face-diagonal normals then show that the moments are real analytic away from collisions, with bounds that do not depend on the diameter of the configuration (Section~\ref{sec:rp}). Second, we induct on the order $k$. Rotating a configuration by a complex angle and estimating the middle labels on thin slabs shows that the angular moment is an entire function of growth at most $e^{2\mu|\Im\theta|}$ for odd $k$ and $e^{4\mu|\Im\theta|}$ for even $k$, where $\mu=6/5$. Because of the cubic period $\pi/2$, only the frequency $0$ survives for odd $k$, and only $0$ and $\pm4$ for even $k$. The fourth harmonic is removed by comparing the reflection-positive kernels for the planes at angles $0$ and $\pi/4$ (Section~\ref{sec:ang}). Third, a local quadratic observable merges two colliding slots into a single label with the same moment bound, symmetries and reflection positivity. This reduces the diagonal terms to the separated case with fewer slots (Section~\ref{sec:contact}). For lattice models, Proposition~\ref{prop:transfer} reduces all hypotheses to a single block moment bound, which the model sections verify or reduce to simpler criteria.

\paragraph{Organization.}
Sections~\ref{sec:rp}--\ref{sec:contact} prove the continuum theorems. Section~\ref{sec:transfer} passes from lattice block bounds to field limits, and Section~\ref{sec:raw} proves the pointwise lattice estimates. Section~\ref{sec:limits} treats sphere spins with at most four components and the choice of state, including reflection positivity in all planes for periodic limits. Section~\ref{sec:gnsummable} treats arbitrary spin dimension at high temperature and with summable correlations, and Section~\ref{sec:potts} treats free Potts states. Sections~\ref{sec:endpoint}--\ref{sec:infrared} develop the conditional criteria. Table~\ref{tab:criteria} summarizes these together with the block criteria of Sections~\ref{sec:transfer} and~\ref{sec:potts}. Section~\ref{sec:scope} discusses the scope of the results and open problems.

\section{A reflection argument for local fields}\label{sec:rp}
We use Euclidean coordinates $(t,y,w)$, with rotations in the first two coordinates. All field labels transform as spatial scalars. All test functions below are smooth and compactly supported, and complex tests are allowed by linearity. The moment hypothesis is formulated so that it survives the local products taken in Section~\ref{sec:contact}.

\begin{theorem}[Separated moments]\label{thm:sep}
Let $X_j$ be finitely many jointly stationary real random distributions on $\R^3$. Assume invariance under signed coordinate permutations and reflection positivity for all translates of the coordinate and face-diagonal planes. For each bounded box $K$, each fixed integer $r\ge2$ and each component assume
\begin{equation}\label{eq:mombd}
 \|X_j(f)\|_r\le C_{r,K}\|f\|_\infty,\qquad \supp f\subset K .
\end{equation}
For even $J$ put
\[
 A_{j,r,J}(K)=\sup\left\|\prod_{d=1}^J X_j(f_d)\right\|_r^{1/J},
\]
where $\|f_d\|_\infty\le1$ and the supports are pairwise disjoint in $K$. Suppose there is a common sequence of even $J\to\infty$ such that for every fixed $K,j,r$,
\begin{equation}\label{eq:polar}
 A_{j,r,J}(K)\le J^{o(1)} .
\end{equation}
This means an eventual bound by $J^\epsilon$ for each $\epsilon>0$. Then every mixed moment distribution on pairwise distinct points has a real analytic density invariant under simultaneous spatial $\OO(3)$ transformations.
\end{theorem}

For a plane reflection $\Theta$, reflection positivity here means $\E[(\Theta\overline A)A]\ge0$ for bounded cylinder functions of tests supported in the open positive half-space. Approximation in probability followed by bounded convergence in $L^2$ extends this to bounded local random variables measurable in that half-space. Truncation permits $L^2$ variables. Polynomial observables will be used only at fixed finite degree. By H\"older's inequality and \eqref{eq:mombd} all their required moments exist. On a bounded product box a smooth joint test defines a moment by expanding in a Fourier series after inserting separate smooth cutoffs. Integrating by parts more times than the dimension makes the expansion absolutely summable. In particular the moments are distributions of locally finite order, uniformly in separate translations of unit boxes.

\begin{lemma}[A sufficient condition]\label{lem:sparse}
Let $L_K(p)$ be the largest over the labels of the supremum of $\|X_j(f)\|_p$ on real tests in $K$ of supremum norm at most one. Suppose these numbers are finite at every fixed order. If on a common sequence of integers $p\to\infty$,
\begin{equation}\label{eq:sparse}
 L_K(p)\le p^{1+o(1)}\qquad\text{for each fixed } K,
\end{equation}
then \eqref{eq:polar} holds. In particular it suffices that $L_K(p)\le C_K b_p$ for positive numbers $b_p$ with $\sum_{m\ge1}1/b_{2m}=\infty$.
\end{lemma}
\begin{proof}
Take $J$ the largest even integer at most $p/\log p$, passing to a subsequence if necessary. For independent uniform signs $\epsilon_i$,
\[
 J!\prod_i X_j(f_i)=\E_\epsilon\left[\left(\prod_i\epsilon_i\right)
              X_j\left(\sum_i\epsilon_i f_i\right)^J\right].
\]
By disjointness the signed sum has supremum norm at most one. For fixed $r$, eventually $rJ\le p$, so $A_{j,r,J}\le 2eL_K(p)/J$ by splitting real and imaginary parts. The series hypothesis implies $b_p\le p^{1+o(1)}$ along a sequence of even integers, since an eventual lower bound by $p^{1+\epsilon}$ would imply convergence.
\end{proof}

\subsection{Reflection space and bounded insertions}
Form the Hilbert space $\cH$ by quotient and completion for $(A,B)=\E[(\Theta\overline A)B]$ at $t=0$. Write $[A]$ for the vector and $\mathcal B$ for the complex bilinear continuation of the real inner product. In particular $\|[A]\|\le\|A\|_2$. Translations $P(t)$ into the positive half-space give a strongly continuous self-adjoint contraction semigroup. Indeed on local variables the shifts are symmetric and
$\|P(t)v\|^2\le\|v\|\|P(2t)v\|$. Iteration and the ordinary $L^2$ bound give contraction, including on null vectors. Strong continuity follows first for bounded continuous functions of smooth tests and then by density. Write $P(t)=e^{-tH}$ with $H\ge0$. It extends contractively and holomorphically to $\Re t>0$. Tangential translations $U(y)$ form a commuting group of isometries. These facts hold for each of the stated normals, using coordinates adapted to it.

\begin{lemma}[A slab]\label{lem:slab}
A bounded observable $B$ supported strictly between the planes $t=0$ and $t=l$ defines an operator $D_l(B)$ of norm at most $\|B\|_\infty$. On real vectors its form is
\[
 \mathcal B([A],D_l(B)[C])=\E[(\Theta A)B(\tau_l C)],
\]
where $\tau_l$ moves a positive-side variable by $l$ in the normal direction. For either orientation, applying the corresponding operator to a real-side local vector $[C]$ costs at most $\|B\|_4\|C\|_4$ in norm. Adjacent slabs concatenate, with an intervening $P(t)U(y)$ for a free gap $t$ and displacement $y$.
\end{lemma}
\begin{proof}
On representatives use the map $C\mapsto B\tau_l C$. Its formal adjoint is the same map with $B$ replaced by its conjugate reflected in $t=l/2$, by invariance of the law. Thus $\|DC\|^2\le\|[C]\|\|D^*DC\|$, where norms of representatives on the right are reflection seminorms. For $\|B\|_\infty\le1$ every iterated word has ordinary $L^2$ norm at most $\|C\|_2$. Repeating the argument for $D^*D$ and its successive squares proves contraction on the quotient. The $L^4$ bound follows directly from the representative, as does concatenation. For complex functions one uses the adjoint for the Hermitian form and the transpose for $\mathcal B$.
\end{proof}

\subsection{Regularity away from collisions}\label{sec:regularity}
Write $M$ for a moment of $k$ labels, $D=3k$ and $\mathcal C_k$ for the open set of pairwise distinct configurations. Near a fixed configuration, cut a strict gap perpendicular to an allowed unit normal $b$. Let $v$ translate just the upper labels along $b$. For tests $\psi$ supported in a sufficiently small product box about this configuration,
\begin{equation}\label{eq:translate}
 z\mapsto\langle M(\cdot+zv),\psi\rangle
\end{equation}
for real $z$ extends to a fixed disk about zero. For product tests use the two reflected vectors after moving both groups a fixed distance toward the cut, leaving a positive free gap. Inserting $P(c+z)$, with $c>0$ fixed, gives the extension with a bound by a constant times the product of the test supremum norms. The Fourier expansion above gives a uniform bound by $C\|\psi\|_{C^{\ell_0}}$ for some integer $\ell_0$. The assertion holds uniformly in nearby centers. A simultaneous translation is constant.

We give uniform estimates at minimum separation at least one. All constants below may depend on the number $k\ge2$ of points. For a pair of labels and coordinate $i$, take the largest component $j$ of their difference in absolute value. Use $e_i$ if $i=j$, otherwise $(e_i\pm e_j)/\sqrt2$, choosing the sign that adds absolute values. The two projections differ by at least $1/\sqrt6$ and the chosen normal has $i$-component at least $1/\sqrt2$ in absolute value. Somewhere between those projections there is an empty gap of width at least $g_0=1/(\sqrt6(k-1))$. The corresponding suffix translation changes that coordinate difference. Record such a direction for each pair and coordinate, giving $J=3\binom{k}{2}$ directions $v_j$.

Choose $s_j$ independently uniformly on $[-u,u]$, with $u>0$ so small that $Ju<g_0/100$. After any partial shifts the original cuts retain a fixed margin. For each coordinate difference at $x+\sum s_jv_j$, conditioning on the other parameters gives probability at most $\sqrt2\epsilon/u$ of absolute value less than $\epsilon$. Choosing $\epsilon$ small in terms of $k$ yields a product of parameter intervals $I_j$ of uniformly positive lengths on which all coordinate orderings are fixed with gaps at least $\epsilon/2$. Use a product box of offsets small enough to preserve the new coordinate gaps on the final parameter box and the original cuts throughout all partial shifts. The radii of the disks for \eqref{eq:translate} in the original shift parameters can be taken at least $8u$ by reducing $u$ in advance.

Choose $\psi_q$ as a product of one-dimensional smooth cutoffs on this offset box, equal to one on a smaller fixed box. Derivatives of orders $j\le q$ are bounded by $(Cq)^j$ by convolving intermediate interval indicators with $q$ smooth probability kernels of width $c/q$. Write
\[
 L(y,\xi)=\langle M(y+\cdot),\psi_q(\cdot)e^{-i\xi\cdot(\cdot)}\rangle .
\]
At the final centers $y=x+\sum s_j v_j$, $s_j\in I_j$, suffix translations in the three coordinate orderings, including common translations, span $\R^D$. Differences of adjacent suffix directions give unit vectors. Choose a suffix direction $v$ with $|\xi\cdot v|\ge |\xi|_\infty/2$. In $L(y+tv,\xi)$ replace $\psi_q$ by $\partial_v^j\psi_q$ to obtain $L_j(t)$. The product-test bound in \eqref{eq:translate} and Leibniz's rule give $|L_j(t)|\le C(Cq)^j$ on a disk of fixed radius. The real derivatives satisfy $L_j'=i(\xi\cdot v)L_j-L_{j+1}$. Cauchy's estimate applied to
\[
 (i\xi\cdot v)^q L(y,\xi)=\sum_{j=0}^q\binom qj L_j^{(q-j)}(0)
\]
yields $|L(y,\xi)|\le C\min\{1,(Cq/|\xi|_\infty)^q\}$.

In each original shift parameter the uniform complex bound is $C$, because the translation carries both the cutoff and the phase. In a disk of radius $8u$, smallness on $I_j\subset[-u,u]$ propagates to zero with a uniform positive power. Indeed use $l$ equally spaced interpolation nodes in $I_j$. The sum of the absolute Lagrange weights at zero is at most $C_0^l$ by the factorial denominators. The contour remainder at radius $4u$ is at most $C3^{-l}$. Balancing the two terms gives the power bound. Applying this step successively in reverse order gives the preceding Fourier estimate at $x$ with exponent $\eta q$ for a fixed $\eta>0$.

\begin{figure}[tbp]
\centering
\begin{minipage}[t]{0.49\textwidth}
\centering
\panel{(a) A separating cut and a suffix shift}
\begin{tikzpicture}[x=1mm, y=1mm]
  \draw[->, slate] (0,0) -- (64,0) node[below left, text=slate] {$b\cdot x$};
  \draw[->, slate] (0,0) -- (0,36) node[above, text=slate] {transverse};

  \fill[accentlight] (24,0.4) rectangle (36,31);
  \draw[accent, dashed] (24,0.4) -- (24,31) (36,0.4) -- (36,31);
  \draw[ink, very thick] (30,0.4) -- (30,32) node[above, text=ink] {cut};
  \draw[<->, accent] (24.3,-2.5) -- (35.7,-2.5);
  \node[accent, below] at (30,-3) {gap $\ge g_0$};

  \fill[ink] (8,11) circle (0.8) node[below=0.8mm, text=ink] {$x_1$};
  \fill[ink] (16,24) circle (0.8) node[above=0.8mm, text=ink] {$x_2$};

  \fill[sage] (41,12) circle (0.8) node[below=0.8mm, text=sage] {$x_3$};
  \fill[sage] (45,25) circle (0.8) node[above=0.8mm, text=sage] {$x_4$};
  \draw[->, sage, thick] (42.5,12) -- (52,12) node[right, text=sage] {$+zb$};
  \draw[->, sage, thick] (46.5,25) -- (56,25) node[right, text=sage] {$+zb$};
\end{tikzpicture}
\end{minipage}\hfill
\begin{minipage}[t]{0.49\textwidth}
\centering
\panel{(b) Propagation from $I_j$ to $s_j=0$}
\begin{tikzpicture}[x=1mm, y=1mm]
  \fill[slatelight] (0,0) circle (17);
  \draw[slate] (0,0) circle (17);
  \draw[ink, thick, dashed] (0,0) circle (9);

  \draw[slate!70] (-21,0) -- (21,0) node[right, text=slate] {$\Re s_j$};
  \draw[slate!70] (0,-19) -- (0,20) node[above, text=slate] {$\Im s_j$};

  \draw[slate] (45:17) -- (45:21) node[above right=-0.5mm, text=slate] {$|s_j|=8u$};
  \draw[ink] (-135:9) -- (-135:21) node[below left=-0.5mm, text=ink] {$|s_j|=4u$};

  \draw[sage, line width=2pt] (1.8,0) -- (6.6,0);
  \foreach \x in {2.2,3.3,4.4,5.5,6.4} \fill[sage!60!black] (\x,0) circle (0.45);
  \draw[sage] (4.4,-0.8) -- (11,-11) node[below right=-0.6mm, text=sage] {$I_j$, $l$ nodes};

  \fill[accent] (0,0) circle (0.75);
  \node[accent, below left=0.3mm] at (0,0) {$0$};
  \draw[->, accent, thick] (4.4,1.2) to[bend right=55] (0.7,1.3);
\end{tikzpicture}
\end{minipage}
\caption{\textbf{Regularity away from collisions (Section~\ref{sec:regularity}).}
(a) Each pair of points of a configuration in $\mathcal C_k$ is separated by an empty gap of width at least $g_0=1/(\sqrt6(k-1))$ across a plane with a coordinate or face-diagonal normal $b$. Translating the upper group by $zb$ inserts $P(c+z)$ across the cut, which continues the moment holomorphically to a disk in $z$.
(b) Small suffix shifts $x+\sum_j s_jv_j$ break all coordinate ties for $s_j$ in intervals $I_j$, where the Fourier transform decays rapidly. Lagrange interpolation at $l$ nodes in $I_j$, with remainder on the contour $|s_j|=4u$ inside the disk of holomorphy $|s_j|\le8u$, carries this decay back to $s_j=0$.}
\label{fig:regularity}
\end{figure}
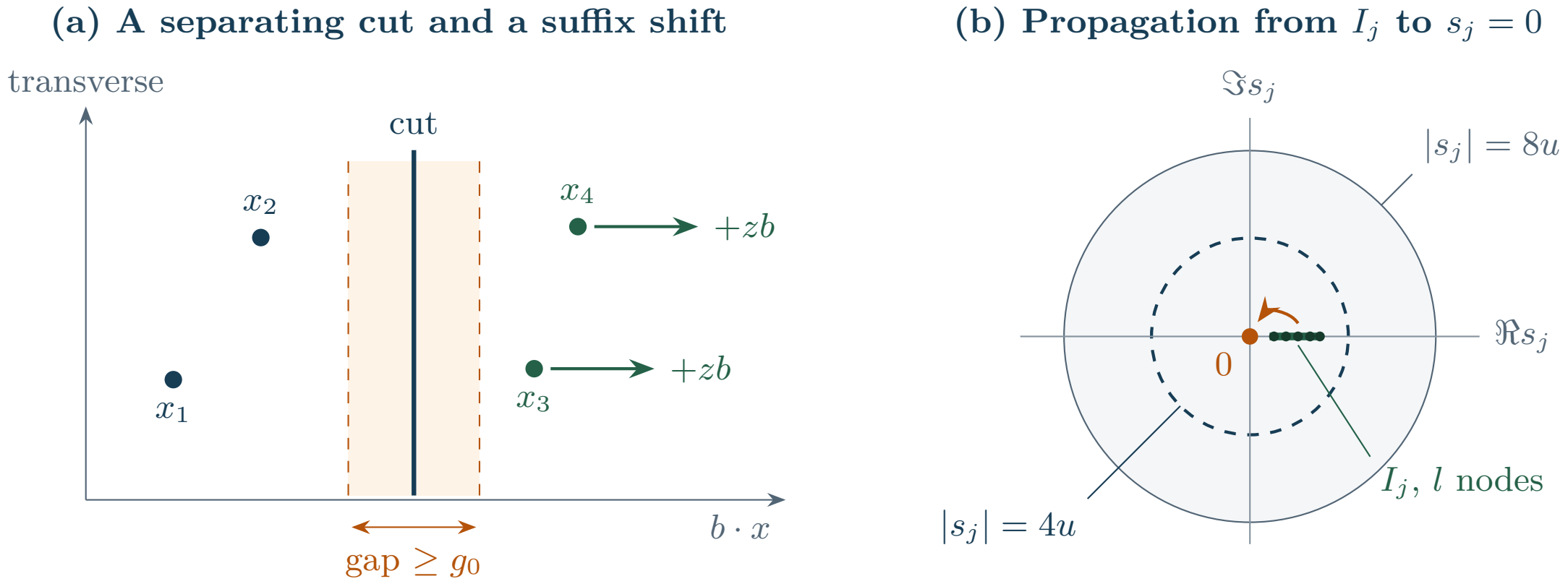

For an order $r$ derivative take $q=\lceil(r+D+2)/\eta\rceil$. Fourier inversion, splitting at $2Cq$, bounds the derivatives on the inner box by $C_1^{r+1}r!$, since the integral is at most $C_2^{r+1}q^{r+D}$. The cutoff equals one there for every $q$. Repeating in units of any fixed lower separation proves real analyticity on $\mathcal C_k$ with uniform bounds at that separation, independent of diameter (see Figure~\ref{fig:regularity}). In particular an identity between two analytic densities on a nonempty open set propagates to all of $\mathcal C_k$, which is connected.

\section{The angular induction}\label{sec:ang}
We prove Theorem~\ref{thm:sep}. The order-one assertion follows from stationarity. Given the result below order $k$, write $k=2m+2$ or $k=2m+1$. We retain two or one central labels, respectively. Each of the two outer groups has $m$ labels. For $k=2$ both groups give the vacuum and the order-zero moment is one. The norm of a rotated outer group can be calculated at order $2m<k$. This use of the middle two labels for even Ising moments is due to Chang, Liu, Ma and Xu \cite[Sec.~3.2]{CLMX}. We give a continuum implementation where the middle fields satisfy \eqref{eq:mombd} and \eqref{eq:polar}.

\subsection{Outer groups on a wide strip}
Write $R_x$ for planar rotation, acting on tests by moving their supports, and fix
\[
 a=7\pi/16,\qquad \lambda=\pi/(2a)=8/7,\qquad \delta=\pi/128 .
\]
Let $F$ be a product of $m$ field evaluations on smooth compactly supported real tests. Their supports are pairwise disjoint and their planar projections lie in $|\arg(t+iy)|<\delta$, away from the origin. For the empty group take $F=1$. For all $|x|\le a$ the group $R_x F$ stays at a distance at least $2c_F>0$ from the reflection plane. Use $V_F(x)=[R_xF]$.

\begin{lemma}\label{lem:wide}
The function $V_F$ has a holomorphic extension to an open strip containing $|\Re z|\le a$, with $\|V_F(x+iY)\|=\|V_F(x)\|$. For $|x|\le a$ and $L\ge0$,
\begin{equation}\label{eq:en}
 \|\one_{[L,\infty)}(H)V_F(x+iY)\|\le C\exp\{-c L\cos(\lambda x)e^{-\lambda |Y|}\} .
\end{equation}
The assertions hold also after differentiating the original tests any fixed number of times before rotation.
\end{lemma}
\begin{proof}
For real $x,x'$ in a slightly larger interval the Gram kernel is $g(x+x')$. Indeed the reflected copy rotates by $-x$, and all the labels of both copies are separated. Use the induction hypothesis on the order-$2m$ density on these separated supports and rotate them by a common real angle. The dependence of $V_F$ on real angles is smooth by \eqref{eq:mombd}. Thus $g^{(2j)}(2x)=\|V_F^{(j)}(x)\|^2\ge0$. Adding the Taylor expansions at $2x\pm d$ through order $2j+1$ with nonnegative remainders gives $\|V_F^{(j)}(x)\|\le C\sqrt{(2j)!}\,d^{-j}$ locally uniformly. Taylor's formula gives the local holomorphic extension. In two nearby disks its Hermitian Gram kernel is $g(\bar z+z')$. For small real $s$ the inner products of derivatives satisfy
\[
 \ip{V_F^{(p)}(x+is)}{V_F^{(q)}(x+is)}
 =\sum_{a,b\ge0}\frac{(-is)^a(is)^b}{a!b!}\,g^{(p+q+a+b)}(2x)
 =g^{(p+q)}(2x).
\]
Thus the new centers have the same derivative bounds. Re-expanding in steps smaller than one quarter of the original uniform radius continues the vectors up and down the strip with the asserted norm.

On the real interval a free time $c_F$ gives the bound $Ce^{-c_F L}$ for the spectral tail. On the sides and in the strip the bound is $C$. For a scalar matrix element against a unit vector apply the maximum principle to its log modulus on $|x|<a$, $0<Y<T$. A harmonic upper bound is
\[
 \log C-c_F L\cos(\lambda x)\frac{\sinh(\lambda(T-Y))}{\sinh(\lambda T)} .
\]
Let $T\to\infty$ and use the reflected argument below the real axis. Taking the supremum over the unit vector proves \eqref{eq:en}.
\end{proof}

We now describe how an outer group moves relative to a thin slab. Fix the smaller range $|x|<a_0=\pi/3$ and a height $Y_0\ge2$. Put $a_1=5\pi/12$, $\mu=\pi/(2a_1)=6/5$. Choose
\begin{equation}\label{eq:hcond}
 0<h\le c_* e^{-\mu Y_0},
\end{equation}
where $c_*$ is small depending on finitely many groups and tests. In coordinates centered on the slab $-2h<t<2h$, let $A=(A_t,A_y)$ range over $(-1,1)^2$. For an outer group on the right the desired displacement relative to the right edge of the slab is $(hA_t-2h,hA_y)$. Its vector is
\begin{equation}\label{eq:move}
 W_F(A,z)= e^{(2-A_t)hH}U(hA_y)V_F(z) .
\end{equation}
Use the right-handed coordinates in the plane, with normal at angle $\alpha$. The planar rotation in this frame is by $z=\theta-\alpha$. For groups $F_-,F_+$ initially in the negative and positive sectors, the two vectors with offsets $hA,hB$ are
\[
\begin{aligned}
 W^-(A,z)&=e^{(2+A_t)hH}U(hA_y)V_{\Theta F_-}(-z),\\
 W^+(B,z)&=e^{(2-B_t)hH}U(hB_y)V_{F_+}(z).
\end{aligned}
\]
The first formula uses $\Theta R_z=R_{-z}\Theta$. Here initial test coordinates are used as numerical coordinates in the indicated frame. Changing frames requires reflection positivity for the corresponding normal. We make no assumption of invariance under a rotation by $\pi/4$.

We justify the inverse semigroup in \eqref{eq:move} on the larger closed rectangle $|\Re z|\le a_1=5\pi/12$, $|\Im z|\le Y_0$. Set $\kappa=c\cos(\lambda a_1)e^{-\lambda Y_0}$ and choose $c_*$ so that the shortening $b$ of either group is at most $3h\le\kappa/2$. By \eqref{eq:en}, for either outer vector $V$ and tangential shift $U$,
\[
 \|e^{bH}\one_{[L,\infty)}(H)UV\|^2
 \le C^2\left(e^{-2(\kappa-b)L}+2b\int_L^\infty e^{-2(\kappa-b)t}\dd t\right)
 \le 2C^2 e^{-\kappa L} .
\]
Here $U$ commutes with the spectral projections. Bounded spectral cutoffs thus converge uniformly on each fixed rectangle and give a holomorphic vector inside, with a height-independent norm bound by taking $L=0$. At real angles shortening the group by $b$ leaves its support in the positive half-space. Its shifted representative maps to $UV$ under $P(b)$, so injectivity of $P(b)$ identifies it with the displayed vector.

The same argument applies to rotated derivatives of the original tests. Specifically, for a real angle, each displacement derivative is $h$ times the sum of the corresponding derivatives on the original tests with coefficients from $R_{-x}$. At complex $z$ the same expression with $R_{-z}$ is holomorphic and bounded, since $he^{|\Im z|}\le C$. To justify differentiation, integrate this expression along a real $A$-segment and use uniqueness from real angles. Iteration proves the assertion. On real angles all these derivatives have local representatives with bounded ordinary $L^4$ norm. Those bounds hold on the larger interval $|x|\le a$.

\subsection{An unbounded middle field}
Use the even integers $J$ of \eqref{eq:polar} and put $N=J/2$. Choose $K_0$ sufficiently large, then define heights $Y_0$ by
\begin{equation}\label{eq:heights}
 N=K_0 e^{\mu Y_0} .
\end{equation}
We discard the finitely many heights below two. Our contours need only reach this sequence of heights. A fixed smooth test $f(w)$ and a smooth nonnegative probability density $\rho$ compactly supported in $(-1,1)^2$ give the slab variables, indexed by $n\in\Z^2$,
\begin{equation}\label{eq:block}
 B_{j,n}=X_j\left(h^{-2}\rho((t,y)/h)e^{i\pi n\cdot(t,y)/(2h)}f(w)\right).
\end{equation}
In slab coordinates we abbreviate $D_{4h}(\tau_{2h} B_{j,n})$ to $D_{4h}(B_{j,n})$. We translate the entire test, including its phase. At $(2h+hA_t,hA_y)$ the phase is $e^{i\pi n\cdot A/2}$. The following bound applies to either orientation. It will be used on the Fourier coefficients in $A$ of $W_F$ times a smooth cutoff that equals one on $\supp\rho$. We use periodicity four, extending by zero.

\begin{lemma}[Cost of one central label]\label{lem:cost}
Let $W_i(z)$ be such a Fourier coefficient with $i\in\Z^2$. For $|\Re z|<a_0$, $|\Im z|<Y_0-1$, the slab action defined by bounded truncations is holomorphic and satisfies, for each fixed $r$,
\begin{equation}\label{eq:cost}
 \|D_{4h}(B_{j,n})W_i(z)\|
 \le C_r(1+|i|)^{-r}h^{-2}J^{o(1)} .
\end{equation}
The factor $J^{o(1)}$ is uniform in $n,h$ at each such height. The same bound holds for the bilinear transpose.
\end{lemma}
\begin{proof}
Let $D$ denote either orientation of the slab for $B_{j,n}\one_{\{|h^2 B_{j,n}|\le L\}}$. All operator powers below refer to this bounded truncation. Put $Q=(D^*D)^{1/2}$. Fix a box $K$ large enough for the translated chain of insertions, and put $a_J=1+A_{j,2,J}(K)+A_{j,4,J}(K)$. By \eqref{eq:heights} and \eqref{eq:hcond} we have $Jh\le 2K_0c_*$, so $K$ can be fixed independently of $J$ and $h$.

On the real interval $|x|\le a_1$, expand $\|Q^N W_i(x)\|^2$ as the form of $(D^*D)^N$. By Lemma~\ref{lem:slab} this puts $J$ copies between the two outer representatives. Each copy occupies a separate slab of width $4h$. The tests $b_\ell$ are translates, reflections or conjugates of the original middle test, satisfy $\|b_\ell\|_\infty\le C h^{-2}$, and have disjoint supports in a common bounded box up to translation, since $Jh$ is bounded by \eqref{eq:hcond}. The representatives have ordinary $L^4$ norms bounded by $C_r(1+|i|)^{-r}$ by integration by parts in the offset. Take absolute values and drop the truncation indicators. H\"older's inequality and \eqref{eq:polar} give
\[
 \|Q^N W_i(x)\|^2\le C_r^2(1+|i|)^{-2r}
 \left\|\prod_{\ell=1}^J X_j(b_\ell)\right\|_2
 \le C_r^2(1+|i|)^{-2r} M^{2N},\qquad M=C h^{-2}a_J .
\]
These estimates use ordinary moments of the field. The rotation induction is used only for the outer vectors.

Let $A=\max(I,Q/M)$ by spectral calculus. In the upper and lower half-rectangles, respectively, put
\[
 f_\pm(z)=\frac{\sinh(\mu(Y_0\pm iz))}{\sinh(\mu Y_0)} .
\]
The vector $A^{N f_\pm(z)} W_i(z)$ is holomorphic since $\log A$ is bounded. On the two vertical sides and the outer horizontal side the multiplier is unitary. On the real side $0\le\Re f_\pm\le1$ and $A^{2N}\le I+(Q/M)^{2N}$. The maximum principle applied to scalar products therefore bounds the vector norm throughout by $C_r(1+|i|)^{-r}$. In the smaller rectangle, writing $Y=|\Im z|$,
\[
 \Re f_\pm(z)=\cos(\mu\Re z)\frac{\sinh(\mu(Y_0-Y))}{\sinh(\mu Y_0)}
 \ge \cos(\mu a_0)(1-e^{-2\mu})e^{-\mu Y}.
\]
The choice of $K_0$ ensures that $N\Re f_\pm\ge1$ there. As $Q\le MA$, this gives \eqref{eq:cost} for $\|DW_i(z)\|=\|QW_i(z)\|$.

For the difference of truncations at $L'>L\ge1$, the same proof retains in the first copy the event $|h^2 X_j(b_1)|>L$. Its probability is $O(L^{-4})$. Using \eqref{eq:polar} with $r=4$ for the central product gains a factor $O(L^{-1})$ in the squared norm on the real interval. Thus one may take $M=C h^{-2}a_JL^{-1/(2N)}$ for this difference. The outer group size is fixed throughout. For each $J=2N$ we first remove the truncation at fixed height and fixed block. The factor $L^{-1/J}$ gives local uniform convergence in the Hilbert space. On real angles the limit agrees with the representative formula by ordinary $L^4$ approximation. This constructs the required single action on each vector without taking powers of an unbounded operator.
\end{proof}

\subsection{One center in odd order}\label{sec:odd}
Place the central label at planar position zero and integrate its third coordinate against $f$. The left and right groups are products of arbitrary tests in the negative and positive narrow sectors described above, with each group internally separated. Rotate the entire configuration by a real angle $\theta$. Its moment $Q(\theta)$ is well defined by the analytic density. In a coordinate frame whose normal makes angle $\alpha\in(\pi/4)\Z$ with the first axis, put $z=\theta-\alpha$. For real $|z|<a_0$, translate the whole configuration by the planar vector $hA$ and average over $A$ against $\rho$. Stationarity leaves the answer unchanged. The left and right vectors at the slab edges are exactly \eqref{eq:move} with the indicated reflections. Fourier-expand both of them in $A$ with the cutoffs above. The central insertion for indices $p,q$ is \eqref{eq:block} with $n=p+q$. Indeed the two phases are evaluated at the same central position. On the real axis this identity follows by expanding the translated outer tests in the smooth topology and using the separated density. It also follows from the representative formula in Lemma~\ref{lem:slab}.

Pairing the two Fourier coefficients across this slab gives a holomorphic function on every smaller rectangle. Lemma~\ref{lem:cost} on one side and the ordinary Fourier bound on the other make the sum absolutely convergent. Take $h=c_*e^{-\mu Y_0}$ for each height in \eqref{eq:heights}. By uniqueness these extensions agree at different heights and on overlapping real charts. Consequently $Q$ is entire and, on $|\Im\theta|=Y=Y_0-2$,
\begin{equation}\label{eq:one}
 |Q(\theta)|\le C\exp\{(2\mu+o(1))Y\}.
\end{equation}
The real intervals cover the whole angular axis with a uniform interior margin. There are only eight frames modulo a full turn.

\subsection{Two centers in even order}\label{sec:two}
Place the central planar positions at $0$ and $(r,0)$, with $r>0$. Use tests $f_-,f_+$ with disjoint compact supports in the third coordinate. This still gives an open set of configurations for the final analytic continuation. Attach the negative-sector outer group to the first center and the positive-sector group to the second, using coordinates relative to the corresponding center. Denote the moment of the jointly rotated configuration by $Q_r(\theta)$. For a Gaussian probability density $g$ on the line with arbitrary mean and positive variance, define
\begin{equation}\label{eq:qg}
 Q_g(\theta)=\int_0^\infty Q_r(\theta)g(\log r)\frac{\dd r}{r} .
\end{equation}
The argument below also gives absolute convergence. Averaging the two middle labels independently would change the moment, so the change of variables \eqref{eq:correction} below corrects the central displacement.

For each $\theta$ use a normal at angle $\alpha\in(\pi/4)\Z$, so that $z=\theta-\alpha$ satisfies
\begin{equation}\label{eq:chart}
 \pi/32<\Re z<a_0 .
\end{equation}
These overlapping intervals cover the real line since their length exceeds $\pi/4$. For real $z$ put $u=r\sin z>0$. The displacement of the centers is $(u\cot z,u)$, and the weight in \eqref{eq:qg} becomes
\[
 b_z(u)\dd u=g(\log u-\log\sin z)\frac{\dd u}{u} .
\]
Use the branch of the logarithm real on the real interval, where the real part of $\sin z$ is positive. Take a smooth dyadic partition of unity $\sum_{R\in 2^\Z}\eta(u/R)=1$ on $u>0$, with $\eta$ supported in $(1/2,2)$. Fix $R$, $Y_0\ge2$, and put
\begin{equation}\label{eq:heven}
 h=c_*\min\{e^{-\mu Y_0}, R e^{-2Y_0}\} .
\end{equation}
Introduce two variables $A,B\in(-1,1)^2$ with weights $\rho(A),\rho(B)$. Place slabs of half-width $2h$ about planar origins $(0,0)$ and $(t,v)$. For each fixed pair of offsets change variables by
\begin{equation}\label{eq:correction}
 u=v+h(B_y-A_y),\qquad t=u\cot z-h(B_t-A_t).
\end{equation}
The inserted central positions $hA$ and $(t,v)+hB$ now differ by precisely $(u\cot z,u)$. The two outer groups are shifted by the respective offsets relative to their own slabs. Thus the real expression is an average of common translations of the desired configuration with $\dd u=\dd v$. Only $R/4<v<3R$ occurs if $c_*$ is sufficiently small.

In the Fourier expansion in $(A,B)$, the operator-valued factor inserted between the two slabs is
\begin{equation}\label{eq:kernel}
 K(A,B)=\eta(u/R)b_z(u)P(t-4h)U(v).
\end{equation}
Multiply by separate smooth cutoffs equal to one on the supports of $\rho$. Equations \eqref{eq:chart}--\eqref{eq:heven} imply $|\cot z|\le C$ and $\Re\cot z=\sin(2\Re z)/(2|\sin z|^2)\ge c e^{-2Y_0}$. Thus $\Re(t-4h)\ge c R e^{-2Y_0}$ on the support, after reducing $c_*$. Extend the kernel by zero off the cutoff region. Every derivative in $A,B$ falling on the semigroup costs at most a fixed constant per fixed order by $\|H^jP(s)\|\le C_j(\Re s)^{-j}$ and $h\le c_* R e^{-2Y_0}$. The tangential translation is independent of the offsets. For any fixed $l$ the Fourier coefficients satisfy, with $Y=|\Im z|$,
\begin{equation}\label{eq:kbound}
 \|K_{p,q}\|\le C_l (1+|p|+|q|)^{-l}R^{-1}
  \exp\{-c(\log R-Y)^2\} .
\end{equation}
Indeed $|\sin z|\asymp e^Y$, the imaginary part of its logarithm stays bounded, and $h/u$ is bounded. The Gaussian absorbs the polynomials from differentiation. The constants may depend on its parameters.

Here is the precise contraction rule. Expand the two edge vectors in $A,B$ with coefficients $W^-_i,W^+_j$ as in \eqref{eq:move}. For indices $i,j,p,q\in\Z^2$ integrate over $v$ the expression
\begin{equation}\label{eq:contraction}
 \mathcal B\left(D_{4h}(B_{-,i+p})^{\mathsf T}W^-_i,\ K_{p,q}D_{4h}(B_{+,j+q})W^+_j\right),
\end{equation}
where the labels $-,+$ mean the two central fields and $\mathsf T$ is the bilinear transpose. Sum over all four indices. Fix a real angle and a block, and fix $v$. Write $E_a(A)=e^{i\pi a\cdot A/2}$
and take Fourier coefficients with normalized Haar measure on the torus of
period four. Let $S(A,B,A',B')$ denote the scalar separated moment with
central positions $hA'$ and $(t,v)+hB'$, including the scalar weight
$\eta(u/R)b_z(u)$ and all the cutoffs in $A,B$. The outer groups are
centered at $hA$ and $(t,v)+hB$, and $t,u$ depend only on $A,B$ at fixed
$v,z$. Set $d\nu(A')=\rho(A')\,dA'$ and put
\[
 T_{a,b}(A,B)=\int E_a(A')E_b(B')S(A,B,A',B')\,d\nu(A')d\nu(B').
\]
Separation holds uniformly for the independent offsets in these compact
supports. Fourier inversion in the first two variables thus converges
absolutely and uniformly, including on the diagonal. It gives
\[
 \int S(A',B',A',B')\,d\nu(A')d\nu(B')
 =\sum_{a,b}\widehat T_{a,b}(a,b).
\]
In $T_{a,b}$ the middle labels are already smeared as in \eqref{eq:block}.
For fixed $a,b$, Lemma~\ref{lem:slab} permits Fourier integration of the
outer representatives in ordinary $L^4$ before applying these insertions.
The bilinear pairing gives $i+p=a$ and $j+q=b$, proving
\eqref{eq:contraction} after summation.

For the holomorphic extension, first fix $Y_0$ and hence $h$ in each block.
Take the decay orders in \eqref{eq:cost} and \eqref{eq:kbound} greater
than two and four, respectively. On $|\Im z|<Y_0-1$, summing absolute
values and integrating over $v$ costs at most
\[
 C h^{-4} J^{o(1)}e^{-c(\log R-Y)^2}
\]
per block. This gives local normal convergence. Both slab actions are limits on the specified boundary vectors. At real angles the limits agree with the representatives by ordinary $L^4$ approximation.  

On the contours $Y=Y_0-2=\mu^{-1}\log(J/(2K_0))-2$ we have
\[
 h^{-1}\le C e^{\mu Y}\left(1+e^{Y-\log R}\right).
\]
After division by $e^{4\mu Y}J^{o(1)}$ the absolute sum is uniformly bounded on these contours. Indeed any fixed power of $1+e^{Y-\log R}$ is absorbed by the Gaussian and the sum of a translated Gaussian over $(\log 2)\Z$ is uniformly bounded. Normal convergence is only needed on compact subsets. For the real integral the minimum separation stays bounded below for every $r>0$. Indeed the middle tests have disjoint third-coordinate supports, and in the unrotated frame the outer groups lie strictly to the left and right. The uniform density bound in Section~\ref{sec:regularity} therefore gives absolute convergence of \eqref{eq:qg} and allows concentration of the Gaussian later.

For each chart sum over all dyadic $R$ before changing charts. A single real summand carries a cutoff in $r\sin(\theta-\alpha)/R$ and can depend on the chart. The partition of unity gives the same $Q_g$ on real overlaps after summation. The chart rectangles overlap in connected sets containing real intervals, so uniqueness on overlaps and for different heights gives an entire function. Its bound is
\begin{equation}\label{eq:two}
 |Q_g(\theta)|\le C\exp\{(4\mu+o(1))Y\} .
\end{equation}

\subsection{Eliminating the angular modes}
Cubic symmetry gives real period $\pi/2$. Move the contour for frequency $n\in 4\Z\setminus\{0\}$ to imaginary part $-\operatorname{sgn}(n)Y$ along the sequence above. The factor $e^{-|n|Y}$ and $2\mu=12/5<4$ give constancy in odd order. In even order $4\mu=24/5<8$ leaves only $0,4,-4$. In particular the angular estimate alone allows a fourth harmonic.

First concentrate the log Gaussian at any real center, using the uniform real-axis bound for the tails. Then shrink the third-coordinate tests and the outer tests to points. These operations preserve the vanishing real Fourier coefficients. In odd order relative outer positions fill open sectors. In even order the central planar displacement initially lies on a ray. Since a Fourier coefficient only acquires a phase under common rotation of the configuration, we can rotate this ray through an open interval. After translations we have in both cases a nonempty open set. Each coefficient is real analytic on $\mathcal C_k$ by the uniform derivative estimates of Section~\ref{sec:regularity} on compact rotation orbits. Connectedness extends the vanishing coefficients to all separated configurations.

\begin{lemma}[Two reflection planes]\label{lem:two-mirrors}
At a fixed even order $k=2s$, assume all separated moment densities $F$ of labelled configurations have the form
\begin{equation}\label{eq:band}
 F(R_\theta P)=\sum_{n=0,\pm4}c_n(P)e^{in\theta}.
\end{equation}
Under the symmetries and positivity of Theorem~\ref{thm:sep}, $c_{\pm4}$ vanish identically.
\end{lemma}
\begin{proof}
Let $P,Q$ be arbitrary internally distinct lists of $s$ labelled points in $t>0$. Write $\Theta(t,y,w)=(-t,y,w)$. On a small symmetric interval $I$ about zero, both rotated lists stay on the positive side. For $A,B\in\{P,Q\}$ and $x,y\in I$ the two kernels
\[
 K_\alpha(A,x;B,y)=F(R_\alpha\Theta R_x A, R_\alpha R_y B),\qquad \alpha=0,\pi/4,
\]
are positive semidefinite. Here $F$ uses the labels of the lists in that entry. Use reflection $R_\alpha\Theta R_{-\alpha}$ and approximate each point by a unit-mass radial test. Each finite Gram matrix converges entrywise since the two lists are separated by the plane and each list is internally separated. This uses only reflected test products.

Take Gram realizations $v_0,v_1$ for the two kernels and define
\[
 V_A(x)=2^{-1/2}\big(v_0(A,x),v_1(A,x)\big),\qquad S=\diag(I,-I).
\]
Set $b=(x+y)/2$, $d=(y-x)/2$. The configuration in $K_\alpha$ equals $R_{\alpha+d}(\Theta R_b A,R_b B)$. Thus
\[
 \ip{V_A(x)}{V_B(y)}=c_0(\Theta R_b A,R_b B),
\]
since rotating by $\pi/4$ reverses the sign of both fourth harmonics. This is a smooth function of $x+y$. The Taylor argument of Lemma~\ref{lem:wide} gives a holomorphic vector on $\Re z\in I$ with $\|V_A(iY)\|=\|V_A(0)\|$. Smoothness of the vectors follows already from smoothness of the diagonal-list Gram kernel by taking inner products of difference quotients of each order, which makes them Cauchy.

The half-difference of the kernels at $x=-u,y=u$ reads
\[
 \ip{V_P(-u)}{S V_Q(u)}=c_4(\Theta P,Q)e^{4iu}+c_{-4}(\Theta P,Q)e^{-4iu} .
\]
The inner product is conjugate linear in the first entry. Continue the left side as $\ip{V_P(-\bar z)}{S V_Q(z)}$. On the imaginary axis both arguments equal $iY$, so the left side stays bounded. Letting $Y$ go to both ends of the real line forces both coefficients to vanish. A translation and a permutation of labelled points put any configuration with a strict middle gap into the required form. Such configurations are dense. Continuity completes the proof.
\end{proof}

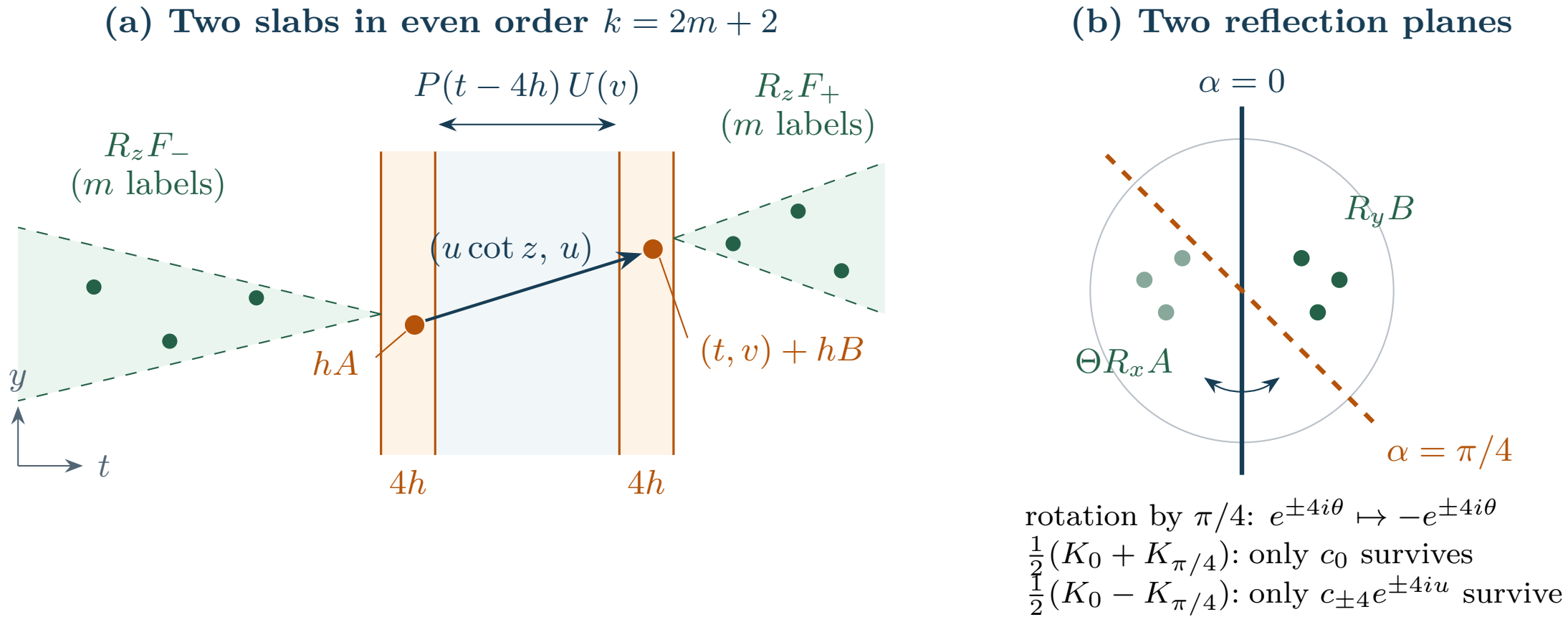
\begin{figure}[tbp]
\centering
\begin{minipage}[t]{0.57\textwidth}
\centering
\panel{(a) Two slabs in even order $k=2m+2$}
\begin{tikzpicture}[x=1mm, y=1mm]
  \fill[inklight!70] (2.5,-14) rectangle (19.5,14);
  \foreach \c in {0,22} {
    \fill[accentlight] (\c-2.5,-14) rectangle (\c+2.5,14);
    \draw[accent, semithick] (\c-2.5,-14) -- (\c-2.5,14) (\c+2.5,-14) -- (\c+2.5,14);
    \node[accent] at (\c,-16.5) {$4h$};
  }
  \draw[<->, ink] (2.8,16.5) -- (19.2,16.5);
  \node[ink, above] at (11,17) {$P(t-4h)\,U(v)$};

  \fill[sagelight] (-2.5,-1) -- (-36,7) -- (-36,-9) -- cycle;
  \draw[sage, dashed] (-2.5,-1) -- (-36,7) (-2.5,-1) -- (-36,-9);
  \foreach \p in {(-14,0.5),(-22,-3.5),(-29,1.5)} \fill[sage] \p circle (0.7);
  \node[sage, align=center] at (-24,12.5) {$R_zF_-$\\[-1pt]($m$ labels)};

  \fill[sagelight] (24.5,6) -- (44,13) -- (44,-1) -- cycle;
  \draw[sage, dashed] (24.5,6) -- (44,13) (24.5,6) -- (44,-1);
  \foreach \p in {(30,5.5),(36,8.5),(40,3)} \fill[sage] \p circle (0.7);
  \node[sage, align=center] at (36,18) {$R_zF_+$\\[-1pt]($m$ labels)};

  \fill[accent] (0.6,-2) circle (0.9);
  \node[accent, anchor=east] at (-3.2,-5.5) {$hA$};
  \draw[accent] (-0.2,-2.6) -- (-3,-5);
  \fill[accent] (22.6,5) circle (0.9);
  \node[accent, anchor=west] at (25.5,-4.5) {$(t,v)+hB$};
  \draw[accent] (23.2,4.2) -- (25.8,-3.2);
  \draw[->, ink, thick] (1.6,-1.6) -- (21.6,4.6);
  \node[ink] at (9.5,5) {$(u\cot z,\,u)$};

  \draw[->, slate] (-36,-15) -- (-30,-15) node[right, text=slate] {$t$};
  \draw[->, slate] (-36,-15) -- (-36,-9.5) node[above, text=slate] {$y$};
\end{tikzpicture}
\end{minipage}\hfill
\begin{minipage}[t]{0.41\textwidth}
\centering
\panel{(b) Two reflection planes}
\begin{tikzpicture}[x=1mm, y=1mm]
  \draw[slate!40] (0,0) circle (14);
  \draw[ink, very thick] (0,-17) -- (0,17);
  \node[ink, above] at (0,17) {$\alpha=0$};
  \draw[accent, very thick, dashed] (-12.5,12.5) -- (12.5,-12.5);
  \node[accent, anchor=north west] at (12,-12) {$\alpha=\pi/4$};

  \foreach \p in {(5.5,3),(9,1),(7,-2)} \fill[sage] \p circle (0.75);
  \foreach \p in {(-5.5,3),(-9,1),(-7,-2)} \fill[sage!55] \p circle (0.75);
  \node[sage, anchor=south west] at (8,4.5) {$R_yB$};
  \node[sage, anchor=north east] at (-5,-4) {$\Theta R_xA$};
  \draw[<->, ink] (-3.5,-8) to[bend right=35] (3.5,-8);
\end{tikzpicture}

\smallskip
{\scriptsize
\begin{tabular}{@{}r@{\;}l@{}}
\multicolumn{2}{@{}l@{}}{rotation by $\pi/4$: $e^{\pm4i\theta}\mapsto-e^{\pm4i\theta}$}\\
$\tfrac12(K_0+K_{\pi/4})$: & only $c_0$ survives\\
$\tfrac12(K_0-K_{\pi/4})$: & only $c_{\pm4}e^{\pm4iu}$ survive
\end{tabular}}
\end{minipage}
\caption{\textbf{The angular induction and the two reflection planes (Section~\ref{sec:ang}).}
(a) In even order two outer groups of $m$ labels lie in narrow sectors on either side of two slabs of width $4h$, each carrying one truncated middle insertion. The offsets $hA,hB$ and the change of variables \eqref{eq:correction} keep the displacement of the middle labels exactly equal to $(u\cot z,u)$. The angular moment then grows at most like $e^{4\mu|\Im z|}$ with $4\mu=24/5<8$. In odd order $k=2m+1$ a single slab carries the only middle label and the growth rate is $2\mu=12/5<4$.
(b) Lemma~\ref{lem:two-mirrors}. A rotation by $\pi/4$ reverses the sign of both fourth harmonics. The half-sum of the reflection-positive kernels for the coordinate plane and the face-diagonal plane therefore contains only $c_0$ and gives a holomorphic vector of constant norm on the imaginary axis. The half-difference contains only the fourth harmonics, and its boundedness on the imaginary axis forces $c_{\pm4}=0$.}
\label{fig:angular}
\end{figure}

Applying Lemma~\ref{lem:two-mirrors} at the current even order closes the induction (see Figure~\ref{fig:angular} for the slab geometry and two-plane cancellation). Coordinate permutations give the other planar rotations, and the coordinate reflections then give spatial $\OO(3)$. The proof uses both planes for the same joint law.

\section{Rotations on the collision diagonals}\label{sec:contact}

\begin{theorem}[Full moments and laws]\label{thm:full}
Under the hypotheses of Theorem~\ref{thm:sep}, all mixed moment distributions, including any diagonal terms, are invariant under spatial $\OO(3)$. If the joint law is determined by its test moments, it is invariant as well.
\end{theorem}

\begin{proof}
We prove the moment assertion by induction on the number of slots, simultaneously for all finite families in Theorem~\ref{thm:sep}. A label obtained by merging two slots must satisfy \eqref{eq:mombd} and \eqref{eq:polar} and preserve the joint symmetries and reflection positivity. We require neither a linear bound in the moment order nor moment determinacy for that label. The one-slot assertion follows from stationarity.

\paragraph{A local quadratic observable.}
Choose a real radial function $\kappa\in C_c^\infty(B(0,1))$ with $\kappa(0)=1$. For any two labels $i,j$, possibly equal, define
\begin{equation}\label{eq:Y}
 Y_\epsilon(f)=\langle X_i\otimes X_j, f(u)\kappa((u-v)/\epsilon)\rangle .
\end{equation}
There is no volume normalization. Choose a smooth cutoff $0\le\chi\le1$ equal to one on the $\epsilon$-neighbourhood of $\supp f$ and supported in its $2\epsilon$-neighbourhood. Writing $e_\xi(u)=e^{i\xi\cdot u}$, Fourier inversion gives
\begin{equation}\label{eq:Yfourier}
 Y_\epsilon(f)=(2\pi)^{-3}\int \widehat\kappa(\xi)
 X_i(fe_{\xi/\epsilon})X_j(\chi e_{-\xi/\epsilon})\,\dd\xi .
\end{equation}
For fixed $\epsilon$ the integral converges in the smooth test topology before evaluation. By \eqref{eq:mombd}, H\"older and integrability of $\widehat\kappa$, it also converges in each finite $L^r(\PP)$, and
\[
 \sup_{0<\epsilon<1}\|Y_\epsilon(f)\|_r\le C_{K,r}\|f\|_\infty,\qquad \supp f\subset K.
\]
On the canonical space of the fields choose a single sequence $\epsilon\downarrow0$ giving weak $L^2(\PP)$ convergence on countably many real tests, dense in the supremum norm among smooth tests on each box of an exhaustion. The bound extends weak convergence to all tests, giving a linear map $Y$ with \eqref{eq:mombd} by duality against bounded variables. It has a random distribution version. Indeed after localization by a smooth cutoff on a torus, each Fourier mode has uniformly bounded second moment. The weights $(1+|n|^2)^{-2}$ are summable in dimension three, giving an $H^{-2}$ version almost surely. Smooth Fourier expansions identify its evaluations in $L^2(\PP)$. On overlaps where the cutoffs equal one, a countable set dense in the smooth test topology identifies the versions almost surely.

For any fixed composition $g$ of translations and signed coordinate permutations, the measure-preserving action on the canonical space induces a unitary $U_g$ with $U_g X_i(f)=X_i(g f)$. Radiality yields $U_gY_\epsilon(f)=Y_\epsilon(g f)$ and weak convergence gives the same relation for $Y$. This gives joint invariance and includes every allowed reflection $\Theta$.

Let $\mathcal F_+$ be the completed $\sigma$-field of the original family in the corresponding open half-space. For $f$ supported there, both factors in \eqref{eq:Yfourier} are local to that half-space for sufficiently small $\epsilon$. Thus $Y(f)\in L^2(\mathcal F_+)$ by weak closedness. Every bounded positive-side cylinder $A$ of the enlarged family belongs to this same space, and its reflected conjugate is $U_\Theta\overline A$. Hence $\E[(U_\Theta\overline A)A]\ge0$ by Section~\ref{sec:rp}.

Fix $J$ from \eqref{eq:polar} and disjoint tests $f_d$ in $K$ with $\|f_d\|_\infty\le1$. Choose the $\epsilon_d$ individually small enough that the cutoffs $\chi_d$ are pairwise disjoint in a fixed enlarged box $K'$. Applying \eqref{eq:Yfourier} separately and grouping the factors by column gives
\[
 \left\|\prod_{d=1}^J Y_{\epsilon_d}(f_d)\right\|_r^{1/J}
 \le (2\pi)^{-3}\|\widehat\kappa\|_1 A_{i,2r,J}(K')A_{j,2r,J}(K').
\]
This uses Minkowski and H\"older, with no separation needed between the two columns, even when $i=j$. Pair the product with a bounded variable of $L^{r/(r-1)}$ norm at most one and take the limits one factor at a time along the chosen sequence. At each step the other $J-1$ factors, including any already replaced by $Y$, have bounded $L^{2(J-1)}$ norms for fixed $J$. Their product times the dual variable lies in $L^2$. Taking the supremum first over these dual variables and then over the tests gives \eqref{eq:polar} for $Y$ along the original sequence of $J$. Only the choice of the $\epsilon_d$ depends on the minimum separation. This argument can be repeated after any finite number of mergers.

\paragraph{Recovering the entire diagonal contribution.}
Fix $O\in\OO(3)$ and let $T$ be the difference between a $k$-slot moment and its transform by $O$. By Theorem~\ref{thm:sep} its support consists of configurations with at most $k-1$ distinct locations. Suppose inductively the support has at most $l$ locations, and fix a configuration with exactly $l<k$. Choose disjoint small open boxes about these locations, one box for each group of coincident points. In this product neighbourhood no group can split on the support. Choose two slots $u,v$ of one nonsingleton group. Fix the other tests inside their boxes and denote their product of evaluations by $W$, and the rotated product by $W_O$.

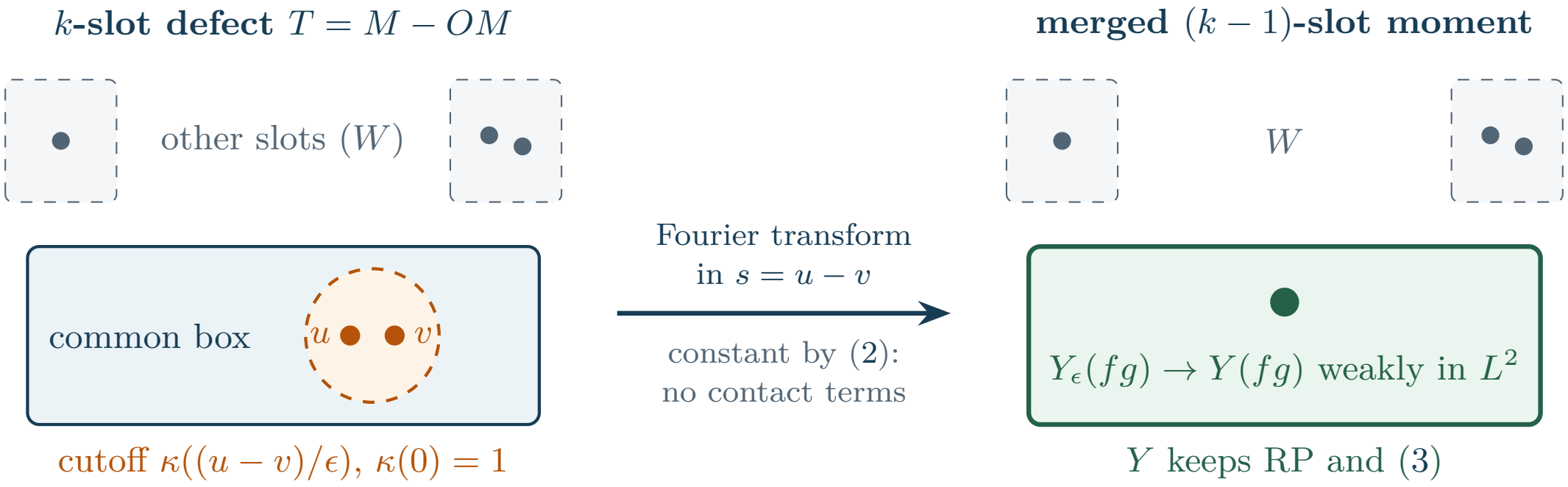
\begin{figure}[tbp]
\centering
\begin{tikzpicture}[x=1mm, y=1mm,
  other/.style={fill=slatelight, draw=slate, dashed, rounded corners=2pt},
  ttl/.style={font=\footnotesize\bfseries, text=ink}]
  \node[ttl] at (25,34) {$k$-slot defect $T=M-OM$};
  \draw[other] (0,18) rectangle (10,29);
  \fill[slate] (5,23.5) circle (0.8);
  \draw[other] (40,18) rectangle (50,29);
  \fill[slate] (43.5,24) circle (0.8) (46.5,23) circle (0.8);
  \node[slate] at (25,23.5) {other slots ($W$)};

  \fill[inklight, draw=ink, thick, rounded corners=3pt] (2,-2) rectangle (48,14);
  \fill[accentlight, draw=accent, thick, dashed] (33,6) circle (6);
  \fill[accent] (31,6) circle (0.9) node[left=0.4mm, text=accent] {$u$};
  \fill[accent] (35,6) circle (0.9) node[right=0.4mm, text=accent] {$v$};
  \node[ink] at (13,6) {common box};
  \node[accent, below] at (25,-2.5) {cutoff $\kappa((u-v)/\epsilon)$, $\kappa(0)=1$};

  \draw[->, ink, very thick] (55,8) -- (85,8);
  \node[ink, align=center, above] at (70,9) {\scriptsize Fourier transform\\[-1pt]\scriptsize in $s=u-v$};
  \node[slate, align=center, below] at (70,7) {\scriptsize constant by \eqref{eq:mombd}:\\[-1pt]\scriptsize no contact terms};

  \node[ttl] at (115,34) {merged $(k-1)$-slot moment};
  \draw[other] (90,18) rectangle (100,29);
  \fill[slate] (95,23.5) circle (0.8);
  \draw[other] (130,18) rectangle (140,29);
  \fill[slate] (133.5,24) circle (0.8) (136.5,23) circle (0.8);
  \node[slate] at (115,23.5) {$W$};

  \fill[sagelight, draw=sage, very thick, rounded corners=3pt] (92,-2) rectangle (138,14);
  \fill[sage] (115,9) circle (1.3);
  \node[sage] at (115,3) {$Y_\epsilon(fg)\to Y(fg)$ weakly in $L^2$};
  \node[sage, below] at (115,-2.5) {$Y$ keeps RP and \eqref{eq:polar}};
\end{tikzpicture}
\caption{\textbf{Collision diagonals (Theorem~\ref{thm:full}).}
The rotational defect $T=M-OM$ of a $k$-slot moment is supported on configurations with at most $l<k$ distinct locations. Near such a configuration two colliding slots $u,v$ share a common box, while the other slots, with product $W$, stay in disjoint boxes. The bound \eqref{eq:mombd} makes the Fourier transform of $T$ in $s=u-v$ constant, which rules out derivatives of the delta function. The two slots can therefore be replaced by the local quadratic observable $Y_\epsilon(fg)$. Its weak limit $Y(fg)$ is a new label with the same symmetries, reflection positivity and moment bound \eqref{eq:polar}, so the $(k-1)$-slot case gives $\E[Y(fg)W]=\E[Y(O(fg))W_O]$.}
\label{fig:collision}
\end{figure}

Write $B(f,g)=T(f,g,\ldots)$ for the two remaining slots in the common box. Pairing $T$ with $f(u)g(v)\varphi(u-v)$ and the fixed tests defines a distribution in $s=u-v$ supported at zero. If its order is $m$, it depends only on derivatives of $\varphi$ through order $m$ at zero. Indeed, when these vanish, multiplying $\varphi$ by a fixed cutoff equal to one near zero rescaled to radius $d$ leaves the pairing unchanged and gives a $C^m$ norm of $o(1)$ as $d\downarrow0$ by Taylor's formula. Thus its Fourier transform is a polynomial. On real frequencies it is bounded by \eqref{eq:mombd} and H\"older, as opposite phases preserve both supremum norms, also after rotation. Hence the polynomial is constant, giving
\[
 B(fe_\xi,ge_{-\xi})=B(f,g)\qquad(\xi\in\R^3).
\]
Choose a smooth cutoff $\chi$ in the common box equal to one near $\supp f\cup\supp g$. Substituting $\chi e_\xi$ for the second test gives $B(f,\chi e_\xi)=B(fe_\xi,\chi)$. Integrating against $(2\pi)^{-3}\widehat g(\xi)\dd\xi$ gives the exact identity $B(f,g)=B(fg,\chi)$. Applying the constant-polynomial identity to $fg,\chi$ allows insertion of $\kappa((u-v)/\epsilon)$ without changing this value, since $\kappa(0)=1$. For small $\epsilon$ the cutoff is then redundant. Radiality gives the same kernel in the rotated pairing, so
\[
 B(f,g)=\E[Y_\epsilon(fg)W]-\E[Y_\epsilon(O(fg))W_O].
\]
Since $W,W_O\in L^2$, along the selected sequence the right side tends to
\[
 \E[Y(fg)W]-\E[Y(O(fg))W_O]=0
\]
by the full $(k-1)$-slot assertion on the extended family, even if other slots still coincide (see Figure~\ref{fig:collision}). Products of tests determine distributions on product boxes. Descending from $l=k-1$ to $l=1$ proves $T=0$ everywhere. Moment determinacy for the original family gives the law assertion.
\end{proof}

\section{From lattice estimates to field laws}\label{sec:transfer}
This section reduces the hypotheses of Theorem~\ref{thm:intro} for lattice models to a single moment bound for weighted block sums of the spins.

\begin{proposition}\label{prop:transfer}
Assume that the spin law in \eqref{eq:norm} is stationary, cubic invariant, and reflection positive in all lattice site planes of the indicated directions. Assume $g\ge0$. For every fixed $A\ge1$ suppose the following holds uniformly in $n$, for all real coefficients supported in $Q_{\lceil An\rceil}$ and each spin component $j$,
\begin{equation}\label{eq:blockbound}
 \left\|\sum_x c_x S_x^j\right\|_p\le C_A p\sqrt{\chi_n}\left(\sum_x c_x^2\right)^{1/2},\qquad p\ge2 .
\end{equation}
Then $\Phi_n$ is tight, all its limits satisfy Theorem~\ref{thm:intro} and are nonzero, and all mixed test moments converge along each convergent subsequence. With axial bond reflection positivity as well, \eqref{eq:defect} and \eqref{eq:rawdiff} below hold. These conclusions apply along any sequence of scales on which the bound is assumed.
\end{proposition}
\begin{proof}
First, $\chi_{\lceil An\rceil}\le C_A\chi_n$. Indeed for $m=\lceil An\rceil$ the second moment of the vector sum on $Q_{2m}$ is at least $|Q_m|\chi_m$ by nonnegativity. Partition into a bounded number of boxes of diameter at most $n$ in the maximum norm. Each box contributes at most its volume times $\chi_n$ to its own second moment. Apply Cauchy--Schwarz to the sum. For $c$ supported in $Q_m$, the uncentered second moment satisfies
\[
 \E\left|\sum_x c_x S_x^j\right|^2
 \le \E\left|\sum_x c_x S_x\right|^2
 \le \sum_{x,y}|c_x c_y|g(y-x)
 \le \chi_{2m}\sum_x c_x^2 \le C_A\chi_n\sum_x c_x^2 .
\]
Here the row-sum bound follows from $2|c_x c_y|\le c_x^2+c_y^2$.
This includes the squared mean in a magnetized state and suffices for
tightness and passage of symmetries.

Apply the estimate to smooth cutoffs times Fourier modes in each fixed cube. The expected squared local $H^{-s}$ norm is uniformly bounded for $s>3/2$, since $\sum_{j\in\Z^3}(1+|j|^2)^{-s}<\infty$. Compact embedding in $H^{-t}$ for $t>s$, followed by exhaustion, gives tightness. Equivalently use nested cutoffs on tori of increasing size and take a joint subsequence, preserving agreement of restrictions. On fixed smooth tests, lattice shifts and site mirrors approximating continuum shifts and mirrors give errors tending to zero in $L^2$ by the same estimate. Supports strictly on one side stay there. Hence covariance of the law under translations and the cubic group, and positivity for bounded continuous cylinder functions, pass to each limit. Bounded measurable cylinder functions follow by $L^2$ approximation.

The Riemann sums of squares in \eqref{eq:blockbound} give the continuum moment bound. Higher orders give uniform integrability for every fixed product by H\"older's inequality. The lower bound for the second moment of a sum on $Q_{2n}$, applied to a nonnegative test equal to one there in scaled coordinates, shows that every limit is nonzero. Apply Theorem~\ref{thm:intro}. We prove the lattice assertions separately below.
\end{proof}

We record two useful alternatives. In the first, $W$ denotes the conditional mean of $S_0$ given the translation-invariant events.
\begin{lemma}\label{lem:regimes}
For stationary unit spins $a_n\to8\E|W|^2$. If the limit is positive, $\Phi_n(f)$ tends in every finite $L^p$ to $W(8\E|W|^2)^{-1/2}\int f$. For the zero-field sphere model of any dimension put $c_N=\min\{\tanh\beta,\beta/\sqrt N\}$. If $6c_N<1$, there is a unique state, and \eqref{eq:blockbound} holds.
\end{lemma}
\begin{proof}
The mean ergodic theorem on growing cubes gives the first assertion after taking the dot product with $S_0$. The same theorem for rectangular boxes and step approximation proves the weighted version. Boundedness upgrades the convergence to every finite moment.

For the second assertion the one-site conditional law changes by at most $\tanh\beta$ in total variation if a single neighbour changes. Indeed the log density ratio has oscillation at most $4\beta$, so for any event with respective probabilities $p,q$, $p(1-q)\le e^{4\beta}q(1-p)$, and maximizing the difference gives this bound. A dimension-dependent bound follows by tilting the uniform sphere measure by $\exp(h\cdot s)$. Write $Z_N(r)$ for its normalizing constant, $r=|h|$. By spherical integration
\[
 Z_N(r)=\sum_{k\ge0}a_k r^{2k},\qquad a_k=\frac{1}{2^k k!\prod_{j=0}^{k-1}(N+2j)},\qquad
 \frac{Z_N'(r)}{r Z_N(r)}=\frac{\sum_k a_k r^{2k}/(N+2k)}{\sum_k a_k r^{2k}}.
\]
The ratio is nonincreasing by the covariance inequality for a decreasing function of $k$ and $k$ itself, and is bounded above by $1/N$. Thus both the tangential eigenvalue $(\log Z_N)'/r$ and the radial eigenvalue $(\log Z_N)''$ of the covariance matrix are at most $1/N$, also at zero by continuity. The derivative of an event probability along a unit field direction is a covariance, bounded by $1/(2\sqrt N)$ by Cauchy--Schwarz. Changing one neighbour changes $h$ by at most $2\beta$. This gives the other bound in $c_N$.

Put $C_{xy}=c_N\one_{x\sim y}$. In a finite region one may update a uniformly chosen free site in two copies by maximal coupling. In a stationary coupling, disagreement probabilities are bounded by $C$ times the disagreement vector including prescribed boundary differences. Such a coupling follows by averaging the coupled updates, or by iterating the linear inequality from arbitrary coupled initial samples with the Gibbs marginals. The matrix series $D=\sum_{l\ge0}C^l$ bounds the effect of a changed site. The contribution of boundaries receding to infinity tends to zero by the geometric row-sum bound. This proves uniqueness. In a finite free box, reveal the sites successively. Conditional means of $\sum c_xS_x^j$ after changing the revealed spin at $y$ differ by at most $2\sum_x D_{xy}|c_x|$. The martingale bounded-differences estimate and $\|D\|_{2\to2}\le(1-6c_N)^{-1}$ give the required $\sqrt p$ bound. The finite free means vanish and $\chi_n\ge1$ by the nonnegative expansion below. Take the thermodynamic limit.
\end{proof}

\section{Pointwise angular comparison on the lattice}\label{sec:raw}
We prove the lattice assertion of Proposition~\ref{prop:transfer}. For any fixed $k$ and fixed components $j_i$, write
\[
 F_n(x_1,\ldots,x_k)=a_n^{-k/2}\E\prod_i S_{x_i}^{j_i} .
\]
For any compact $K\subset\mathcal C_k$ and fixed rounding allowance $C>0$, we claim
\begin{equation}\label{eq:defect}
 \sup\big\{|F_n(X)-F_n(Y)|\ :\ \ X/n\in K,\ O\in\OO(3),\ |Y-OX|\le C\big\}\longrightarrow0 .
\end{equation}
Here $X,Y$ are integer tuples, and $O$ acts on all sites simultaneously. An empty supremum is taken as zero. We use site and axial bond reflection positivity. In fact, for the interpolation and identification steps, the only moment estimates needed are
\begin{equation}\label{eq:fixed}
 \left\|(n^3\chi_n)^{-1/2}\sum_x c_x S_x^j\right\|_p\le C_{p,A}\|c\|_\infty,
 \qquad \supp c\subset Q_{\lceil An\rceil},
\end{equation}
for each fixed $p\ge2$, immediate from \eqref{eq:blockbound}. The same estimates hold on translates and for complex coefficients up to a constant. To deduce \eqref{eq:defect} one also needs rotational invariance of each limiting moment.

Write $p_b(x)=b\cdot x$ for a signed coordinate or face-diagonal
integer vector $b$, and put $d=b\cdot b\in\{1,2\}$. At integer height
$h$ the reflection is
\[
 \theta_h x=x+2(h-p_b(x))b/d .
\]
Let $\Theta_h$ act on observables by reflecting their sites, and let
$\tau_y$ move their sites by $y$. Use the reflection space generated by observables supported on $p_b>h$. All representatives below, including their smeared versions, stay strictly inside that half-space for sufficiently large $n$. Then $T[A]=[\tau_b A]$ is a self-adjoint contraction by the
iteration in Section~\ref{sec:rp}. Moreover, by stationarity,
\[
 ([A],T[A])=\E[(\Theta_h\overline A)\tau_b A]
           =\E[(\Theta_{h-d/2}\overline A)A]\ge0 .
\]
This uses axial bond positivity for $d=1$. For $d=2$ a step raises
the height by two and the new mirror is the site plane at $h-1$.
There is no parity restriction on the gap.

Split a configuration $X$ into nonempty lower and upper sets $L,R$ with
$\min_R p_b-\max_L p_b\ge\delta n$. Choose $h$ nearest the midpoint
of these extreme heights and $\ell=\lfloor\delta n/(8d)\rfloor$.
Write $P_I=\prod_{i\in I}a_n^{-1/2}S_{x_i}^{j_i}$ and set
\[
 A=[\tau_{-\ell b}\Theta_h P_L],\qquad
 B=[\tau_{-\ell b}P_R],\qquad v_i=b\one_{i\in R}.
\]
For integral $j$ with $2\ell+j\ge0$, reflection followed by a common
translation by $-\ell b$ gives
\begin{equation}\label{eq:mesh}
 F_n(X+jv)=(A,T^{2\ell+j}B).
\end{equation}
Indeed $\Theta_h\tau_{-\ell b}\Theta_h=\tau_{\ell b}$, so the two
products before the common translation are $\tau_{\ell b}P_L$ and
$\tau_{(\ell+j)b}P_R$. Both representatives in $A,B$ have height at
least $h+\delta n/4$ for large
$n$. We apply this identity after smearing each label over a small box about its site, at most $\delta n/16$ in projected radius. Replace each normalized spin by
\[
 n^{-3}a_n^{-1/2}\sum_{z\in\Z^3} c_i(z) S^{j_i}_{x_i+z},
 \qquad |c_i(z)|\le1,\quad \supp c_i\subset Q_{\lceil An\rceil} .
\]
The reflection identity is unchanged, using the bilinear form for complex coefficients. The two norms are bounded by ordinary $L^2$ norms and hence by H\"older and \eqref{eq:fixed}. The multiplier $t^{2\ell+nz}$ on $0<t\le1$, set to zero at $t=0$, gives a uniformly bounded holomorphic interpolation at $z=j/n$ for $|z|<\delta/(16d)$ and $n$ large, since $\Re(2\ell+nz)>0$. Common translations have the constant interpolation.

The one-point case is constant in space and bounded by \eqref{eq:fixed} applied to a box average. For
$k\ge2$ put $D=3k$ and fix $x^0\in\mathcal C_k$. Use the cuts of
Section~\ref{sec:regularity} with integer directions $v_1,\ldots,v_J$.
For each pair and each coordinate choose a cut separating the pair
whose normal has a nonzero component in that coordinate. Such a cut
exists by adding or subtracting a largest differing coordinate if
needed, then taking an empty gap between consecutive distinct
heights. For $X/n$ near $x^0$ we preserve positive scaled pair
separations and all the chosen gaps under offsets in a small box
about zero and shifts
$\sum_j s_jv_j$, $|s_j|\le u$, including partial shifts. Choose $u$
small enough that the interpolation disks for each original cut
contain $|z|\le8u$ with the other parameters fixed at real mesh
values. Every coordinate difference at $x^0+\sum_j s_jv_j$ is a
nonconstant affine function of $s$. Avoiding finitely many hyperplanes
gives closed intervals $I_j\subset(-u,u)$ of positive length on whose
product all three coordinate orderings are strict with a fixed margin.
Shrink the neighbourhood and the offset box to preserve this margin.
We use $s_j\in n^{-1}\Z$ for real lattice shifts throughout.

We prove that on a fixed complex polydisk about $x^0$ the data
$X/n\mapsto F_n(X)$ admit uniformly bounded holomorphic interpolants.
Write $\Delta_w f(Y)=f(Y+w)-f(Y)$ and let $\Delta^\alpha$ denote
products of forward coordinate differences in $\Z^D$. We first show
that for some $C,\sigma>0$, uniformly near $x^0$,
\begin{equation}\label{eq:rawdiff}
 n^m|\Delta^\alpha F_n(X)|\le C^{m+1}m!,\qquad
 m=|\alpha|\le\sigma n .
\end{equation}

For $1\le q\le c n$ take cutoffs $0\le\psi_q\le1$ as in
Section~\ref{sec:regularity}, supported strictly inside the offset
box, equal to one on a fixed smaller box about zero, with derivatives
of order $j\le q$ bounded by $(Cq)^j$. Take $c>0$ so small that the
$2q/n$-neighbourhood of the support in maximum norm is still inside
the offset box.
For $Y=X+n\sum_j s_jv_j$ and $\xi\in[-\pi n,\pi n]^D$ put
\[
 H(Y,\xi)=n^{-D}\sum_{Z\in\Z^D}
 F_n(Y+Z)\psi_q(Z/n)e^{-i\xi\cdot Z/n},\qquad R=|\xi|_\infty .
\]
Writing $H_\psi$ for the same expression with a general cutoff, a product cutoff gives exactly the smeared form of \eqref{eq:mesh}, with coefficient phases moving with the centers. Thus $|H|\le C$ on the complex disk in any one original shift parameter with the others at real mesh values. For general product factors the bound is multiplied by the product of their supremum norms.

First take all $s_j\in I_j$. For a coordinate suffix $w$ let $E_w$ shift $Y$ by $w$, $R_w\psi(u)=\psi(u-w/n)$ and $z=e^{i\xi\cdot w/n}$. Reindexing gives $E_w H_\psi=zH_{R_w\psi}$, whence
\[
 (z-1)^q H_{\psi_q}=\sum_{j=0}^q \binom qj (-z)^j(E_w-1)^{q-j}H_{(R_w-1)^j\psi_q}.
\]
The cutoff on the right is a sum of product functions whose products of supremum norms sum to at most $(Cq/n)^j$. Indeed telescope each difference over the shifted scalar coordinates. There are at most $D^j$ choices, and an order-$a$ difference on a factor costs $(Cq/n)^a$ by integrating its derivatives. All supports retain the gap. On the smeared form the remaining difference of order $a=q-j$ has spectral multiplier $t^{2\ell}(t-1)^a$, of modulus at most $(Cq/n)^a$ since $\ell\ge c'n$. For common translations it vanishes at positive order. Consequently
\[
 |e^{i\xi\cdot w/n}-1|^q |H(Y,\xi)|\le C(Cq/n)^q .
\]
Each configuration unit vector $e$ is the difference
of two consecutive suffixes, including the full and empty suffixes.
For $e$ attaining $R$, at least one of these suffixes satisfies
\[
 |e^{i\xi\cdot w/n}-1|\ge\tfrac12|e^{i\xi\cdot e/n}-1|
 \ge R/(\pi n).
\]
This estimate holds up to the boundary of the frequency cube.
Thus $|H|\le C e^{-L}$ with
$L=q\log\max\{1,R/(C_0q)\}$ for a fixed $C_0\ge1$.

We transfer this estimate back to $X$. Notice that
$0\le L\le\pi n$ since $R\le\pi n$. Suppose $f$ is bounded by a
fixed constant on $|z|\le 8u$, holomorphic there, and is bounded by
$C e^{-M}$ on the mesh in $I_j$, where $0\le M\le\pi n$.
For $1\le l\le c_0n$ choose $l$ mesh nodes there with spacing at
least $c_2/l$, by rounding equally spaced interior nodes. Lagrange
interpolation at zero with the remainder on $|z|=4u$ gives
\[
 |f(0)|\le C(B^l e^{-M}+3^{-l}).
\]
Indeed the denominator at the $i$th ordered node is at least
$(c_2/l)^{l-1}(i-1)!(l-i)!$, giving an exponential bound on the sum
of the absolute weights. Each node contributes at most $u/(4u-u)$
to the contour ratio. Taking $l=\max(1,\lfloor\gamma M\rfloor)$
with $\pi\gamma<c_0$ and $\gamma\log B<1/2$ gives a bound
$C' e^{-\theta M}$ for a fixed $0<\theta<1$. Apply this successively
in reverse order, always keeping the remaining parameters on their
real meshes. For some $\eta>0$ we obtain
\[
 |H(X,\xi)|\le C e^{-\eta L}
   = C\min\{1,(C_0q/R)^{\eta q}\},
\]
with the value $C$ understood at $R=0$.

Take $q=\lceil(m+D+1)/\eta\rceil$. Choose $\sigma$ small enough that
$q\le cn$ for all large $n$ and that the full difference stencil for
$m\le\sigma n$ lies where $\psi_q=1$. Inverting the lattice Fourier
transform, each scaled difference contributes the multiplier
$n(e^{i\xi_i/n}-1)$ of modulus at most $R$. Hence
\[
 n^m|\Delta^\alpha F_n(X)|
 \le (2\pi)^{-D}\int_{[-\pi n,\pi n]^D} R^m |H(X,\xi)|\dd\xi
 \le C(C_0q)^{m+D}\le C_1^{m+1}m! .
\]
The middle inequality follows by splitting at $R=C_0q$. This proves
\eqref{eq:rawdiff}, in particular the $O(n^{-1})$ adjacent-step
bound even at ties in coordinate projections.

For small fixed $s>0$ put $A_i=\lfloor n(x_i^0-2s)\rfloor$ in the
$D$ scalar coordinates and $L_n=\lceil4sn\rceil+2$. Choose $s$ so
that $A/n$ is in the preceding neighbourhood and $DL_n\le\sigma n$
for large $n$. The tensor Newton polynomial
\[
 P_n(z)=\sum_{0\le\alpha_i\le L_n}\Delta^\alpha F_n(A)
                 \prod_{i=1}^D\binom{nz_i-A_i}{\alpha_i}
\]
agrees with the data on $(A+\{0,\ldots,L_n\}^D)/n$ by the binomial
formula for the shifts. This grid contains every mesh point in
$|z-x^0|_\infty<s$. On this complex polydisk $|nz_i-A_i-j|\le9sn$
for $0\le j<L_n$ and large $n$. By
\eqref{eq:rawdiff} and $\sum_{|\alpha|=m}m!/\alpha!=D^m$, terms
of total order $m$ have sum of absolute values at most
$C(9CDs)^m$. Decrease $s$ so this is summable. We have a bounded
normal family on a fixed polydisk. On smaller real boxes the mesh
values, extended by rounding with bounded lattice error, are therefore
locally uniformly precompact, with real analytic limits. This is a
local assertion and requires no choice of a common interpolant on
overlaps.

Fix a weakly convergent field subsequence and a further subsequence
with locally uniform limit $f$ of the rounded lattice values on
$\mathcal C_k$, using a compact exhaustion. For tests $f_i$ with
pairwise disjoint compact supports, \eqref{eq:norm} gives exactly
\[
 \E\prod_{i=1}^k\Phi_n^{j_i}(f_i)
 = n^{-3k}\sum_{X\in(\Z^3)^k} F_n(X)\prod_{i=1}^k f_i(x_i/n),
 \qquad (n^3\chi_n)^{-1/2}=n^{-3}a_n^{-1/2} .
\]
By moment convergence and Riemann summation, $f$ equals the limiting
moment density on every product of disjoint balls, hence throughout
$\mathcal C_k$ by continuity. This identifies the same real analytic
limit along the entire chosen field subsequence. If \eqref{eq:defect}
failed, tightness and compactness would give such a subsequence with
$X/n\to x\in K$, $O\to O_*$ and $Y/n\to O_*x$. The two values then
converge to $f(x)$ and $f(O_*x)$, equal by spatial rotation invariance of the limiting mixed moments. This proves the lattice assertion. A finite cover gives uniform constants in \eqref{eq:rawdiff} on compact subsets.

\section{Sphere spins and the choice of state}\label{sec:limits}
\subsection{A finite-graph comparison}
We present the component comparison of Kunz, Pfister and Vuillermot
\cite[Props.~2 and~4, Secs.~3.2--3.3]{KPV} in the form needed below, including
the two circle factors for four-component spins in a longitudinal field. For the link between negative correlations of orthogonal components and Gaussian upper bounds see also Bricmont \cite{Bricmont}. All graphs in this subsection are finite with ferromagnetic couplings $J_{xy}\ge0$ on unordered edges. The zero-field dot correlation is nonnegative by expansion of the bond weights into coordinate monomials. Each one-site integral vanishes for an odd exponent and is nonnegative otherwise.

\begin{lemma}\label{lem:pairing}
For $1\le N\le4$ at zero field, any list of sites, possibly repeated, and unit directions $b_i$ satisfy
\begin{equation}\label{eq:pairing}
 \left|\E\prod_{i=1}^{2k}(b_i\cdot S_{x_i})\right|
 \le \sum_{\pi}\prod_{ij\in\pi}\frac{\E(S_{x_i}\cdot S_{x_j})}{N},
\end{equation}
where $\pi$ ranges over perfect matchings. For $2\le N\le4$ allow the additional weight
$\exp(\sum_x H_x e\cdot S_x)$ with $H_x\ge0$ and a common unit vector $e$.
Write $g_{ij}=\E(S_{x_i}\cdot S_{x_j})$ and $m_i=\E(e\cdot S_{x_i})$.
The even-order assertion then holds with weights $g_{ij}$.
At odd order the absolute moment is bounded by
\[
 \sum_{i\in A}m_i\sum_{\pi\text{ pairing }A\setminus\{i\}}
      \prod_{\{j,k\}\in\pi}g_{jk},
\]
where $A$ is the set of insertion labels. The empty product is one.
The sites of different labels may coincide.
\end{lemma}
\begin{proof}
For Ising expand the exponential on each edge with integer multiplicity, weight $J_e^{n_e}/n_e!$. Write $Z_A$ for the sum with odd-degree set the odd-multiplicity sites in the list $A$. The spin moment is $Z_A/Z_\varnothing$. In the product $Z_A Z_\varnothing$ each component of the combined multigraph contains an even number of labels. The first connects to some other $j$. At fixed combined multiplicities, distinguish edge copies, so the remaining weight counts two-colour allocations. Swapping colours along a fixed connecting path gives the two odd-degree sets for $\{1,j\}$ and $A\setminus\{1,j\}$. For coincident labels the path may be empty. The union bound and iteration prove \eqref{eq:pairing}.

Choose orthogonal unit vectors $u,w$, taking $u=e$ in a field. Put
$L_x=u\cdot S_x$ and $U_x=w\cdot S_x$. Take two orthogonal blocks with
first axes $u,w$ and dimensions $(1,1),(1,2),(2,2)$ for $N=2,3,4$,
respectively. In dimensions $(d,d')$ write
\[
 S_x=(\sqrt{r_x}\,\xi_x,\sqrt{1-r_x}\,\eta_x).
\]
Under the single-site reference law, $r_x$ has distribution
$\mathrm{Beta}(d/2,d'/2)$ and is independent of the two independent
uniform directions, by Gaussian polar decomposition. Given $r$, the two
direction fields are independent. In a block with amplitudes $s_x$ the
exponent is
\[
 B(s)=\sum_{x<y}J_{xy}s_xs_y D_{xy}+\sum_x H_x s_x C_x,
\]
where $D_{xy}$ is the dot product of the two block directions and $C_x$
is the first coordinate of the direction at $x$. Use $s_x=\sqrt{r_x}$ in the first block and
$s_x=\sqrt{1-r_x}$ with zero field in the second.

In each block the bonds $D_{xy}$ and all products of the chosen
coordinates $C_x$ have nonnegative expectations and pairwise nonnegative
covariances. For signs these are characters. Expansion gives the first
claim. In the two-replica covariance formula write the replicas as
$\sigma,\sigma\tau$. The two differences give
$\sigma_{A\triangle B}(1-\tau_A)(1-\tau_B)$, with multiplicities reduced
modulo two. At fixed $\tau$ the effective bonds and fields are nonnegative,
so expansion gives the second claim.

For a circle on the vertex set $V$ let $c_k(\theta)=\cos(k\cdot\theta)$,
$k\in\Z^V$.
Both the bond $\cos(\theta_x-\theta_y)$ and the field observable
$\cos\theta_x$ are of this form. Products of the $c_k$ are nonnegative
linear combinations of such functions by the product formula. Expansion
and Haar integration give nonnegative expectations. For covariances write
$B=\sum_q K_q c_q$, $K_q\ge0$, and push independent Haar variables
$a,b$ forward by $(a,b)\mapsto(a+b,a-b)$. This surjective torus
homomorphism preserves normalized Haar measure. The replica difference
of $c_k$ is $-2\sin(k\cdot a)\sin(k\cdot b)$ and the sum of the two
exponents is $2\sum_q K_q c_q(a)c_q(b)$. Consequently, with $Z$ the
block partition function and $da$ normalized Haar measure,
\[
 Z^2\Cov(c_k,c_l)=2\sum_{\nu}\left(\prod_q
 \frac{(2K_q)^{\nu_q}}{\nu_q!}\right)
 \left(\int\sin(k\cdot a)\sin(l\cdot a)
             \prod_q c_q(a)^{\nu_q}\dd a\right)^2\ge0 .
\]
The sum runs over multiplicities of the finitely many interaction terms.
All expansions converge absolutely. This is the replica argument of
\cite{Ginibre} with the site terms included.

For $i\ne j$ the block partition function satisfies
\[
 \partial_{s_i}\partial_{s_j}\log Z
 =J_{ij}\E_s D_{ij}+\Cov_s(B_i,B_j)\ge0,
 \qquad B_i=\sum_y J_{iy}s_yD_{iy}+H_i C_i .
\]
The density of $r$ relative to product beta measure is proportional to
the product of the two block partition functions. Its logarithm has
nonnegative mixed derivatives on the open cube, since the two chain-rule
factors in each block have the same sign. Integration and continuity give
the lattice condition on the closed cube. Hence the amplitude law is
positively associated. Indeed, conditional on the last coordinate the
lattice condition persists. The ratio of the conditional densities at a
larger and a smaller value is increasing in the other coordinates.
Association in one fewer dimension therefore makes conditional means of
increasing functions increasing in the last coordinate. The one-variable
covariance inequality completes the induction.

For insertion labels write $L_A=\prod_{i\in A}L_{x_i}$ and likewise for
$U_B$. The conditional mean of $L_A$ is nonnegative and increasing in $r$.
Its explicit amplitude factors increase, and differentiating its direction
expectation with respect to $s_i$ gives a nonnegative covariance with $B_i$.
The conditional mean of $U_B$ is nonnegative and decreasing in $r$.
Conditional independence and amplitude association give
\begin{equation}\label{eq:orth}
 0\le\E[L_A U_B]\le\E[L_A]\E[U_B].
\end{equation}
Also $\Cov(L_A,L_B)\ge0$ by the conditional covariance formula. The
conditional covariance is nonnegative by the first-block comparison, and
the conditional means are both increasing. These arguments allow repeated
sites and overlaps between the two lists.

We first reduce all insertion directions to $u$. Expand the bond and
field exponentials in the unnormalized integral. At a site, odd tensors
vanish. The tensor of degree $2r$ is the sum of the Kronecker contractions
over pairings, divided by $N(N+2)\cdots(N+2r-2)$, by Gaussian polar
decomposition. Join the two index slots of each bond copy and pair the
slots at every site. The resulting closed chains contribute $N$ each.
Each open chain contributes the scalar product of its endpoint directions,
which come from insertions or field factors. The remaining coefficients
are nonnegative. All endpoint products have absolute value at most one,
and equal one when all insertions point along $u$. This last expansion
also bounds the series absolutely. Division by the same partition function
gives
\[
 \left|\E\prod_{i\in A}(b_i\cdot S_{x_i})\right|
 \le M(A),\qquad M(A)=\E L_A,\qquad M(\varnothing)=1 .
\]

In the full spin integral, rotate all spins simultaneously in the
$(u,w)$ plane with $U'_x=L_x$, $L'_x=-U_x$. For a fixed label $i\in A$
put $A_i=A\setminus\{i\}$ and $A_{ij}=A\setminus\{i,j\}$. The integral
with insertion $U_{x_i}L_{A_i}$ is unchanged by this change of variables.
The bond exponent is invariant and the field exponent has derivative
$-\sum_y H_yU_y$. Differentiation gives the exact identity
\[
 M(A)=\sum_{j\in A_i}\E[U_{x_i}U_{x_j}L_{A_{ij}}]
       +\sum_y H_y\E[U_{x_i}U_y L_{A_i}].
\]
The first sum differentiates each remaining label once, including labels
at $x_i$. Write $T_{ij}=\E[U_{x_i}U_{x_j}]\ge0$. The single-label case
gives $m_i=\E L_{x_i}=\sum_y H_y\E[U_{x_i}U_y]$. Thus \eqref{eq:orth}
applied to both sums yields
\[
 M(A)\le \sum_{j\in A_i}T_{ij}M(A_{ij})+m_iM(A_i).
\]
At zero field $m_i=0$ and $T_{ij}=g_{ij}/N$ by internal symmetry.
Iteration gives \eqref{eq:pairing}, and odd moments vanish.

In the aligned case the full law, after integration over the amplitudes,
is invariant under the stabilizer $\OO(N-1)$ of $e$. Thus each of the
$N-1$ transverse axes has the same pair expectation $T_{ij}$, including
the second axis of the first block when $N=4$. By longitudinal covariance
positivity,
\[
 g_{ij}=\E[L_{x_i}L_{x_j}]+(N-1)T_{ij}\ge m_i m_j+T_{ij}.
\]
For an even label set $B$ let $P(B)$ be the perfect matching sum with
weights $g_{ij}$ and $P(\varnothing)=1$. For odd $B$ put
$R(B)=\sum_{k\in B}m_k P(B\setminus\{k\})$. We prove the two bounds
$M\le P$ and $M\le R$ together, starting with the empty set and a
singleton. For even $A$ the recurrence and the odd bound on $A_i$ give
\[
 M(A)\le\sum_{j\in A_i}(T_{ij}+m_i m_j)P(A_{ij})\le P(A).
\]
For odd $A$ the recurrence gives
\[
 M(A)\le m_i P(A_i)+\sum_{k\in A_i}m_k
 \sum_{j\in A_i\setminus\{k\}}T_{ij}P(A_{ij}\setminus\{k\})
 \le R(A).
\]
Indeed, for each fixed unmatched $k\ne i$, replacing $T_{ij}$ by $g_{ij}$
and summing over the partner of $i$ gives $P(A\setminus\{k\})$.
\end{proof}

\subsection{Common states for all planes}
We verify the state requirements, including the possibility of odd correlations. For free Ising and XY the character comparisons in the proof of Lemma~\ref{lem:pairing} give monotone limits of all finite character expectations as the volume grows. Add new sites with bonds initially zero, then turn on the bonds. Imaginary parts vanish by reflection of all XY angles. The characters determine every local marginal, so all exhaustions give the same law. This conclusion also holds for free finite volumes at $0\le\beta_n\le\beta$ with $\beta_n\to\beta$. Each character mean is bounded above by its infinite-volume value at $\beta$. Its limit inferior is at least its value at $\beta$ in any fixed smaller volume, by monotonicity and finite-volume continuity. Take the supremum over the smaller volumes. At a temperature of uniqueness every free exhaustion has the same limit by the local Gibbs equations. Any finite-temperature limit of such infinite-volume states retains the symmetries and the inequalities below.

Fix $2\le N\le4$, $\beta\ge0$ finite and a finite window $W\subset D$.
With exterior spins fixed to $e$, the longitudinal field at $x\in D$ is
$h+\beta\,\#\{y\notin D:y\sim x\}$. For fixed $a_i,b_{ij}\ge0$ tilt the
window by $\exp V$ with
\[
 V=\sum_{i\in W}a_i L_i+\sum_{i<j\text{ in }W}b_{ij} S_i\cdot S_j .
\]
This only adds nonnegative site fields and ferromagnetic bonds. Under
this tilted law each of
\[
 \E L_i,\qquad \E L_iL_j,\qquad -\E U_iU_j
\]
is nondecreasing in every longitudinal site field. The derivatives are
covariances with $L_y$, with a minus sign in the last case. Their signs
follow from longitudinal covariance positivity and \eqref{eq:orth}.

Denote any one of these signed quantities by $A(D,h)$ at the fixed tilt.
If $W\subset D\subset D'$, add a field of strength $t$ on $D'\setminus D$.
As $t\to\infty$ these spins concentrate at $e$, since in fixed volume
the remaining density is continuous and bounded above and below by
positive constants. Each edge from $D$ to an added site now contributes
precisely the missing boundary field. All remaining factors outside $D$
cancel in normalization. Hence $A(D',h)\le A(D,h)$. For fixed $h$ the
limit along any exhaustion is $\inf_{D\supset W}A(D,h)$. If $h_n\ge0$
and $h_n\to0$, then for every fixed $D\supset W$ and $t>0$, eventually
\[
 \inf_{E\supset W} A(E,0)\le A(D_n,0)\le A(D_n,h_n)\le A(D,t).
\]
Let $t\downarrow0$ in the fixed finite volume and then take the infimum
over $D$. This proves the same limit as at $h=0$ for every fixed tilt.

To recover the full window law let $Z_D(a,b)=\E_{D,h}\exp V$, with
expectation in the untilted probability measure, using $h_n$ in the
varying-field case. The tilted law retains the full stabilizer of $e$.
With $\E_s$ denoting the tilt by $\exp(sV)$, we have
\[
 \log Z_D(a,b)=\int_0^1\left(
 \sum_i a_i\E_s L_i+\sum_{i<j} b_{ij}
 \big(\E_s L_i L_j+(N-1)\E_s U_i U_j\big)\right)\dd s .
\]
The terms have limits separately and the integrand is uniformly bounded
for fixed $a,b$. Dominated convergence gives a common limit of the
transform. The random variables paired with $a,b$ are precisely the
off-diagonal entries of the Gram matrix of $(e,(S_i)_{i\in W})$.
On the compact range of these entries, the exponentials with nonnegative
parameters contain the constants, separate points and are closed under
multiplication. Their real span is dense by Stone--Weierstrass. Thus all
subsequential window limits have the same Gram law.

Two lists with the same Gram matrix are related by an isometry of their
spans fixing $e$, which extends to an orthogonal map fixing $e$. Averaging
any continuous window function over this compact stabilizer therefore
gives a continuous function of the Gram matrix, by compactness of the
window space. Every subsequential limit is invariant under this group,
so the Gram law determines its entire window law. Compactness now gives
convergence for every window. Translations and signed coordinate
permutations carry exhaustions to exhaustions, proving the asserted
spatial symmetries. The local Gibbs equations pass to the limit by
continuity of the finite-range conditional kernels.

For each lattice mirror separately take a symmetric exhaustion, using
zero window tilt and a spatially constant bulk field as appropriate.
In the aligned case the boundary field is mirror symmetric since the
numbers of missing neighbours agree at reflected sites. For a site plane
$b\cdot x=k$, $k\in\Z$, with $b$ a signed coordinate or face-diagonal
vector, each nearest-neighbour step changes $b\cdot x$ by at most one.
Conditionally on the spins on the plane the two open halves are independent
reflected copies. Thus for a bounded observable $F$ on the closed half
we get $\E[(\Theta\overline F)F]=\E|\E(F\mid S_{\rm plane})|^2\ge0$.
At an axial bond plane every crossing bond joins reflected sites and
\[
 e^{\beta s\cdot t}=\sum_{\ell\in\mathbb N_0^N}
       \frac{\beta^{|\ell|}}{\ell!}s^\ell t^\ell .
\]
The product over such bonds gives a sum of squared half-integrals with
nonnegative coefficients. The common local limit therefore satisfies all
these forms, first on continuous cylinders and then by $L^2$ approximation.
The same passage applies to local weak limits of the unique states in
Theorem~\ref{thm:models}(iii).

For the free, aligned and uniqueness-limit states just considered, Lemma~\ref{lem:pairing} passes to the selected law
at every fixed order. In particular $g\ge0$. Expanding an even power,
using absolute coefficients and summing over the site of every label
separately gives
\[
 \E\left|\sum_x c_x S_x^j\right|^{2l}
 \le (2l-1)!!\left(\sum_{x,y}|c_xc_y|g(y-x)\right)^l .
\]
The row-sum bound above and $((2l-1)!!)^{1/(2l)}\le\sqrt{2l}$ give
\eqref{eq:blockbound} by taking the next even integer. Apply
Proposition~\ref{prop:transfer} to these states. For the other alternatives use
Lemma~\ref{lem:regimes}, with the unique zero-field state obtained from
symmetric free boxes in the high-temperature case.

\subsection{Full reflection positivity for periodic limits}\label{sec:oblique}
The following argument addresses the choice of a single state for all cuts. On an ordinary cubic torus a face-diagonal mirror need not separate the two halves. We use adapted tori only in a comparison argument.

\begin{figure}[tbp]
\centering
\begin{tikzpicture}[x=1mm, y=1mm]
  \fill[slatelight] (0,-14) rectangle (64,15);
  \fill[inklight] (0.4,-14) rectangle (15.6,15);
  \fill[accentlight] (-15.6,-14) rectangle (-0.4,15);

  \draw[->, slate] (-24,-14) -- (73,-14) node[right, text=slate] {$h=x_1+x_2$};
  \draw[->, slate] (-22,-14) -- (-22,19) node[above, text=slate] {$x_1-x_2$};

  \foreach \x in {-16,16,48} \draw[slate!70, dashed] (\x,-14) -- (\x,15);
  \foreach \x in {0,32,64} {
    \draw[ink, very thick] (\x,-14) -- (\x,16);
    \node[ink, above] at (\x,16) {\scriptsize cut};
  }
  \foreach \x/\l in {-16/{-q},0/0,16/q,32/L,48/{L+q},64/{2L}} {
    \draw[slate] (\x,-14) -- (\x,-15.2);
    \node[slate, below] at (\x,-15.2) {$\l$};
  }

  \fill[sage!25, draw=sage, semithick, rounded corners=1.5pt] (0.6,5) rectangle (6,11);
  \node[sage] at (3.3,8) {$F$};
  \fill[sage!12, draw=sage, dashed, rounded corners=1.5pt] (-6,5) rectangle (-0.6,11);
  \node[sage] at (-3.3,8) {$\theta F$};

  \draw[->, ink, thick] (1,4.4) to[out=-60, in=110] (7,-3.4);
  \node[ink, right] at (5.5,1.5) {$\tau_{2re_1}$};
  \fill[ink!22, draw=ink, thick, rounded corners=1.5pt] (3,-10) rectangle (13,-4);
  \node[ink] at (8,-7) {$B$};
  \fill[accent!22, draw=accent, thick, rounded corners=1.5pt] (-13,-10) rectangle (-3,-4);
  \node[accent] at (-8,-7) {$\theta B$};

  \foreach \dx in {16,32,48} {
    \fill[ink!8, draw=ink!55, rounded corners=1.5pt] ({3+\dx},-10) rectangle ({13+\dx},-4);
    \node[ink!70] at ({8+\dx},-7) {$\tau_zB$};
  }

  \draw[decorate, decoration={brace, amplitude=3pt}, ink] (0.4,22.5) -- (15.6,22.5)
    node[midway, above=2pt, text=ink] {$0<h<q$};
  \draw[decorate, decoration={brace, amplitude=4pt}, slate] (0,30) -- (64,30)
    node[midway, above=3pt, text=slate] {one period $2L$ in $h$, with $L\in q\Z$};
\end{tikzpicture}
\caption{\textbf{Face-diagonal mirror on an adapted torus (Proposition~\ref{prop:oblique}).}
The mirror is $\theta(x_1,x_2,x_3)=(-x_2,-x_1,x_3)$. The torus with periods $L(e_1+e_2)$, $L(e_1-e_2)$ and $Le_3$ fixes the site layers $h\equiv0$ and $h\equiv L$ modulo $2L$, which serve as the two cuts. Shifting $(\theta F)F$ by $2re_1$, with $2r>H=\max_{\supp F}h$ and $q>2r+H$, places $B=-\tau_{2re_1}((\theta F)F)$ inside the strip $0<h<q$. For $L\in q\Z$ every $q\Z^3$-translate of $B$ or $\theta B$ lies between two consecutive levels of $q\Z$ and crosses neither cut, so the tilted torus law $\pi_t$ stays reflection positive.}
\label{fig:torus}
\end{figure}
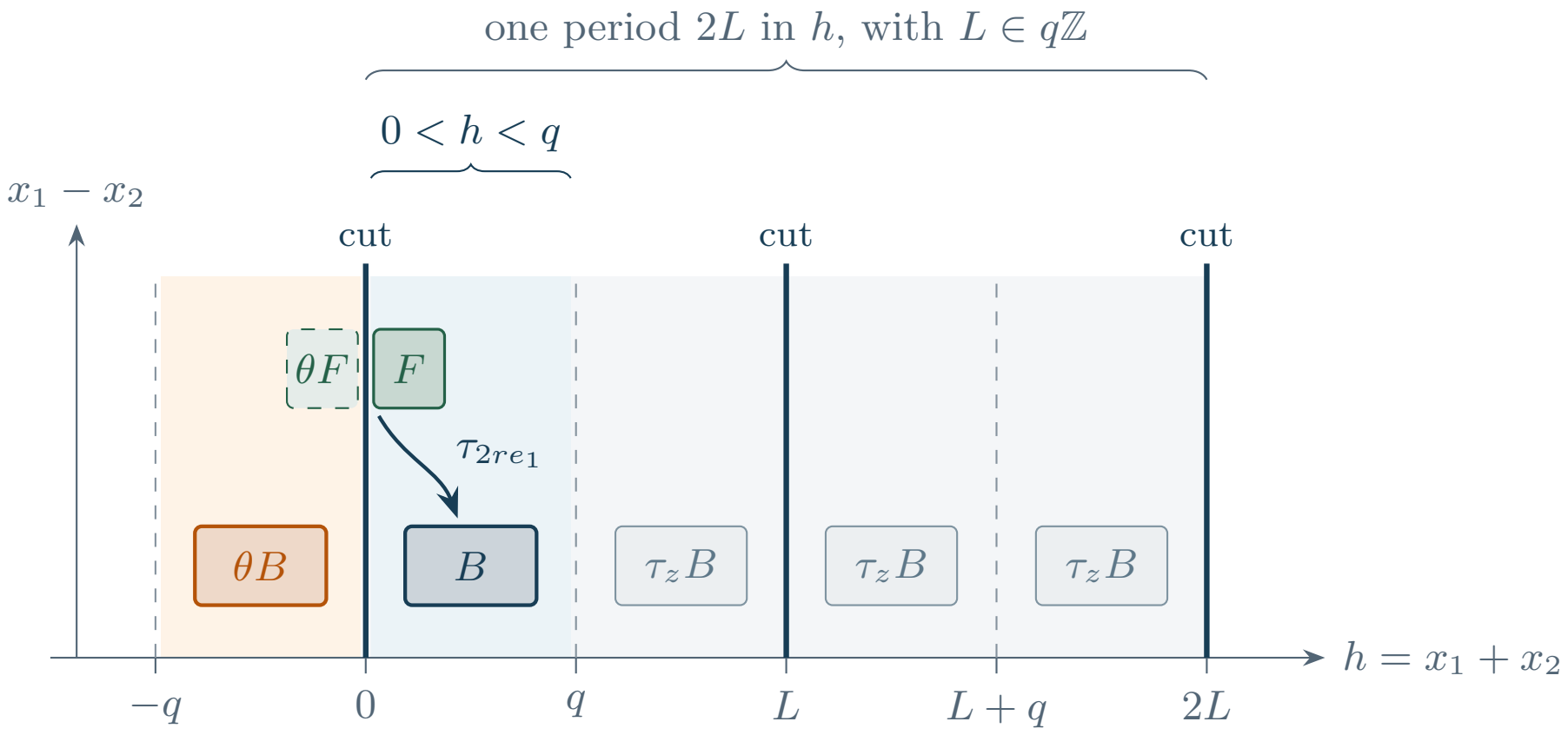

\begin{proposition}[Reflection positivity of stationary sphere states]
\label{prop:oblique}
For every finite $N$ and $0\le\beta<\infty$, a stationary, cubically
invariant Gibbs state of the nearest-neighbour zero-field sphere model
is reflection positive for all half-space observables at coordinate
site and bond planes and face-diagonal site planes.
\end{proposition}
\begin{proof}
We may take $\beta>0$, since at zero the law is a product. We first
establish the coordinate site assertion for any stationary Gibbs state
invariant under the particular reflection in question.

\emph{Two coordinate layers determine a Gibbs state.}
We give the compact-spin version of the two-layer argument of
Kuik \cite[Thm.~1(b)]{Kuik}. Suppose the law on a slab of at least
two consecutive coordinate layers is known. Take a finite set $I$ in
its top layer and write $I^+=I+e_1$ for the corresponding sites just
above it, using $e_1$ as normal. Divide the measure by the product of
the bond weights inside the slab incident to $I$, counting each once,
and renormalize. Its slab law is still known. By the Gibbs equations,
conditional on all other sites the spins in $I$ now have the product
kernel from $I^+$ with density
\[
 c_\beta^{-|I|}\exp\Big(\beta\sum_{i\in I}s_i\cdot u_i\Big)
\]
relative to product uniform measure. The normalizer per site is constant.
This kernel is injective on finite signed measures of $u$. Indeed a
vanishing transform vanishes everywhere by continuity. Integrating it
against the same signed measure in $s$ and expanding gives a sum of
squares of all monomial moments with strictly positive coefficients.
Polynomials are dense. Testing also against functions of the remaining
slab spins thus recovers their joint law with the spins on $I^+$. Reinsert $I$ by
the kernel and undo the division. Varying $I$ adds a layer. Iteration
at both ends determines the full law.

\emph{A comparison.} Write $\tau_z$ for displacement of supports.
For a stationary Gibbs state $\mu$ invariant under a mirror $\theta$,
take a real continuous local function $B$ and a fixed integer $q\ge1$.
On a mirror-adapted torus with period lattice $\mathcal P_L\subset
q\Z^3$ and volume $V_L\asymp L^3$, tilt the ordinary Gibbs weight by
$\exp(tW_L)$, where
\[
 W_L=\sum_{z\in q\Z^3/\mathcal P_L}\tau_z(B+\theta B).
\]
The linear part of $\theta$ preserves both lattices, so $W_L$ is
invariant under $\theta$ and $q\Z^3$ translations. Suppose no individual
translate of $B$ or $\theta B$ meets both strict halves. For the tori and cuts used below, the tilted
law $\pi_t$ is reflection positive. Indeed the extra weight factors into
reflected half-weights and a positive weight on the fixed sites.
The original site cut separates the halves given the fixed sites, and
at a bond cut the crossing kernels are positive definite.

On the fundamental parallelepiped the marginal of $\mu$ has density at most
$\exp(CL^2)$ relative to $\pi_0$, by the Gibbs equations since only
boundary bonds change. Only $O_B(L^2)$ terms wrap around the boundary.
Jensen's inequality and convexity give, for $t>0$,
\[
 t\Big(\frac{2V_L}{q^3}\mu(B)-O_B(L^2)\Big)-CL^2
 \le \log\pi_0(e^{tW_L})
 \le t\pi_t(W_L)=t\frac{2V_L}{q^3}\pi_t(B).
\]
Take $t=L^{-1/2}$ and a local weak limit. It is a $q\Z^3$-invariant,
$\theta$-invariant, reflection-positive Gibbs state $\nu$ for the
original interaction, with $\nu(B)\ge\mu(B)$. For each fixed window $\Lambda$, only a bounded number of translates meet it, so the torus conditional log density changes by $O_{B,q,\Lambda}(t)$ uniformly. Test the conditional identity against local exterior functions and then pass to the limit.

\emph{Coordinate site mirrors.} For $\theta$ at $x_1=0$ take the
ordinary torus of side $2L$, $q=1$, and any $B$ on layers $0,1$.
Two consecutive layers never meet both open halves. The restrictions
to these layers of stationary $\theta$-invariant, reflection-positive
Gibbs states form a compact convex set since the Gibbs equations and continuous local reflection tests are weakly closed. The comparison for every $B$
puts the restriction of $\mu$ in that set by separation, since local
continuous functions are uniformly dense. Two-layer determination
therefore gives reflection positivity of $\mu$ itself.

\emph{Period reduction.} We adapt the argument of Goldstein, Kuik and
Schlijper \cite[Thm.~7]{GKS90} using reflection positivity. Every
$q\Z^3$-invariant Gibbs state $\rho$ is invariant under $2e_1$. Indeed,
average its translates modulo $q$ and their reflections in $x_1=0$ to
get a stationary reflection-invariant Gibbs state $\lambda$. By the
preceding step and stationarity it is reflection positive at $x_1=0,1$.
For either reflection $R$, every $q\Z^3$-invariant $L^2(\lambda)$
function is approximable by positive-side cylinders. Simply translate
local approximations by multiples of $qe_1$ without changing the error.
Thus $R$ is a positive self-adjoint involution on this invariant
subspace, which it preserves, and hence equals the identity there.
The bounded density $\mathrm d\rho/\mathrm d\lambda$ belongs to this
subspace, so the product of the two reflections fixes $\rho$.

\emph{The other mirrors.} For the face diagonal set $h=x_1+x_2$ and
$\theta x=(-x_2,-x_1,x_3)$. Use periods $L(e_1+e_2),L(e_1-e_2),Le_3$.
The layers $h=0,L$ modulo $2L$ are fixed pointwise and each bond changes
$h$ by at most one. For the coordinate bond plane use $h=x_1-1/2$ and
the torus of side $2L$. In either case let $F$ be a real continuous
local function on $h\ge0$. Take integers $r,q$ with $2r>H=\max_{\supp F} h$ and $q>2r+H$. Then
\[
 B=-\tau_{2r e_1}\big((\theta F)F\big)
 \quad\text{is supported in }0<h<q.
\]
Take $L$ through multiples of $q$. Each translate of $B$ and each translate of $\theta B$ separately lies in an open strip between successive levels of $q\Z$. Neither crosses either cut. The comparison therefore applies. By period
reduction and reflection positivity of its limit,
\[
 -\mu((\theta F)F)=\mu(B)\le\nu(B)=-\nu((\theta F)F)\le0.
\]
This proves each test for the original state (see Figure~\ref{fig:torus} for the face-diagonal strip geometry). Symmetry supplies the
other planes. Polarization and $L^2$ approximation give the full claim.
\end{proof}

We call a zero-field law a \emph{ferromagnetic limit} here if it is stationary and cubically invariant and is a local weak limit of finite zero-field sphere ferromagnets. Each fixed window must embed in the finite graphs eventually, and the incident couplings at every fixed site must converge in row $\ell^1$ to the cubic nearest-neighbour couplings. More explicitly, the six local bonds converge to $\beta$ and the sum of all other incident couplings tends to zero. Self-couplings can be discarded. The finite-set conditional kernels then converge uniformly in the exterior spins, so the limiting state obeys the Gibbs equations. Successive limits with these properties are included by diagonal selection.

This covers every zero-field periodic cube limit at any finite inverse temperature. It also covers the sphere states selected in \cite[Thm.~D(iii) and Appendix~A]{Qiu} by taking periodic limits with nonnegative auxiliary couplings and then sending their row norm to zero. No identification of the resulting states is required. Proposition~\ref{prop:oblique} gives all mirror inequalities for each of these laws. The finite-graph moment inequalities pass directly to local limits. In particular for $N\le4$ they give \eqref{eq:blockbound} as above, and hence all the conclusions of Proposition~\ref{prop:transfer}. This finishes the proof of Theorem~\ref{thm:models}.

\begin{remark}[Higher internal dimensions]
For general $N$ the same proof applies to a common reflection-positive state once \eqref{eq:blockbound} is known. One sufficient finite-graph condition for the block estimate is
\[
 \E_t (u\cdot M)^4\le3\big(\E_t (u\cdot M)^2\big)^2,
 \qquad M=\sum_x c_x S_x,\qquad c_x\ge0,
\]
under the zero-field tilts by $\exp(t|M|^2/2)$ for $0\le t\le N/(2\E|M|^2)$, with positive denominator. Indeed internal symmetry gives $\Var_t |M|^2\le(2/N)(\E_t |M|^2)^2$ by spherical integration. Thus $m(t)=\E_t|M|^2$ satisfies $m'\le m^2/N$ and $\E e^{t|M|^2/2}\le(1-tm(0)/N)^{-N/2}$. At the indicated endpoint this gives the required sub-Gaussian bound for fixed $N$. Signed coefficients follow by splitting signs. In the two-block proof the first dimension beyond reach is $N=5$, when at least one block needs more than two dimensions.
\end{remark}

\section{Sphere spins in arbitrary internal dimension}\label{sec:gnsummable}
We now prove parts (i) and (ii) of Theorem~\ref{thm:generalN}. Let $N\ge1$ and consider a ferromagnetic limit as in Section~\ref{sec:oblique}. These states retain the internal $\OO(N)$ invariance of the finite graphs. Write $\omega_N$ for uniform probability on $\mathbb S^{N-1}$.

\subsection{A star comparison}
Write $X_x=S_x^1$, $D_{xy}=S_x\cdot S_y$ and put
\[
 Z(t)=\int e^{t s^1}\dd\omega_N(s),\qquad u_N(t)=Z'(t)/Z(t).
\]
Write $u=u_N(\beta)$. We have $u_N(0)=0$ and, for $t>0$,
\[
 Z(t)=\sum_{l\ge0}\frac{t^{2l}}{2^l l!\,N(N+2)\cdots(N+2l-2)},\qquad
 u_N(t)=\frac{I_{N/2}(t)}{I_{N/2-1}(t)},
\]
with the empty product equal to one and $I_\nu$ the modified Bessel
function of the first kind. Comparing coefficients in $Z'(t)/t$ and
$Z(t)/N$ gives $u_N(t)<t/N$ for $t>0$. Thus $5u<1$ holds in particular
for $0\le\beta\le N/5$.

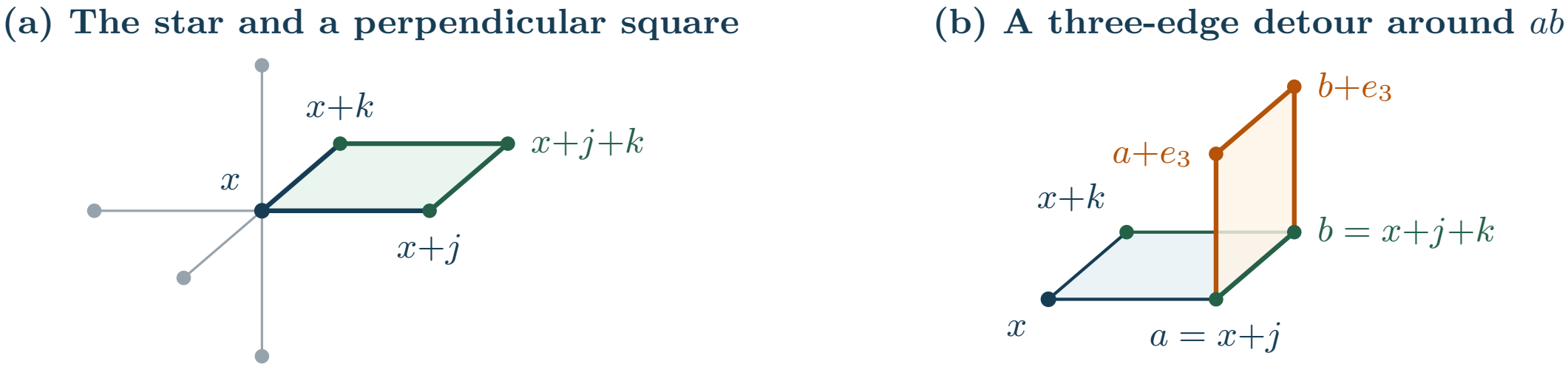
\begin{figure}[tbp]
\centering
\begin{minipage}[t]{0.49\textwidth}
\centering
\panel{(a) The star and a perpendicular square}
\begin{tikzpicture}[x=1mm, y=1mm,
  vtx/.style={circle, fill=ink, inner sep=1.4pt},
  nbr/.style={circle, fill=sage, inner sep=1.3pt},
  far/.style={circle, fill=slate!60, inner sep=1.3pt}]
  \coordinate (x)   at (0,0);
  \coordinate (xj)  at (15,0);
  \coordinate (xk)  at (7,6);
  \coordinate (xjk) at (22,6);
  \fill[sagelight] (x) -- (xj) -- (xjk) -- (xk) -- cycle;
  \draw[slate!60, semithick] (x) -- (-15,0) (x) -- (-7,-6) (x) -- (0,13) (x) -- (0,-13);
  \draw[ink, very thick] (x) -- (xj) (x) -- (xk);
  \draw[sage, very thick] (xj) -- (xjk) -- (xk);
  \node[far] at (-15,0) {}; \node[far] at (-7,-6) {};
  \node[far] at (0,13) {};  \node[far] at (0,-13) {};
  \node[vtx, label={[ink]above left:$x$}] at (x) {};
  \node[nbr, label={[ink]below:$x{+}j$}] at (xj) {};
  \node[nbr, label={[ink]above:$x{+}k$}] at (xk) {};
  \node[nbr, label={[sage]right:$x{+}j{+}k$}] at (xjk) {};
\end{tikzpicture}
\end{minipage}\hfill
\begin{minipage}[t]{0.49\textwidth}
\centering
\panel{(b) A three-edge detour around $ab$}
\begin{tikzpicture}[x=1mm, y=1mm,
  vtx/.style={circle, fill=ink, inner sep=1.4pt},
  nbr/.style={circle, fill=sage, inner sep=1.3pt},
  outv/.style={circle, fill=accent, inner sep=1.3pt}]
  \coordinate (x)   at (0,0);
  \coordinate (a)   at (15,0);
  \coordinate (xk)  at (7,6);
  \coordinate (b)   at (22,6);
  \coordinate (au)  at (15,13);
  \coordinate (bu)  at (22,19);
  \fill[inklight] (x) -- (a) -- (b) -- (xk) -- cycle;
  \draw[ink, thick] (x) -- (a) (x) -- (xk);
  \draw[sage, thick] (xk) -- (b);
  \fill[accentlight, opacity=0.8] (a) -- (b) -- (bu) -- (au) -- cycle;
  \draw[sage, very thick] (a) -- (b);
  \draw[accent, very thick] (a) -- (au) -- (bu) -- (b);
  \node[vtx, label={[ink]below left:$x$}] at (x) {};
  \node[nbr, label={[ink]below:$a=x{+}j$}] at (a) {};
  \node[nbr, label={[ink]above left:$x{+}k$}] at (xk) {};
  \node[nbr, label={[sage]right:$b=x{+}j{+}k$}] at (b) {};
  \node[outv, label={[accent]left:$a{+}e_3$}] at (au) {};
  \node[outv, label={[accent]right:$b{+}e_3$}] at (bu) {};
\end{tikzpicture}
\end{minipage}
\caption{\textbf{Star comparison for arbitrary $N$ (Lemma~\ref{lem:gnstar}).}
(a) The six incident bonds at $x$ give $D_6=1/u+5u$. Differentiating an odd power on an incident edge $x\sim x+j$ inserts $D_{x,x+j}$, which is bounded below by the product of dot products along the other three edges of the perpendicular square $x,x+k,x+k+j,x+j$. This improves $D_6$ to $D_{\rm sq}$ and $D_+$.
(b) Translating an outer side $ab$ by one step along the third axis gives a three-edge detour that avoids $ab$ and $x$. It improves the bound for the unrestricted edge $ab$ from $u$ to $w$ in \eqref{eq:gndetour} and yields $D_*$.}
\label{fig:star}
\end{figure}

\begin{lemma}[Star comparison]\label{lem:gnstar}
In a finite zero-field ferromagnet suppose $x$ has exactly six neighbours
with all six couplings equal to $\beta>0$. For any product $F$ of first coordinates
at sites other than $x$, with repetitions allowed,
\begin{equation}\label{eq:gnstar}
 D_6\,\E[X_x F]\le\sum_{y\sim x}\E[X_y F],
 \qquad D_6=1/u+5u .
\end{equation}
Label the neighbours $x+j$ by $j\in\mathcal D=\{\pm e_1,\pm e_2,\pm e_3\}$.
For each perpendicular pair $j,k$ suppose there is a square
$x,x+k,x+k+j,x+j,x$ whose two sides away from $x$ also have coupling
$\beta$. Then \eqref{eq:gnstar} holds with
\begin{equation}\label{eq:sq}
 D_{\rm sq}=D_6+\frac{20h u^3}{3(u+h)+10u^3},\qquad h=u_N'(\beta)/u .
\end{equation}
Under the same square assumption we can use $D_+$, and with a further
detour on each outer side we can use $D_*$. More precisely, set
\[
 r=\frac{u^3}{u+h},\qquad w=u+\frac{hr}{1+r},\qquad
 R=\frac{uw^2}{u+h},\qquad d(s)=\frac{20s+12s^2}{3+10s+3s^2} .
\]
The two improved constants are
\begin{equation}\label{eq:gnstarplus}
 D_+=D_6+h\,d(r),\qquad D_*=D_6+h\,d(R).
\end{equation}
For $D_*$ assume that each outer side has a simple three-edge path joining
its endpoints, avoiding that side and $x$, with all three couplings equal to
$\beta$. The paths may overlap. For $\beta>0$ we have
$D_*>D_+>D_{\rm sq}>D_6$. All four comparisons hold at every site of
a ferromagnetic limit (see Figure~\ref{fig:star}).
\end{lemma}

\begin{proof}
At a vertex with $2l$ coordinate slots, the uniform sphere integral is
\[
 \int\prod_{i=1}^{2l}s^{a_i}\dd\omega_N(s)
 =\frac{\sum_\pi\prod_{ij\in\pi}\one_{\{a_i=a_j\}}}
 {N(N+2)\cdots(N+2l-2)},
\]
where $\pi$ runs over perfect matchings of the labelled slots. This follows
by writing a standard Gaussian vector as its independent length and
direction. Odd integrals vanish. In particular, expanding the bond
exponentials in coordinates gives nonnegative expectations of coordinate
monomials and $g\ge0$. The series for $Z$ gives
\begin{equation}\label{eq:gnode}
 Z''(t)+\frac{N-1}{t} Z'(t)=Z(t),\qquad
 h(t):=\frac{u_N'(t)}{u_N(t)}=\frac1{u_N(t)}-\frac{N-1}{t}-u_N(t)>0
 \quad(t>0).
\end{equation}
Indeed $u_N'(t)$ is a tilted variance and $0<u_N(t)<1$ for $t>0$.

We first record a one-edge inequality for an \emph{unnormalized} integral
$H$ with a product of dot products inserted. Expand the bond exponentials
in powers of their dot products. We may prescribe the parities of the
powers on any subset of edges. Each such integral is nonnegative by the
coordinate expansion. Suppose the power from the exponential on
$ab$ has parity $\epsilon\in\{0,1\}$ and write $t=J_{ab}>0$. Then
\begin{equation}\label{eq:gnedge}
 \partial_t H\ge \big(u_N(t)+\epsilon h(t)\big)H .
\end{equation}
To see this, fix the powers on the other edges. Integrate all spins except
$S_a,S_b$ using the sphere formula. The result, apart from the exponential
on $ab$ with its parity restriction, is a polynomial in $q=D_{ab}$ with
nonnegative coefficients. Each closed chain of contracted indices contributes
$N$, and each chain ending at the retained spins contributes $1$ or $q$.
The prior law of $q$ is that of $s^1$. A monomial $q^m$ therefore gives
zero if $m$ and $\epsilon$ have different parity, and $Z^{(m)}(t)$ otherwise.
All expansions and their first derivatives converge absolutely on bounded
coupling intervals.

For even $m$ the logarithmic derivative of $Z^{(m)}(t)$ is the mean of
$\rho\tanh(t\rho)$ under the $\rho^m\cosh(t\rho)$ tilt of the law of $\rho=|s^1|$.
For odd $m$ it is the mean of $\rho\coth(t\rho)$ under the $\rho^m\sinh(t\rho)$ tilt,
using the continuous extension at zero. Both functions of $\rho$ are increasing,
the latter since $\sinh(2t\rho)\ge 2t\rho$.
Increasing $m$ by two tilts by $\rho^2$, so the one-variable covariance
inequality gives the minima at $m=0$ and $m=1$, respectively. These minima
are $Z'/Z=u_N(t)$ and $Z''/Z'=u_N(t)+h(t)$. This proves \eqref{eq:gnedge}.

By internal rotation invariance we may replace the common first direction
in $X_xF$ by a uniform direction and average. For even total order the
sphere formula gives a positive multiple of a sum of terms $D_{xz}P$,
where $z\ne x$ and $P$ is a product of dot products avoiding $x$.
Replacing the distinguished $x$ by $y$ gives the identical sum with
$D_{yz}$ in place of $D_{xz}$, even if labels coincide. Odd orders vanish.
Let $A$ and $B$ be the unnormalized integrals with insertions $D_{xz}P$
and $\sum_{y\sim x}D_{yz}P$, respectively. Vary only the common coupling
of the six incident edges. Then
\begin{equation}\label{eq:gnradial}
 B=A'+\frac{N-1}{\beta}A .
\end{equation}
Indeed, put $L=\sum_{y\sim x}S_y$. Integration at $x$ replaces its part
of $A$ by $Z'(\beta|L|) L\cdot S_z/|L|$ and that of $B$ by
$Z(\beta|L|) L\cdot S_z$. Apply \eqref{eq:gnode}, with continuity at $L=0$.

Split $A$ according to the six power parities. Each nonzero term has an
odd number $b$ of odd powers, since the insertion supplies one slot at
$x$. For each fixed parity pattern apply \eqref{eq:gnedge} to the six
couplings separately and add. Its derivative along the common coupling is
at least $6u+b h(\beta)$ times its nonnegative integral. Thus
$A'\ge(6u+h(\beta))A$. Equations \eqref{eq:gnode} and \eqref{eq:gnradial}
give $B\ge(1/u+5u)A$. Dividing both sides by the same partition function
proves \eqref{eq:gnstar}.

\paragraph{A detour on one edge.}
Write $h=h(\beta)$. Summing \eqref{eq:gnedge} over the two parities
gives $\partial_t H\ge u_N(t)H$ for an unrestricted edge.
For a product $Q$ of dot products and ferromagnetic bond factors, possibly
with specified power parities, write $I$ for integration under the product
of the uniform spin measures. We use
\[
 I(QD_{ab})\ge I(QD_{ac}D_{cb}).
\]
Indeed, by rotation invariance fix $S_c$ to the first coordinate vector.
The difference inserts $\sum_{l=2}^N S_a^l S_b^l$, and every coordinate
monomial in the expansion has nonnegative integral. Iteration permits
replacement of a dot product by the product along any simple path between its
endpoints. The comparison is made after integration.

Suppose $ab$ and a three-edge detour around it have unrestricted
exponentials with coupling $\beta$. Keep all other insertions and parity
restrictions. Split $H=H_0+H_1$ according to the power parity on $ab$
and let $\partial$ vary only its coupling. Differentiating the odd part
inserts $D_{ab}$ against the even factor. Replace this dot product by
the three along the detour and apply the unrestricted one-edge bound
successively, retaining the other insertions at each step. Thus
$\partial H_1\ge u^3 H_0$. By \eqref{eq:gnedge},
\[
 L=\frac{\partial H_1-uH_1}{h}\ge H_1,\qquad
 (u+h)L\ge\partial H_1\ge u^3H_0 .
\]
It follows that $L\ge\max\{H_1,rH_0\}\ge rH/(1+r)$, so
\begin{equation}\label{eq:gndetour}
 \partial H\ge uH+hL\ge wH .
\end{equation}
This argument allows additional dot products even on the four edges
involved. Only the powers from their exponentials must be unrestricted
before the split.

\paragraph{Odd incident edges.}
Let $A_T$ be the part of $A$ with odd incident powers exactly in the
set $T$ of signed directions. Write $A_b=\sum_{|T|=b}A_T$ for
$b=1,3,5$. Let $\partial_j$ differentiate in the individual coupling in direction $j$ before setting all six couplings equal. For $j\in T$ set
\[
 L_{T,j}=\frac{\partial_j A_T-u A_T}{h} .
\]
Equation~\eqref{eq:gnedge} gives $L_{T,j}\ge A_T$ and hence
$(u+h)L_{T,j}\ge\partial_j A_T$. Use $(v,s)=(u,r)$ with the squares
alone and $(v,s)=(w,R)$ with the additional detours. For perpendicular
$j,k\in T$ we claim
\begin{equation}\label{eq:gnremove}
 \partial_j A_T\ge uv^2 A_{T\setminus\{j,k\}},\qquad
 L_{T,j},L_{T,k}\ge s A_{T\setminus\{j,k\}} .
\end{equation}
In fact differentiating the odd factor on $j$ inserts $D_{x,x+j}$
and leaves its even factor. Replace this dot product by the three along
$x,x+k,x+k+j,x+j$. Remove the two outer insertions in succession, using
the unrestricted bound or \eqref{eq:gndetour} on each, for a factor $v^2$.
Since the detours avoid $x$, none of their exponentials is restricted.
Each application leaves the remaining bond factors intact. The inserted
dot on $k$ times its odd factor is the derivative of its even factor,
so \eqref{eq:gnedge} gives the last factor $u$. Interchanging $j,k$
gives the bound for both $L$'s.

\paragraph{Counting triples and five-element sets.}
The even edges give at least $u A_T$ each. Hence
\[
 \Gamma:=\frac{A'-(6u+h)A}{h}
 \ge\sum_{|T|\in\{1,3,5\}}\left(\sum_{j\in T}L_{T,j}-A_T\right) .
\]
The singleton terms are nonnegative. A triple $T$ and its complement
have the same number $c$ of perpendicular pairs. The twelve triples
containing an opposite pair have $c=2$, and the other eight have $c=3$.
Let $B_c$ be the sum of $A_T$ over triples of type $c$.
Average uniformly over the $c$ pairs in each triple. Use
\eqref{eq:gnremove} for both members and $L_{T,i}\ge A_T$ for the
remaining direction $i$. The total weight of each singleton in these
averages is $a_2=12/6=2$ or $a_3=8/6=4/3$, by signed permutations of the
directions. Only the incidence counts use symmetry. Together with
$L_{T,j}\ge A_T$ for all three members, this gives a contribution of at
least $2\max\{B_c,a_c s A_1\}$ for each type.

In a five-element set $T$ the eight perpendicular pairs have degrees
$4,3,3,3,3$ at the five directions. Sum \eqref{eq:gnremove} over both
members of each pair and add the four missing terms, each at least $A_T$.
Dividing by four gives
\[
 \sum_{j\in T}L_{T,j}-A_T
 \ge \frac{s}{2}\sum_{\{j,k\}\subset T,\ j\perp k} A_{T\setminus\{j,k\}} .
\]
Each triple of type $c$ occurs $c$ times, once for each perpendicular
pair in its complement. The left side is also at least $4A_T$. Thus
\begin{equation}\label{eq:gnincidence}
 \Gamma\ge 2\sum_{c=2,3}\max\{B_c,a_c s A_1\}
     +4\max\left\{A_5,\frac{s}{8}(2B_2+3B_3)\right\} .
\end{equation}
For $s=r$, retaining only $4A_5$ in the last term gives the square
bound. Indeed with $a=10r/3$ we get
$\Gamma\ge2\max\{A_3,aA_1\}+4A_5\ge 2aA/(1+a)$, yielding
\eqref{eq:sq} by \eqref{eq:gnradial}.

To use both terms, first note that $0<r<R\le u^2<1$. In fact with
$q=h/u$ we have
\[
 e:=w/u-1=\frac{u^2q}{1+q+u^2}\le\frac{q}{2+q},\qquad
 (1+e)^2\le1+q,\qquad R=r(1+e)^2 .
\]
Put $\eta=d(s)$ and $b_c=\eta-(4-\eta)cs/8$. We have $0<\eta<2$ and
$\eta/(4-\eta)=s(5+3s)/(3+5s)\ge s$, so $0\le b_c\le2$.
Bound the last term of \eqref{eq:gnincidence} below by
$\eta A_5+(4-\eta)s(2B_2+3B_3)/8$. For each other maximum use
$2\max\{B_c,z\}\ge b_c B_c+(2-b_c)z$. The coefficient of each $B_c$
is now $\eta$. Since $a_2+a_3=10/3$ and $2a_2+3a_3=8$, we obtain
\[
 \Gamma-\eta A\ge\left[-\eta+(2-\eta)\tfrac{10}{3}s+(4-\eta)s^2\right]A_1=0 .
\]
Equations \eqref{eq:gnode} and \eqref{eq:gnradial} now give
$B\ge(D_6+h\,d(s))A$. The function
$d(s)=2s/(3+s)+6s/(1+3s)$ is strictly increasing and exceeds
$20s/(3+10s)$ for $s>0$, proving the strict comparisons.

On the cubic lattice translate each outer side by one step along the
third axis perpendicular to its square and join corresponding endpoints.
These detours lie in $x+[-1,1]^3$. For passage to the limit correct the
couplings on the six incident edges, the outer sides and these detours
at a fixed center. Delete all further couplings incident to the center.
These changes have vanishing total size by row convergence at the
finitely many vertices involved. If the total absolute
change is $\delta$, the normalized density ratio lies between
$e^{-2\delta}$ and $e^{2\delta}$. As $\delta\to0$ the change in any
bounded local expectation tends to zero. This proves the assertion for
each fixed list in the limiting state.
\end{proof}

\subsection{Explicit high-temperature intervals}
Set $D_6=D_{\rm sq}=D_+=D_*=+\infty$ at $\beta=0$. The function $u_N$
increases continuously from zero to one, the latter limit following by
concentration of the tilted measure on caps about the first axis.

\begin{corollary}\label{cor:sqrange}
Let $u_N(\beta_N)=1/5$. Then $D_{\rm sq}>6$ throughout $0\le\beta\le\beta_N+N/(20N+400)$.
\end{corollary}
\begin{proof}
For $0<\beta<\beta_N$ use $u(D_6-6)=(1-u)(1-5u)$. It remains to check the interval
starting at $\beta_N$. Write $t=\beta$, $u=u_N(t)$, $g_0=t u'/u$ and
$b=(1-u^2)/(1+u^2)$. The one-site differential equation gives
\[
 g_0'=\frac{1+u^2}{u}(b-g_0),\qquad b'<0 .
\]
Since $g_0$ and $b$ both tend to one at zero, $b<g_0<1$ for $t>0$.
Indeed the linear equation for $g_0-b$ has positive forcing $-b'$.
Start at $\epsilon>0$ and let $\epsilon\downarrow0$, using that the
initial difference is multiplied by a factor at most one. Hence
$u'\le u/t\le1/N$ and $t(1-u^2)=(N-1+g_0)u\le Nu$. Throughout this
interval,
\[
 1/5\le u\le 1/5+1/(20N+400)\le17/84,\qquad
 h>\frac{(1-u^2)^2}{Nu(1+u^2)}>4.3/N .
\]
The gain $20hu^3/(3u+3h+10u^3)$ increases in each of $h,u$ separately.
Consequently
\[
 \begin{aligned}
 D_{\rm sq}-D_6 &\ge\frac{0.688}{0.68N+12.9}>\frac1{N+20},\\
 6-D_6 &=\frac{(1-u)(5u-1)}u\le20(u-1/5)\le\frac1{N+20} .
 \end{aligned}
\]
This proves the claim.
\end{proof}

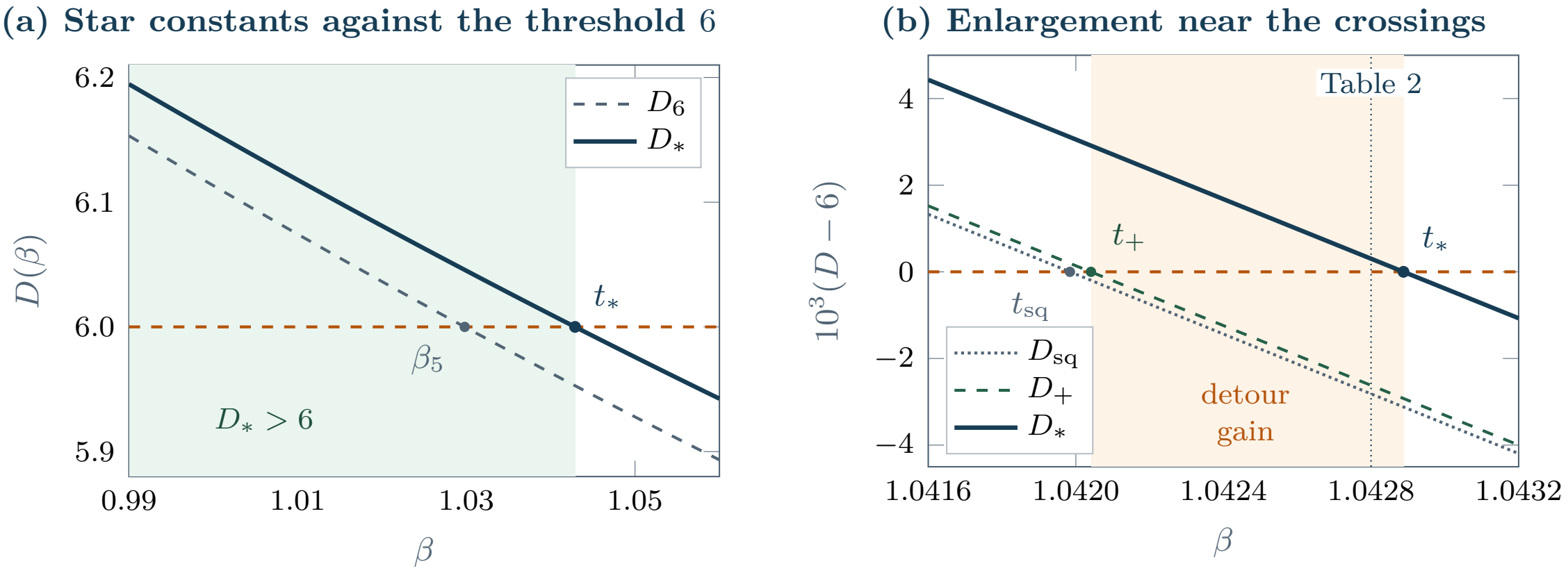
\begin{figure}[tbp]
\centering
\pgfplotsset{
  starplot/.style={
    width=72mm, height=55mm, scale only axis=false,
    font=\footnotesize,
    tick label style={font=\scriptsize},
    label style={font=\footnotesize},
    axis line style={slate}, tick style={slate},
    every axis label/.append style={text=slate},
    legend style={font=\scriptsize, draw=slate!40, fill=white, inner sep=1.5pt,
                  row sep=-1pt, cells={anchor=west}},
    xticklabel style={/pgf/number format/fixed, /pgf/number format/fixed zerofill},
    clip mode=individual,
  }
}
\begin{minipage}[t]{0.49\textwidth}
\centering
\panel{(a) Star constants against the threshold $6$}
\begin{tikzpicture}
\begin{axis}[starplot,
  xmin=0.99, xmax=1.06, ymin=5.88, ymax=6.21,
  xtick={0.99,1.01,1.03,1.05},
  xticklabel style={/pgf/number format/precision=2},
  ytick={5.9,6.0,6.1,6.2},
  yticklabel style={/pgf/number format/fixed, /pgf/number format/fixed zerofill, /pgf/number format/precision=1},
  xlabel={$\beta$}, ylabel={$D(\beta)$},
  legend pos=north east]
  \fill[sagelight] (axis cs:0.99,5.88) rectangle (axis cs:1.042888,6.21);
  \draw[accent, dashed, thick] (axis cs:0.99,6) -- (axis cs:1.06,6);
  \addplot[slate, thick, dashed] table[x=beta, y=D6] {figures/data/star_wide.dat};
  \addplot[ink, very thick] table[x=beta, y=Dstar] {figures/data/star_wide.dat};
  \legend{$D_6$, $D_*$}
  \fill[slate] (axis cs:1.029803,6) circle (1.4pt);
  \fill[ink] (axis cs:1.042888,6) circle (1.6pt);
  \node[slate, anchor=north east] at (axis cs:1.0292,5.997) {$\beta_5$};
  \node[ink, anchor=south west] at (axis cs:1.0434,6.003) {$t_*$};
  \node[sage!80!black, align=center] at (axis cs:1.006,5.925) {\scriptsize $D_*>6$};
\end{axis}
\end{tikzpicture}
\end{minipage}\hfill
\begin{minipage}[t]{0.49\textwidth}
\centering
\panel{(b) Enlargement near the crossings}
\begin{tikzpicture}
\begin{axis}[starplot,
  xmin=1.0416, xmax=1.0432, ymin=-4.5, ymax=5,
  xtick={1.0416,1.0420,1.0424,1.0428,1.0432},
  xticklabel style={/pgf/number format/precision=4, rotate=0},
  ytick={-4,-2,0,2,4},
  xlabel={$\beta$}, ylabel={$10^3(D-6)$},
  legend pos=south west]
  \fill[accentlight] (axis cs:1.042041,-4.5) rectangle (axis cs:1.042888,5);
  \draw[accent, dashed, thick] (axis cs:1.0416,0) -- (axis cs:1.0432,0);
  \draw[ink, densely dotted] (axis cs:1.0428,-4.5) -- (axis cs:1.0428,5);
  \addplot[slate, thick, densely dotted] table[x=beta, y=Dsq] {figures/data/star_zoom.dat};
  \addplot[sage, thick, dashed] table[x=beta, y=Dplus] {figures/data/star_zoom.dat};
  \addplot[ink, very thick] table[x=beta, y=Dstar] {figures/data/star_zoom.dat};
  \legend{$D_{\rm sq}$, $D_+$, $D_*$}
  \fill[slate] (axis cs:1.041984,0) circle (1.4pt);
  \fill[sage] (axis cs:1.042041,0) circle (1.4pt);
  \fill[ink] (axis cs:1.042888,0) circle (1.6pt);
  \node[slate, anchor=north east] at (axis cs:1.04197,-0.15) {$t_{\rm sq}$};
  \node[sage!80!black, anchor=south west] at (axis cs:1.04206,0.15) {$t_+$};
  \node[ink, anchor=south west] at (axis cs:1.04290,0.15) {$t_*$};
  \node[ink, anchor=north, fill=white, inner sep=1pt] at (axis cs:1.0428,4.7) {\scriptsize Table~\ref{tab:gnstar}};
  \node[accent, align=center] at (axis cs:1.04246,-3.3) {\scriptsize detour\\[-1pt]\scriptsize gain};
\end{axis}
\end{tikzpicture}
\end{minipage}
\caption{\textbf{High-temperature thresholds for $N=5$ (Corollary~\ref{cor:gnstarrange} and Table~\ref{tab:gnstar}).}
(a) Exact values of $D_6$ and $D_*$. On the shaded interval $\beta<t_*$ we have $D_*>6$, which gives the random-walk bound of Proposition~\ref{prop:gnwalk} at all orders. The crossing of $D_6$ is $\beta_5=1.02980$.
(b) Enlargement of $10^3(D-6)$ near the crossings $t_{\rm sq}=1.041984<t_+=1.042041<t_*=1.042888$. The certified endpoint $1.0428$ of Table~\ref{tab:gnstar} (dotted line) lies above $t_+$ and below $t_*$. The shaded interval is the gain from the three-edge detours.}
\label{fig:starplot}
\end{figure}

\begin{corollary}[Extended high-temperature range]\label{cor:gnstarrange}
For every finite $N\ge1$ the first positive solutions $t_{\rm sq},t_+,t_*$
of $D_{\rm sq}=6$, $D_+=6$, $D_*=6$, respectively, exist and satisfy
\begin{equation}\label{eq:gnstarrange}
 \beta_N+\frac{N}{20N+400}<t_{\rm sq}<t_+<t_*<u_N^{-1}(21/100) .
\end{equation}
We have $D_*>6$ on $[0,t_*)$. In particular each row of
Table~\ref{tab:gnstar} certifies the entire closed interval $[0,t]$
in that dimension, with $D_{\rm sq}(t)<D_+(t)<6$ at its right endpoint (illustrated for $N=5$ in Figure~\ref{fig:starplot}).
\end{corollary}

\begin{table}[htbp]
\centering
\caption{\textbf{Certified endpoints.} The last three columns bound
$10^8(D(t)-6)$ for the indicated comparison constants.}\label{tab:gnstar}
\begin{tabular}{rrrrr}
\toprule
$N$ & $t$ & $D_{\rm sq}$ (upper) & $D_+$ (upper) & $D_*$ (lower) \\
\midrule
  5 & 1.0428  & $-281628$ & $-262057$ & $30264$ \\
  6 & 1.2526  & $-273181$ & $-251462$ & $17286$ \\
 10 & 2.0912  & $-214954$ & $-187875$ & $10256$ \\
 20 & 4.1836  & $-129147$ &  $-99023$ & $9421$ \\
100 & 20.8685 &  $-26352$ &   $-9935$ & $1624$ \\
\bottomrule
\end{tabular}
\end{table}

\begin{proof}
We show that all three constants decrease strictly up to $u=21/100$.
By the proof of Corollary~\ref{cor:sqrange}, $g_0'<0$, so $h=g_0/t$
decreases as $u=u_N(t)$ increases. Each gain over $D_6$ is $h f(s)$,
where $(f,s)$ is $(d_{\rm sq},r)$, $(d,r)$ or $(d,R)$, with
$d_{\rm sq}(s)=20s/(3+10s)$. Both functions vanish at zero, are increasing
and concave, and have derivative $20/3$ at zero. For $d$ use the sum of
two fractions in the proof of Lemma~\ref{lem:gnstar}. In particular
$s f'(s)\le f(s)$ and $0<f'(s)\le20/3$.

Treat $u,h$ as independent variables. Write $s=r(1+e)^2$ with $e=0$
for $s=r$ and $e=u^2h/(u+h+u^3)$ for $s=R$. Since $\partial_h e\ge0$,
\[
 \partial_h s\ge-\frac{s}{u+h},\qquad
 \partial_h(h f(s))\ge f(s)-\frac{h}{u+h}s f'(s)\ge0 .
\]
Also $e\le u^2$, $\partial_u e\le2u$ and $\partial_u r\le3u^2/(u+h)$.
Thus $h\partial_u s\le u^2(1+u^2)(3+7u^2)$. Along the curve $h=h(t)$
each of the three constants satisfies
\[
 \frac{\dd D}{\dd u}\le 5-u^{-2}+\frac{20}{3}u^2(1+u^2)(3+7u^2)<0
 \qquad (0<u\le21/100),
\]
as is seen by evaluating the increasing upper bound at $21/100$.
At that endpoint $hr\le u^3$ gives
\[
 D_*\le 1/u+5u+\tfrac{20}{3}u^3(1+u^2)^2<59/10 .
\]
Continuity, the strict comparisons and Corollary~\ref{cor:sqrange}
prove \eqref{eq:gnstarrange}.

To reproduce Table~\ref{tab:gnstar}, take each decimal $t$ as an exact
rational number. Put $a_0=1$ and
\[
 \frac{a_{k+1}}{a_k}=\frac{t^2}{2(k+1)(N+2k)},\qquad
 S=\sum_{k=0}^{24}a_k,\qquad B=\sum_{k=0}^{24}\frac{a_k}{N+2k},\qquad
 T=\frac{a_{25}}{1-a_{26}/a_{25}} .
\]
The ratios decrease and $a_{26}/a_{25}<1$. Thus $T$ bounds the tail of
$Z(t)=\sum a_k$, and $T/(N+50)$ bounds that of
$Z'(t)/t=\sum a_k/(N+2k)$. In each row we obtain
\[
 0<u_-:=\frac{tB}{S+T}\le u\le u_+:=\frac{t(B+T/(N+50))}{S}<21/100 .
\]
Set
\[
 h_\pm=1/u_\mp-u_\mp-(N-1)/t,\qquad
 r_\pm=\frac{u_\pm^3}{u_\mp+h_\mp},\qquad
 R_-=\frac{u_-}{u_++h_+}\left(u_-+\frac{h_-r_-}{1+r_-}\right)^2 .
\]
By \eqref{eq:gnode}, $0<h_-\le h\le h_+$ in each row, hence
$r_-\le r\le r_+$ and $R_-\le R$. Since $D_6$ decreases in this range, upper bounds for
$D_{\rm sq},D_+$ are $1/u_-+5u_-+h_+f(r_+)$ with $f=d_{\rm sq},d$,
respectively. A lower bound for $D_*$ is $1/u_++5u_++h_-d(R_-)$. Subtract
six, multiply by $10^8$ and round upper bounds up and lower bounds down.
Strict decrease now gives the assertion on each closed interval.
\end{proof}

\subsection{A walk bound at all orders}
\begin{proposition}\label{prop:gnwalk}
In a ferromagnetic limit with $D_*>6$, let $P_{\rm rw}$ be the transition
matrix of simple random walk on $\Z^3$ and put
\[
 \lambda=6/D_*,\qquad K=\sum_{r\ge0}\lambda^r P_{\rm rw}^r .
\]
One may also use any of $D_6,D_{\rm sq},D_+$ in place of $D_*$ whenever
that constant exceeds six.
For arbitrary unit vectors $b_i$ and possibly repeated sites,
\begin{equation}\label{eq:gnwalk}
 \left|\E\prod_{i=1}^{2k}(b_i\cdot S_{x_i})\right|
 \le\sum_\pi\prod_{ij\in\pi}K(x_i,x_j) .
\end{equation}
In particular $g$ decays exponentially and, for any real finitely supported
coefficients and $p\ge2$,
\begin{equation}\label{eq:gnblock}
 \left\|\sum_x c_x S_x^j\right\|_p
 \le \sqrt{\frac{p+2}{1-\lambda}}\left(\sum_x c_x^2\right)^{1/2}.
\end{equation}
\end{proposition}
\begin{proof}
By assumption $0\le\lambda<1$. For a list $A$ let
$M_A(x)=\E[X_x\prod_{i\in A} X_{x_i}]$. It takes values in $[0,1]$.
Off the list use Lemma~\ref{lem:gnstar} with \eqref{eq:gnstarplus}.
At $x=x_j$ remove the factor
$X_x^2$ for an upper bound, since $1-X_x^2=\sum_{a>1}(S_x^a)^2$ and
coordinate monomials have nonnegative expectations. Hence
\[
 M_A\le\lambda P_{\rm rw}M_A+
 \sum_{j\in A}\one_{\{x_j\}}\,\E\prod_{i\in A\setminus\{j\}} X_{x_i}.
\]
At $\beta=0$ this holds with $\lambda=0$ by deleting the incident
couplings at the center as in the lemma, which makes its spin independent
and uniform. Iteration leaves a remainder bounded by $\lambda^r$ after
$r$ steps. Induction on the list length now gives \eqref{eq:gnwalk}
for first coordinates. In finite volume, expanding the bonds and pairing
at vertices expresses a general directional moment as a sum with
nonnegative coefficients times products of scalar products of paired end
directions. Replacing these scalar products by one bounds the absolute
value by the first-coordinate moment. This comparison passes to the limit.

Each row sum of $K$ equals $(1-\lambda)^{-1}$ and for $\lambda>0$,
$K(x,y)\le\lambda^{|x-y|_1}/(1-\lambda)$. In particular
$g(z)\le N K(0,z)$. For the $2k$-th moment of a linear combination,
apply \eqref{eq:gnwalk} with $|c_x|$. Each pair contributes at most
$(1-\lambda)^{-1}\sum c_x^2$ by the row sum. The number of matchings is
$(2k-1)!!\le(2k)^k$. Taking the least even integer at least $p$ proves
\eqref{eq:gnblock}.
\end{proof}

For $D_*>6$, in particular throughout the ranges of Corollaries~\ref{cor:sqrange}
and~\ref{cor:gnstarrange}, \eqref{eq:gnblock} implies \eqref{eq:blockbound}
since $\chi_n\ge1$. It also bounds the normalized box norm in
\eqref{eq:endpointbox} by $\sqrt{27(p+2)/(1-\lambda)}$, since
$|Q_n|\le27n^3$. At $D_*=6$ the remainder bound $\lambda^r$ no longer
tends to zero.

\subsection{Summable correlations}
The next theorem uses only stationarity and the finite zero-field
ferromagnetic approximation. The condition on $D_*$ is needed only for
the application of Proposition~\ref{prop:gnwalk}.

\begin{theorem}[White-noise mixture]\label{thm:gnnoise}
Let a ferromagnetic limit satisfy $\chi=\sum_{z\in\Z^3} g(z)<\infty$.
Let $\mathcal I_S$ denote the translation-invariant events of the spin law.
Then
\begin{equation}\label{eq:gnnoise}
 \Phi_n\ \Longrightarrow\ \sqrt V\,(\mathcal W_1,\ldots,\mathcal W_N),
 \qquad V=\frac1{N\chi}\sum_{z\in\Z^3}
          \E[S_0\cdot S_z\mid\mathcal I_S],
\end{equation}
where the $\mathcal W_j$ are independent standard real white noises on
$\R^3$, independent of $V$. The series has nonnegative terms almost surely,
$V\ge1/(N\chi)$ and $\E V=1/N$. The full sequence converges in law as
random distributions locally, with convergence of all mixed second moments
of test evaluations. The limit is spatially $\OO(3)$ invariant. In an
ergodic state $V=1/N$ almost surely.

If $g$ decays faster than every power then all mixed test moments converge.
In particular this holds for $D_*>6$ by Proposition~\ref{prop:gnwalk}.
\end{theorem}
\begin{proof}
\emph{A stationary representation by signs.}
In finite volume condition on the amplitudes $w_x^j=|S_x^j|$. The coordinate
signs for distinct $j$ then form independent Ising models with couplings
$J_{xy}w_x^j w_y^j$. A sign at zero amplitude can be chosen independently.
For signs $\sigma,\tau$ and $b\ge0$ use
\[
 e^{b\sigma\tau}=e^b\big(e^{-2b}+(1-e^{-2b})\one_{\{\sigma=\tau\}}\big).
\]
Expanding the product gives a partition $\pi_j$ into classes of sites
joined by the chosen equality constraints. Given all amplitudes and
partitions, each class in each coordinate carries an independent fair sign.

Record the partitions by their pair indicators on all sites. The space of
equivalence relations is closed in the compact product of the indicator
spaces. Take a joint subsequential limit of the amplitudes and these
relations on lattice windows. On each finite set the conditional sign
average of a continuous spin test is a continuous function of the restricted
environment. Thus the same representation holds in the limit, including
when a connection on a fixed window ran outside that window. If necessary
average the environment law over translations in growing cubes and take a
further limit. The sign averaging rule commutes with translations, so the
spin marginal remains the prescribed stationary law. Denote the resulting
stationary environment by $\mathcal E$ and its invariant events by
$\mathcal I_{\mathcal E}$. We have
\begin{equation}\label{eq:gnclass}
 H_{x,z}^j:=\E[S_x^j S_{x+z}^j\mid\mathcal E]
   =w_x^j w_{x+z}^j\one_{\{x\sim_{\pi_j}x+z\}},\qquad
 \E H_{x,z}^j=g(z)/N .
\end{equation}

\emph{Conditional variances.}
For real smooth compactly supported tests $f_j$, the variable
$\sum_j\Phi_n^j(f_j)$ is conditionally a sum of independent signs with
coefficients
\[
 B_{C,j}=\frac1{\sqrt{n^3\chi_n}}\sum_{x\in C} f_j(x/n)w_x^j,
 \qquad C\in\pi_j .
\]
Its conditional variance satisfies
\begin{align}
 \sum_{j,C} B_{C,j}^2
 &=\frac1{n^3\chi_n}\sum_{j,x,z} f_j(x/n)f_j((x+z)/n)H_{x,z}^j
 \ \xrightarrow{L^1}\ \sum_j V_j\int_{\R^3} f_j^2 ,\label{eq:gnvariance}\\
 V_j&=\frac1\chi\sum_z\E[H_{0,z}^j\mid\mathcal I_{\mathcal E}].\notag
\end{align}
For fixed $z$ the translated test differs from $f_j(x/n)$ by a uniformly
vanishing error. The mean ergodic theorem on growing rectangles followed
by step approximation applies to the weights $f_j^2$. By
\eqref{eq:gnclass} the expected absolute tail over $|z|_\infty>R$ is bounded
by $C_f\sum_{|z|_\infty>R}g(z)$ uniformly in $n$, since $\chi_n\ge1$.
This proves \eqref{eq:gnvariance}, gives $\E V_j=1/N$ and proves convergence
of the second moments, including mixed ones by polarization.

\emph{No large coefficient.}
Write $A_{C,j}$ for the same coefficient with $|f_j|$ in place of $f_j$.
The expected sum of their squares is bounded uniformly in $n$ by the same
row sum. For one class, the part of $A_{C,j}^2$ with
$|x-y|_\infty\le R$ is at most
$C_f(2R+1)^3 n^{-3/2} A_{C,j}$, by summing over $y$ first.
The maximum of $A_{C,j}$ is bounded in $L^2$. The remaining parts,
\emph{summed} over all classes and coordinates, have expectation at most
$C_f\sum_{|z|_\infty>R}g(z)$. Sending $n$ and then $R$ to infinity gives
$\E\max_{C,j}|B_{C,j}|^2\to0$.

The conditional characteristic function at one is $\prod_{C,j}\cos B_{C,j}$.
On the event $\max|B_{C,j}|\le1/2$ its logarithm differs from
$-\tfrac12\sum B_{C,j}^2$ by at most
$C\max|B_{C,j}|^2\sum B_{C,j}^2$, which tends to zero in probability.
By boundedness and \eqref{eq:gnvariance} the unconditional characteristic
function thus tends to $\E\exp(-\tfrac12\sum_j V_j\int f_j^2)$.
This proves convergence of all finite-dimensional laws. For tightness,
\eqref{eq:gnclass} gives
$\E|\sum c_x S_x^j|^2\le(\chi/N)\sum |c_x|^2$.
On each fixed cube multiply the fields by a smooth cutoff supported in
its interior and test against the Fourier modes of the cube. Their second
moments are uniformly bounded, hence the expected squared $H^{-s}$ norm
is bounded for $s>3/2$. Compact embedding into $H^{-t}$ for $t>s$ and
exhaustion by cubes give local tightness.

\emph{One variance for all components.}
For distinct $i,j$, take the same spatial test in the internal directions
$e_i,e_j,(e_i+e_j)/\sqrt2$. Internal symmetry implies equality of the
Laplace transforms of $V_i,V_j,(V_i+V_j)/2$. Strict convexity of
$v\mapsto e^{-v}$ forces $V_i=V_j$ almost surely. Denote the common
variable by $V$, also for $N=1$.

To identify $V$ from the spin law, average
$S_x^j S_{x+z}^j-H_{x,z}^j$ over a cube $Q$ for fixed $z$. The conditional
covariance between summands at $x,y$ vanishes unless the classes are
distinct within each pair and the unordered pairs of classes agree.
Accounting for both possible orders bounds its absolute value by
\[
 w_x^j w_y^j\one_{\{x\sim_{\pi_j}y\}}
 +w_x^j w_{y+z}^j\one_{\{x\sim_{\pi_j}y+z\}} .
\]
Consequently the second moment of the average is at most
$2\chi/(N|Q|)$ by \eqref{eq:gnclass}. The two cube averages have the
same ergodic limit, which proves on the joint space that
\[
 \E[S_0^j S_z^j\mid\mathcal I_S]
 =\E[H_{0,z}^j\mid\mathcal I_{\mathcal E}]\ge0 .
\]
Summing over $j,z$ proves the formula in \eqref{eq:gnnoise}. The term
at $z=0$ gives the asserted lower bound. The limiting characteristic
function now involves only the common variance and the squared $L^2$
norms of the tests, giving spatial orthogonal invariance.

\emph{Higher moments.}
For $2k$ labels the conditional sign average can be nonzero only when
each class in each coordinate carries an even number of labels. In that
case there is a matching within those classes. After restoring the
amplitudes, bound the conditional moment by a sum over matchings of
equal coordinate labels, using the factor $H_{x_i,x_l-x_i}^{j_i}$ for a
pair $il$. Each such factor lies in $[0,1]$. H\"older with exponent $k$
and \eqref{eq:gnclass} give
\begin{equation}\label{eq:gnfixed}
 \left|\E\prod_{i=1}^{2k}S_{x_i}^{j_i}\right|
 \le\sum_\pi\prod_{il\in\pi}\big(g(x_i-x_l)/N\big)^{1/k},
\end{equation}
where one may restrict to pairings within each coordinate. If
$\sum_z g(z)^{1/k}<\infty$, the row sum as in the proof of
Proposition~\ref{prop:gnwalk} bounds the $2k$-th moments of smeared
fields uniformly in $n$. Under the stated decay assumption this holds
for every $k$. H\"older's inequality and uniform integrability then give
convergence of every mixed test moment. For $D_*>6$ one can also use
\eqref{eq:gnblock} directly.
\end{proof}

\begin{corollary}\label{cor:gnseparated}
Under the faster-than-polynomial decay assumption in
Theorem~\ref{thm:gnnoise}, the normalized separated lattice moments
converge locally uniformly to zero, with vanishing angular defect
\eqref{eq:defect}. For $D_*>6$ they also satisfy the factorial bounds
\eqref{eq:rawdiff} on forward differences.
\end{corollary}
\begin{proof}
Write $a_n=\chi_n/n^3$ and $F_n(X)=a_n^{-k/2}\E\prod_i S_{x_i}^{j_i}$
for $k$ labels. Odd moments vanish. If the minimum pair distance is at
least $\delta n$ with $\delta>0$, use \eqref{eq:gnfixed} and
$a_n^{-1}\le n^3$. This gives uniform convergence to zero, including
under simultaneous rotations followed by bounded rounding. For $D_*>6$,
\eqref{eq:gnwalk} gives $|F_n|\le C n^{3k/2}e^{-cn}$ even at minimum
distance $\delta n/2$. Thus for any forward coordinate difference of
order $m=|\alpha|\le\delta n/4$,
\[
 n^m|\Delta^\alpha F_n(X)|\le C n^{3k/2}e^{-cn}(2n)^m
 \le C_1^{m+1}m! .
\]
The last inequality uses $(cn/2)^m/m!\le e^{cn/2}$.
\end{proof}

\section{Free Potts fields}\label{sec:potts}
Take unit simplex vectors $Y(1),\ldots,Y(q)$ in $\R^{q-1}$, with mean zero and uniform covariance $\Sigma=I/(q-1)$. Put $S_x=Y(\sigma_x)$. Under the Edwards--Sokal representation \cite{ES} with $p=1-e^{-\beta}$, conditionally on the free random-cluster configuration distinct clusters get independent uniform colours. Thus $g(x)=\phi^{\rm f}(0\leftrightarrow x)$. More generally any list of centered colour functions $Y_i$ satisfies
\begin{equation}\label{eq:colour}
 \E\prod_iY_i(\sigma_{x_i})=\E_{\phi^{\rm f}}
 \prod_{B\in\pi(x)}\left(q^{-1}\sum_{a=1}^q\prod_{i\in B}Y_i(a)\right),
\end{equation}
where $\pi(x)$ partitions the labels by connectivity, including repetitions. The third moment of $\one_{\sigma_x=1}-1/q$ equals $(q-1)(q-2)/q^3$.

The free bond laws increase with the domain by the monotone conditional edge probabilities. For finitely many sites, joint requirements that given pairs be connected converge as well. Bound the event from below by connections inside a fixed smaller box and from above by infinite-volume connections, then increase the smaller box. Inclusion-exclusion identifies the law of the partition and gives a common free spin limit. Reflection positivity passes from mirror-symmetric free domains. For site planes use conditional independence as above, and for axial bond planes use the positive crossing matrix $\one\one^{\mathsf T}+(e^\beta-1)I_q$. Thus the transfer argument applies whenever \eqref{eq:blockbound} holds.

\subsection{Two explicit limits}
The free bond law is mixing, hence ergodic, and has at most one infinite cluster almost surely \cite[Cor.~4.23 and Thm.~4.33(c)]{G}. First let $\chi=\E|C(0)|<\infty$ and take a vector test $F$. Retain only clusters of size $\le L$. Given the bonds these give independent centered contributions to the normalized sum bounded by $C_F L/\sqrt{n^3\chi_n}$. Their conditional variance is
\[
 \frac{1}{n^3\chi_n}\sum_x \one_{|C(x)|\le L}\sum_{y\in C(x)} F(x/n)^{\mathsf T}\Sigma F(y/n).
\]
At fixed $L$, replacing $F(y/n)$ by $F(x/n)$ costs $O_{F,L}(n^{-1})$. Weighted spatial ergodic averages, first on boxes and then by uniform approximation, give the variance limit
\[
 \frac{\E[|C(0)|\one_{|C(0)|\le L}]}{\chi}\int F(x)^{\mathsf T}\Sigma F(x)\dd x .
\]
The bounded summands and bounded total variance give Gaussian convergence by the characteristic function expansion. The omitted part has second moment at most $C_F\E[|C(0)|\one_{|C(0)|>L}]$ by counting partners. Let $L$ increase. This proves white noise convergence using the tightness proof of Proposition~\ref{prop:transfer}. If the cluster size has moments of every order, conditional Hoeffding, followed by Cauchy--Schwarz within clusters and Minkowski, gives
\[
 \left\|\sum_x b_x\cdot S_x\right\|_r
 \le C\sqrt r\left\|\sum_C\left|\sum_{x\in C} b_x\right|^2\right\|_{r/2}^{1/2}
 \le C\sqrt r\,\|b\|_{\ell^2}\,\big\||C(0)|\big\|_{r/2}^{1/2} .
\]
This gives moment convergence for each fixed order. For mutually separated sites at distances at least $\rho n$, a nonzero contribution in \eqref{eq:colour} requires the first site to share a cluster of size at least $\rho n$. Arbitrarily high size moments then imply vanishing even after the normalization $a_n^{-k/2}\le n^{3k/2}$.

When $\theta_{\rm f}>0$, denote the colour of the infinite cluster by $U_\infty$. Its contribution to $n^{-3}\sum f(x/n)S_x$ tends to $\theta_{\rm f}Y(U_\infty)\int f$ by ergodicity. Two sites at distance $R$ sharing a finite cluster have probability at most $\phi^{\rm f}(R\le |C(0)|<\infty)$, tending to zero. Splitting the variance into bounded and larger separations shows the finite-cluster contribution tends to zero in $L^2$. Uniform boundedness and Lemma~\ref{lem:regimes} give $a_n\to8\theta_{\rm f}^2$ and
\[
 \Phi_n(f)\longrightarrow 8^{-1/2}Y(U_\infty)\int f
\]
in every finite $L^p$. These limits include odd moments. There is also a pointwise limit. For labels at pairwise distances at least $\rho n$, a shared finite cluster has probability $o(1)$ by the same tail estimate and a union bound. In its absence the only surviving colour average comes from the event that all sites belong to the infinite cluster. For the increasing indicators $I_i$ of infinite connection,
\[
 0\le\Cov\Big(I_k,\prod_{i<k}I_i\Big)
     \le\sum_{i<k}\Cov(I_k,I_i).
\]
Indeed, both the product and the sum minus the product are increasing, so this follows by positive association. Mixing makes the right side $o(1)$ uniformly at these separations. Induction gives $\E\prod I_i=\theta_{\rm f}^k+o(1)$. Thus $F_n$ converges uniformly there to $8^{-k/2}\E\prod_iY^{j_i}(U_\infty)$, proving \eqref{eq:defect}.

Strictly below the transition in inverse temperature, exponential decay follows from \cite[Thm.~1.2]{DRT}. It gives all cluster-size moments by a radius bound. Strictly above, the free and wired thresholds agree \cite[(5.4)]{G}. For sufficiently large $q$ the large-$q$ theorem \cite[Thm.~7.33(d), (7.81)--(7.83)]{G} gives exponential decay up to the transition on the free side. Uniform subcritical bounds pass first to each fixed finite free box at the transition by continuity and then to the exhaustion limit. These statements make no assumption about continuity of the transition for the remaining $q$.

\subsection{One weighted cluster suffices}
For nonnegative weights supported in $Q_{\lceil An\rceil}$, write
$W_C=\sum_{x\in C}w_x$ and $M=\max_C W_C$, with clusters taken in the entire lattice. In particular the paths defining them may leave the support.
\begin{proposition}\label{prop:largest}
For the free Potts law the block bound \eqref{eq:blockbound} for all components is equivalent, up to constants depending on $q,A$, to
\begin{equation}\label{eq:large}
 \|M\|_p\le C_A p\sqrt{\chi_n}\,\|w\|_2,\qquad p\ge2,
\end{equation}
uniformly over the indicated weights. Hence this single-cluster bound gives all mixed moment, field-law and lattice conclusions of Proposition~\ref{prop:transfer}.
\end{proposition}
\begin{proof}
For necessity take the mark $Z=(q\one_{\sigma=1}-1)/\sqrt{q-1}$, a linear functional of the simplex spin. Given the bonds, assign colour one to a largest cluster, breaking ties by a fixed rule. This has probability $1/q$. The other colours are centered and independent. Conditional Jensen therefore bounds the spin norm below by $q^{-1/p}\sqrt{q-1}\,\|M\|_p$.

For the converse scale $w$ so that $\sqrt{\chi_n}\|w\|_2=1$, the zero case being trivial. Put $D=\sum_C W_C^2$ and $S_j=\E\sum_C W_C^j$. Then $S_2=\E D\le C_A$ by the row-sum estimate. For integers $j_i\ge2$ we have
\begin{equation}\label{eq:deletion}
 \E\sum_{C_1,\ldots,C_l\ {\rm distinct}}\prod_i W_{C_i}^{j_i}\le\prod_i S_{j_i} .
\end{equation}
Indeed, in a finite free graph expand the powers into marked sites and reveal the cluster of the first mark of the first group. Its other marks must belong to it, and all other groups must avoid it. The remaining law is free on the complement. Apply induction there to bound the probability of the remaining requirements by a product of individual group connection probabilities. Each individual event is increasing and its probability is bounded above by that in the original free graph. This argument uses monotonicity only after separating the groups. Sum and pass to the limiting partition of the support.

In fact, for every real $j>2$,
\begin{equation}\label{eq:singledelete}
 S_j\le \E M^j+ S_2\,\E M^{j-2} .
\end{equation}
Remove one maximum from the sum. Each remaining term is at most $W_C^2(\max_{C'\ne C}W_{C'})^{j-2}$. Sum this upper bound over all clusters, with empty maximum zero. Mark the cluster $C$ by expanding $W_C^2$ as an ordered pair. Given that entire cluster in a finite free graph, the maximum on the complement is increasing under addition of vertices and edges. Its conditional $(j-2)$-moment is bounded by the unconditional one on the original graph by free-domain monotonicity. Sum over the marked pair and pass to the limiting partition as above. This proves \eqref{eq:singledelete}. Hence $S_j\le(Cj)^j$ for integers $j\ge2$ under \eqref{eq:large}.
For $|c_x|\le w_x$ let $T=\sum_x c_x S_x^a$. Given the partition its contributions are independent, centered and bounded in modulus by $W_C$. In the expansion of an even moment of order $m$, each surviving partition of the labels has no singleton. Assign distinct clusters to its blocks and use \eqref{eq:deletion}. Counting set partitions by block size gives
\[
 \frac{\E|T|^m}{m!}\le [z^m]\exp\left(\sum_{j=2}^m S_j\frac{z^j}{j!}\right).
\]
At a sufficiently small fixed positive $z$ the exponential is bounded uniformly in $m$, since $j!\ge(j/e)^j$. The coefficients are nonnegative, so $\|T\|_m\le C' m$. Taking the next even order proves \eqref{eq:blockbound}.
\end{proof}

\subsection{A Gaussian criterion with unweighted boxes}
There is a related test which needs only a second moment but requires a smallness condition. Set $B_n=(n^3\chi_n)^{1/2}$ and $M_{A,n}=\max_C|C\cap Q_{\lceil An\rceil}|$.
\begin{proposition}\label{prop:small}
Suppose that $\E M_{A,n}^2=o(B_n^2)$ for each fixed $A\ge1$ along a sequence of scales. Every field limit along it is a nonzero centered Gaussian field with spatially orthogonally invariant covariance. If also $\|M_{A,n}\|_p=O_{A,p}(B_n)$ for every fixed finite $p\ge2$, all joint test moments converge along each weakly convergent subsequence, and \eqref{eq:defect} and \eqref{eq:rawdiff} hold on the given scales.
\end{proposition}
\begin{proof}
Use the preceding notation with weights $w_x=B_n^{-1}f(x/n)$ for a bounded nonnegative test, so $S_2=O_f(1)$ and $\E M^2=o(1)$. Designate one maximizer $C_*$, breaking ties deterministically, and put $R=D-M^2$. The diagonal terms in $R^2$ satisfy $W_C^4\le W_C^2 W_{C_*}^2$ for $C\ne C_*$. Consequently
\[
 R^2\le \sum_{C\ne C'} W_C^2 W_{C'}^2,\qquad
 \E R^2\le S_2^2
\]
by \eqref{eq:deletion} with two ordered blocks. Since $\E R=S_2-\E M^2$, this gives
\[
 \E(R-S_2)^2\le 2 S_2\E M^2 .
\]
It follows that $D-S_2\to0$ in $L^1$. By polarization of sums of positive and negative parts, the conditional variance of $\Phi_n(F)$ for a real vector test differs from its expectation by $o_{L^1}(1)$. Indeed it is $\sum_C b_C^{\mathsf T}\Sigma b_C$, where $b_C=B_n^{-1}\sum_{x\in C}F(x/n)$. Here $\max_C|b_C|\to0$ in probability and $\sum_C|b_C|^2$ is bounded in probability. In the conditional characteristic function, the logarithmic Taylor remainders at a fixed argument are bounded in total by $C\max_C |b_C|\sum_C|b_C|^2$ once the maximum is small. Averaging the bounded characteristic functions gives Gaussian approximation with the unconditional variance.

The rotation invariance of the limiting covariance follows from the field theorem above, applied to an auxiliary Gaussian field. On each lattice take a centered Gaussian spin field with the same matrix covariance as the Potts field and the same normalization. Its reflection positivity follows from positivity of the reflected covariance matrices. For exponentials of linear tests the reflected Gram matrix is a positive diagonal rescaling of the entrywise exponential of such a matrix, positive by the power series and the Schur product theorem. Linear combinations of the exponentials are dense in each cylinder $L^2$. The Gaussian field satisfies \eqref{eq:blockbound} by the row-sum bound, and the transfer proof uses only these moment estimates and $g(0)=1$. Consequently its subsequential limits are nonzero and rotation invariant. The characteristic-function comparison and tightness give the same conclusions for the Potts limits. With the extra moment bounds, the proof of Proposition~\ref{prop:largest} at each fixed order gives \eqref{eq:fixed} for the original spins, by using $w_x=B_n^{-1}\one_{Q_{\lceil An\rceil}}(x)$. Uniform integrability and Section~\ref{sec:raw} finish the proof.
\end{proof}

For $q\ge3$ a sufficient test for this smallness is that the normalized third moment of the box sum of $Z$ tends to zero for each $A$. Indeed, conditional colouring gives
\[
 \E\left(B_n^{-1}\sum_{x\in Q_{\lceil An\rceil}}Z_x\right)^3
 =\frac{q-2}{\sqrt{q-1}}\,\E\sum_C\left(\frac{|C\cap Q_{\lceil An\rceil}|}{B_n}\right)^3.
\]
The sum dominates the cube of the normalized maximum.

\section{One unweighted box at the observed scales}\label{sec:endpoint}

This section and the next two formulate several sufficient or equivalent moment criteria for sphere spins of arbitrary dimension $N$ and for free Potts states. Table~\ref{tab:criteria} shows how they are related to each other and to the block criteria of Sections~\ref{sec:transfer} and~\ref{sec:potts}.

\begin{table}[htbp]
\centering
\caption{\textbf{Guide to the conditional and equivalent moment criteria (Sections~\ref{sec:transfer}, \ref{sec:potts}--\ref{sec:infrared}).} Here $B_n=(n^3\chi_n)^{1/2}$, $U_n=\sum_{x\in Q_n} Z_x$, $M_n=B_n^{-1}\max_C|C\cap Q_n|$, and ``Target'' refers to the full spatial $\OO(3)$ field-law invariance and lattice estimates \eqref{eq:defect},\,\eqref{eq:rawdiff}.}
\label{tab:criteria}
\renewcommand{\arraystretch}{1.18}
\footnotesize
\begin{tabularx}{\textwidth}{@{}>{\raggedright\arraybackslash}p{31mm}>{\raggedright\arraybackslash}p{22mm}>{\raggedright\arraybackslash}p{20mm}>{\raggedright\arraybackslash}X@{}}
\toprule
\textbf{Criterion} & \textbf{Models} & \textbf{Scales} & \textbf{Relation to the conclusions} \\
\midrule
Weighted block bound \eqref{eq:blockbound} (Prop.~\ref{prop:transfer}) & Sphere (any $N$) \& Free Potts & Observed scales $\mathcal N$ & Sufficient for Target; equivalent to weighted max cluster \eqref{eq:large} for Potts (Prop.~\ref{prop:largest}) and to two-auxiliary-spin test (Prop.~\ref{prop:probes}) \\[3pt]
One-box unweighted \eqref{eq:endpointbox} (Thm.~\ref{thm:endpoint}) & Sphere (any $N$) \& Free Potts & Observed scales $\mathcal N$ & Sufficient for Target; for Potts $\Leftrightarrow$ largest cluster bound \eqref{eq:maxlimsup} \\[3pt]
Single local field strength (Cor.~\ref{cor:tilt}) & Sphere (any $N$) \& Free Potts & Uniform over $\mathcal N$ & $\Leftrightarrow$ uniform version of \eqref{eq:endpointbox}; for Potts $\Leftrightarrow$ $\sup_n \E e^{aM_n}<\infty$ \eqref{eq:potts-expmax} \\[3pt]
Two-box disconnection \eqref{eq:twobox} (Thm.~\ref{thm:twobox}) & Free Potts ($q\ge2$) & All dyadic scales & $\Leftrightarrow$ uniform \eqref{eq:endpointbox} $\Leftrightarrow$ $\sup_n \E e^{aM_n}<\infty$ \eqref{eq:potts-expmax} \\[3pt]
Conditional quantile (Lemma~\ref{lem:quantile}) & Sphere \& Free Potts & All dyadic scales & Sufficient (gives sub-Gaussian $\gamma=1/2$ in Prop.~\ref{prop:cubes}); for Potts $\Leftrightarrow$ wired one-arm bound $r^3\alpha(r)^2\le C\chi_r$ \eqref{eq:arm} (Prop.~\ref{prop:arm}) \\[3pt]
Uniform pressure \eqref{eq:pressure} (Prop.~\ref{prop:pressure}) & Sphere \& Free Potts & All dyadic scales & Sufficient for \eqref{eq:blockbound} with $\sqrt p$ in place of $p$ \\[3pt]
Quadratic susceptibility $\chi_n\ge\delta n^2$ (Prop.~\ref{prop:infrared-input}) & Even periodic sphere ($a_n\to0$) \& Free Potts ($\beta\le\beta_c$) & Scales with $\chi_n\ge\delta n^2$ & Sufficient for \eqref{eq:blockbound} via Fr\"ohlich--Simon--Spencer infrared domination \eqref{eq:infrared-input} \\
\bottomrule
\end{tabularx}
\end{table}

Let $\mathcal N$ be any unbounded set of positive integers. Use $Q_n$, $g$ and $\chi_n$ from \eqref{eq:norm} and set $B_n=(n^3\chi_n)^{1/2}$. For a zero-field ferromagnetic sphere limit as defined in Section~\ref{sec:oblique}, in any finite spin dimension, take $Z_x=S_x^1$. For the free integer Potts state with $q\ge2$ take $Z_x=Y(1)\cdot S_x$, with values $1$ and $-1/(q-1)$. The variance-one mark in the proof of Proposition~\ref{prop:largest} is $\sqrt{q-1}\,Z_x$. Write $U_n=\sum_{x\in Q_n} Z_x$.

\begin{theorem}[One-box criterion]\label{thm:endpoint}
For either class of states above, suppose there is a finite $C$ such that for each even integer $p\ge2$,
\begin{equation}\label{eq:endpointbox}
 \limsup_{n\to\infty,\ n\in\mathcal N}
 \left\| B_n^{-1}\sum_{x\in Q_n}Z_x\right\|_p\le Cp .
\end{equation}
The fields $\Phi_n$, $n\in\mathcal N$, are tight. Every weak limit is nonzero and invariant in law and in all mixed moments under spatial $\OO(3)$. This includes diagonals and odd moments. All mixed test moments converge along every weakly convergent subsequence. The separated lattice conclusions \eqref{eq:defect} and \eqref{eq:rawdiff} hold on $\mathcal N$.

For free Potts let $M_n=B_n^{-1}\max_C|C\cap Q_n|$ with clusters taken in the whole lattice. Condition \eqref{eq:endpointbox} is equivalent, up to constants, to
\begin{equation}\label{eq:maxlimsup}
 \limsup_{n\to\infty,\ n\in\mathcal N}\|M_n\|_p\le C' p
 \quad\text{for every even integer }p\ge2 .
\end{equation}
When both upper limits are replaced by suprema over $\mathcal N$, the two resulting conditions are equivalent to
\begin{equation}\label{eq:potts-expmax}
 \sup_{n\in\mathcal N}\E\exp(aM_n)<\infty\quad\text{for some }a>0 .
\end{equation}
\end{theorem}
\begin{proof}
Every monomial in the specified mark has nonnegative expectation, allowing repeated sites. For sphere spins this follows from the finite ferromagnetic expansion in Section~\ref{sec:gnsummable} and passage to the limit. For Potts a block of size $j\ge1$ in \eqref{eq:colour} contributes
\[
 \nu_j=\frac{1+(-1)^j(q-1)^{1-j}}{q}\ge0 .
\]
In particular $\nu_1=0$, but $\nu_3>0$ for $q>2$. For $|c_x|\le1$ on $Q_n$, expand the $m$th power of the sum times the $m$th power of its conjugate. Termwise absolute values give
\[
 \E\Big|\sum_{x\in Q_n} c_x Z_x\Big|^{2m}\le\E\Big(\sum_{x\in Q_n} Z_x\Big)^{2m} .
\]
All sphere components have the same law by internal symmetry. For Potts each process $Y(a)\cdot S_x$ has the law of the chosen mark and
\[
 S_x^j=\frac{q-1}{q}\sum_{a=1}^q Y(a)^j\big(Y(a)\cdot S_x\big).
\]
Thus the triangle inequality suffices for each component. For fixed $A\ge1$, partition $Q_{\lceil An\rceil}$ into a bounded number of pieces contained in translates of $Q_n$, extending the coefficients of each piece by zero. Stationarity and \eqref{eq:endpointbox} give, with $C_A$ independent of the even order $p$,
\begin{equation}\label{eq:endpointweighted}
 \limsup_{n\to\infty,\ n\in\mathcal N}
 \sup_{\substack{\|c\|_\infty\le1\\\supp c\subset Q_{\lceil An\rceil}}}
 \left\| B_n^{-1}\sum_x c_x S_x^j\right\|_p\le C_A p.
\end{equation}
Only scales in $\mathcal N$ are used. Rounding up to even orders and absorbing finitely many exceptions for each order gives \eqref{eq:fixed} on $\mathcal N$ with order-dependent constants.

\paragraph{Passage to the field.}
Both laws are stationary and cubically invariant with $g\ge0$. For each model the joint spin law is reflection positive at all the required site planes and axial bond planes by Proposition~\ref{prop:oblique} and Section~\ref{sec:potts}, respectively. The second-moment argument of Section~\ref{sec:transfer} gives tightness and passes the symmetries and site reflection inequalities to each limit $X$. For a nonnegative test $f$ equal to one on $[-2,2]^3$, the terms with $x\in Q_n$ and $y-x\in Q_n$ give $\E|\Phi_n(f)|^2\ge |Q_n|/n^3$. By \eqref{eq:fixed} at order $2k$, every fixed product of $k$ test evaluations is bounded in $L^2$ uniformly on $\mathcal N$. Its expectation therefore converges along any subsequence with limit $X$. In particular $\E|X(f)|^2\ge 8$ for the test above.

For $\supp f\subset[-A,A]^3$ and $p\ge2$, apply \eqref{eq:endpointweighted} at the fixed order $p'=2\lceil p/2\rceil$ to obtain
\[
 \|X_j(f)\|_p\le\|X_j(f)\|_{p'}\le C_A p'\|f\|_\infty\le 2C_Ap\|f\|_\infty .
\]
This uses the upper limit at each order separately. In particular, for each box $K$ the polarization in Lemma~\ref{lem:sparse} gives
\[
 A_{j,r,J}(K)\le \frac{2L_K(rJ)}{(J!)^{1/J}}\le C_K r
\]
for every even $J$ in the limit field. Theorem~\ref{thm:intro} now applies, including the one-center argument of Section~\ref{sec:odd} for odd orders and the collision argument of Section~\ref{sec:contact}. Section~\ref{sec:raw} uses \eqref{eq:fixed}, the lattice reflection inequalities and the identification of the limiting moments to give \eqref{eq:defect} and \eqref{eq:rawdiff}.

\paragraph{The largest Potts cluster.}
Given the bonds, select a maximizer using only the bonds. With probability $1/q$ it has colour one. Jensen's inequality over the remaining independent colours then gives $\|U_n/B_n\|_p\ge q^{-1/p}\|M_n\|_p$.

Conversely, set $W_C=|C\cap Q_n|/B_n$ and $S_j=\E\sum_C W_C^j$ as in Proposition~\ref{prop:largest}. The row-sum estimate gives $S_2\le |Q_n|\chi_{2n}/B_n^2\le C_0$. Fix an even $p$. By \eqref{eq:maxlimsup}, for all sufficiently large $n\in\mathcal N$ depending on $p$, we have $\|M_n\|_j\le 2(C'+1)j$ simultaneously for integers $1\le j\le p$, rounding up to even orders. By \eqref{eq:singledelete},
\[
 S_j\le\E M_n^j+C_0\E M_n^{j-2}\le(C_1j)^j\qquad(3\le j\le p),
\]
with $C_1$ independent of $p$ and large enough to cover $j=2$ as well. In the conditional expansion each block of size $j$ contributes $\nu_j W_C^j$. Keep all sizes $j\ge2$, including odd sizes. Using $\nu_j\le1$ and \eqref{eq:deletion} for distinct clusters as in Proposition~\ref{prop:largest} gives
\[
 \frac{\E|U_n/B_n|^p}{p!}
 \le [z^p]\exp\left(\sum_{j=2}^p S_j\frac{z^j}{j!}\right)
 \le z_0^{-p}\exp\left(\sum_{j=2}^p 2^{-j}\right),
 \qquad z_0=(2e C_1)^{-1} .
\]
The last bound uses nonnegative coefficients and $j!\ge(j/e)^j$. Taking $p$th roots and then the upper limit gives \eqref{eq:endpointbox} since $(p!)^{1/p}\le p$.

The argument works also with suprema. In that case the linear bound for $\|M_n\|_p$, extended to odd orders by rounding up, permits summation of the exponential series at small $a>0$. Conversely use $x^p\le p!a^{-p}e^{ax}$ for $x\ge0$.
\end{proof}

\begin{corollary}[A single local field strength]\label{cor:tilt}
Let $m_n(t)=\E[U_n e^{tU_n}]/\E[e^{tU_n}]$. For either mark, the uniform version of \eqref{eq:endpointbox} is equivalent to the existence of $a>0$ such that
\[
 \sup_{n\in\mathcal N} B_n^{-1}m_n(a/B_n)<\infty .
\]
\end{corollary}
\begin{proof}
Set $L_n(t)=\log\E e^{tU_n/B_n}$, so $L_n'(a)=B_n^{-1}m_n(a/B_n)$. Centering and convexity give $0\le L_n(a)\le aL_n'(a)$. Nonnegativity of all odd moments of $U_n$ gives $L_n(-a)\le L_n(a)$ by comparing the exponential series. Thus $\E e^{a|U_n|/B_n}\le 2e^{L_n(a)}$, which gives the uniform linear moment bound. Conversely that bound gives $\sup_{n\in\mathcal N}L_n(2a)<\infty$ for some small $a>0$, and $aL_n'(a)\le L_n(2a)-L_n(a)$. All derivatives are of finite-box generating functions in the chosen infinite-volume state.
\end{proof}

\section{A criterion using one block magnetization}\label{sec:boxes}

Some models allow good bounds for sums on cubes without a uniform estimate for arbitrary $\ell^2$ weights. We give a version of the reflection argument adapted to these sums. Write $B_L=(L^3\chi_L)^{1/2}$. In this section $D$ denotes any translate of $\{0,\ldots,L-1\}^3$ with $L$ a power of two. Put $D^+=D+Q_L$ and $\mathcal G_D=\sigma(S_x:x\notin D^+)$. Take a fixed scalar mark $Z_x=v\cdot S_x$ with $|v|=1$ and put
\[
 U_D=\sum_{x\in D} Z_x,\qquad T_D=|U_D|/B_L.
\]
The conditioning below leaves a buffer of width $L$ around $D$.

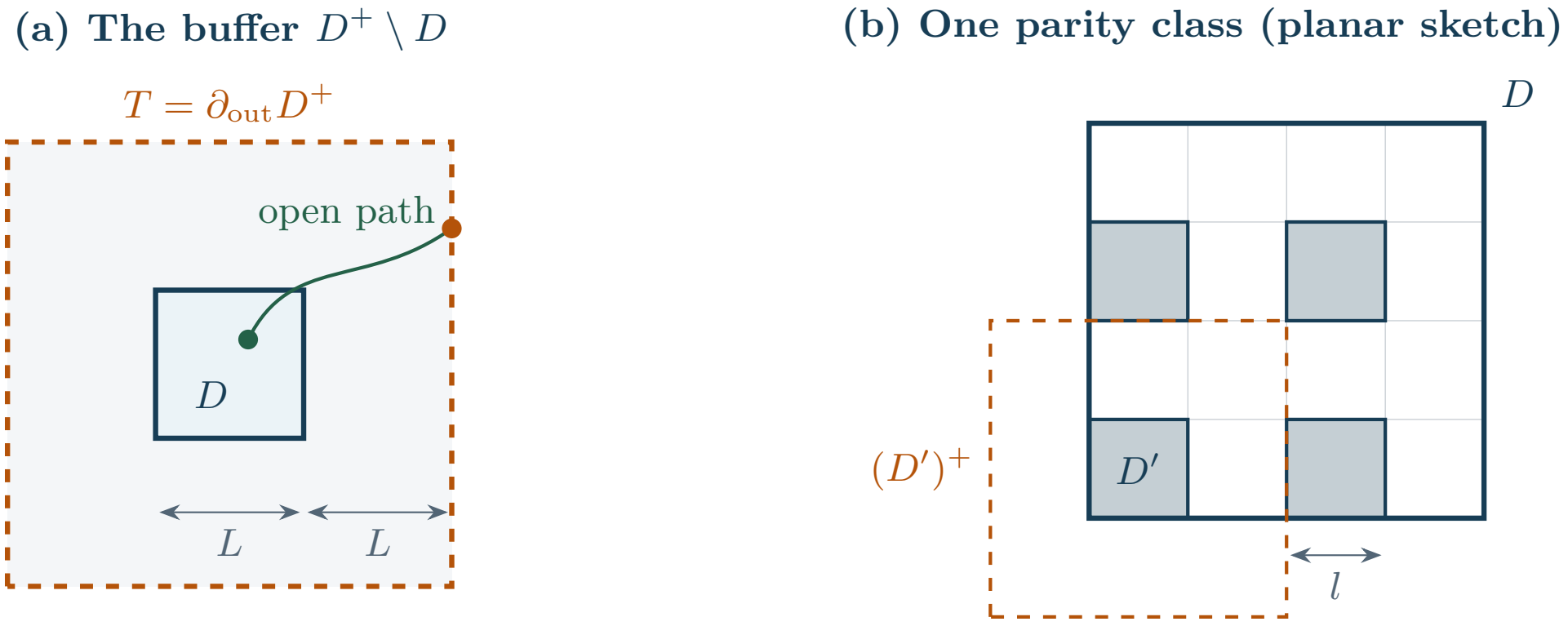
\begin{figure}[tbp]
\centering
\begin{minipage}[t]{0.49\textwidth}
\centering
\panel{(a) The buffer $D^+\setminus D$}
\begin{tikzpicture}[x=1mm, y=1mm]
  \fill[slatelight] (-18,-18) rectangle (18,18);
  \draw[accent, very thick, dashed] (-18,-18) rectangle (18,18);
  \node[accent, above] at (0,18.3) {$T=\partial_{\rm out}D^+$};
  \fill[inklight, draw=ink, very thick] (-6,-6) rectangle (6,6);
  \node[ink] at (-1.5,-2.5) {$D$};
  \draw[<->, slate] (6.3,-12) -- (17.7,-12) node[midway, below, text=slate] {$L$};
  \draw[<->, slate] (-5.7,-12) -- (5.7,-12) node[midway, below, text=slate] {$L$};
  \fill[sage] (1.5,2) circle (0.8);
  \draw[sage, thick] (1.5,2) .. controls (5,9) and (11,6) .. (18,11);
  \fill[accent] (18,11) circle (0.8);
  \node[sage, anchor=south] at (9.5,9.5) {open path};
\end{tikzpicture}
\end{minipage}\hfill
\begin{minipage}[t]{0.49\textwidth}
\centering
\panel{(b) One parity class (planar sketch)}
\begin{tikzpicture}[x=1mm, y=1mm]
  \def\s{8}
  \draw[slate!40, very thin] (0,0) grid[step=\s] (4*\s,4*\s);
  \foreach \i/\j in {0/0, 2/0, 0/2, 2/2}
    \fill[ink!25, draw=ink, thick] (\i*\s,\j*\s) rectangle ({(\i+1)*\s},{(\j+1)*\s});
  \draw[ink, very thick] (0,0) rectangle (4*\s,4*\s);
  \node[ink, anchor=south west] at (4*\s,4*\s) {$D$};
  \draw[accent, thick, dashed] (-\s,-\s) rectangle (2*\s,2*\s);
  \node[ink] at (0.5*\s,0.5*\s) {$D'$};
  \node[accent, anchor=east] at (-\s,0.5*\s) {$(D')^+$};
  \draw[<->, slate] (2*\s+0.3,-3) -- (3*\s-0.3,-3) node[midway, below, text=slate] {$l$};
\end{tikzpicture}
\end{minipage}
\caption{\textbf{Buffer and parity decoupling (Lemma~\ref{lem:quantile} and Proposition~\ref{prop:arm}).}
(a) Conditioning on $\mathcal G_D$, the spins outside $D^+=D+Q_L$, leaves a buffer of width $L$ around the cube $D$. For free Potts spins the clusters that reach the outer boundary $T$ of $D^+$ are dominated by the wired law, so their contribution to $\E[|U_D|\mid\mathcal G_D]$ is at most $L^3\alpha(L)$. The unexplored remainder keeps the free law and contributes at most $B_L/\sqrt{q-1}$.
(b) The cube $D$ is tiled by $b^3$ children of side $l=L/b$, which are grouped by the parities of their indices (shown in two dimensions). The enlarged buffer $(D')^+$ of a child $D'$ contains no other child of the same class, and successive conditioning within the class gives the recursion \eqref{eq:quantilerec}.}
\label{fig:buffer}
\end{figure}

\begin{lemma}[One conditional quantile]\label{lem:quantile}
Assume $g\ge0$ and $|S_x|=1$. The following three conditions are equivalent, with uniform constants for all the cubes just described.
\begin{enumerate}[label=(\roman*)]
\item For some finite $K$, $\PP(T_D>K\mid\mathcal G_D)\le 2^{-68}$ almost surely.
\item $\E[T_D\mid\mathcal G_D]\le C$ almost surely.
\item For some $c>0$, $\E[\exp(cT_D^2)\mid\mathcal G_D]\le C$ almost surely.
\end{enumerate}
\end{lemma}
\begin{proof}
Only (i) to (iii) needs proof. For $s\ge0$ let $F_L(s)$ be the supremum over $D$ of the essential supremum of $\E[\exp(sT_D)\mid\mathcal G_D]$. It is finite since $T_D\le L^{3/2}$. For a power of two $2\le b\le L$ tile $D$ by $b^3$ cubes of side $l=L/b$. Split the indices according to their three parities. In each of the eight classes each child lies entirely outside the enlarged cubes of the other children in that class. Moreover $\mathcal G_D\subset\mathcal G_{D'}$ for every child $D'$. Convexity across classes and successive conditioning within a class give
\begin{equation}\label{eq:quantilerec}
 F_L(s)\le F_l(8s b^{-3/2})^{b^3/8} .
\end{equation}
Indeed $T_D\le (B_l/B_L)\sum_{D'}T_{D'}$ and $B_l/B_L\le b^{-3/2}$. Each time a factor is removed by conditioning on $\mathcal G_{D'}$, all other factors of the class are measurable there.

Take $s_0>0$ so small that $e^{s_0K}\le3/2$ and $F_L(s_0)\le2$ for $L<8$. By (i), conditional Cauchy--Schwarz and \eqref{eq:quantilerec} with $b=8$,
\[
 F_L(s_0)\le 3/2+2^{-34}F_L(2s_0)^{1/2}
 \le 3/2+2^{-34}F_{L/8}(16s_0/8^{3/2})^{32} .
\]
Since $16<8^{3/2}$, induction gives $F_L(s_0)\le2$. For $s\ge s_0$ take the least dyadic $b\ge(8s/s_0)^{2/3}$. If $b\le L$, \eqref{eq:quantilerec} gives $\log F_L(s)\le (b^3/8)\log 2\le C s^2$. Otherwise $sT_D\le s b^{3/2}\le C s^2$. The resulting conditional Gaussian tail by exponential Markov, integrated with a smaller exponent, proves (iii) (see Figure~\ref{fig:buffer} for the buffer and parity decoupling geometry).
\end{proof}

\begin{proposition}[Unweighted cubes]\label{prop:cubes}
Take either a zero-field ferromagnetic sphere limit as specified in Section~\ref{sec:oblique}, in any finite spin dimension, or a free integer Potts state. Use $v=e_1$ in the first case and $v=Y(1)$ in the second. Assume that for some fixed $0\le\gamma\le1$,
\begin{equation}\label{eq:unweighted}
 \|U_D\|_p\le C p^\gamma B_L\qquad (p\ge2)
\end{equation}
for all dyadic side lengths. Then all moment, field-law and separated lattice conclusions of Proposition~\ref{prop:transfer} hold. In particular any condition of Lemma~\ref{lem:quantile} suffices.
\end{proposition}
\begin{proof}
Enclose $Q_n$ in a dyadic cube of side $2n+1\le L<2(2n+1)$. The single-mark monomial positivity from Theorem~\ref{thm:endpoint} bounds its even moment on the smaller cube by that on the larger cube. The fixed-factor comparison in Section~\ref{sec:transfer} gives $B_L\le C B_n$. Apply Theorem~\ref{thm:endpoint}. Lemma~\ref{lem:quantile} gives \eqref{eq:unweighted} with $\gamma=1/2$ by integration of the Gaussian tail.
\end{proof}

\subsection{Two auxiliary spins and a uniform external field}
We give two tests for the weighted bound. They apply to both classes in Proposition~\ref{prop:cubes}. In the Potts case the two auxiliary spins below are continuous unit vectors in the simplex span when $q>2$.

\begin{proposition}[A two-point formulation]\label{prop:probes}
Write $d=N$ for sphere spins and $d=q-1$ for Potts spins. Fix $A\ge1$. For each nonzero $w\ge0$ supported in $Q_{\lceil An\rceil}$ put $M=\sum_x w_x S_x$ and $B=\sqrt{\chi_n}\|w\|_2$. Augment the law by two independent reference spins $U,V$ uniform on $\mathbb S^{d-1}$ and reweight the product of the three laws by
\[
 \exp\big(a(U+V)\cdot M/B\big) .
\]
Then \eqref{eq:blockbound} for this $A$ is equivalent to the existence of $a,\eta>0$ such that $\E_{\rm aug}(U\cdot V)\le 1-\eta$ uniformly in $n,w$. The augmented expectation includes the change in the marginal law of the original spins.
\end{proposition}
\begin{proof}
Let $T=|M|/B$ and $Z_d(t)=\int e^{ts^1}\dd\omega_d(s)$. Given the original spins, the two auxiliary means are both $u_d(aT)M/|M|$, taken as zero when $M=0$. Hence
\begin{equation}\label{eq:probes}
 1-\E_{\rm aug}(U\cdot V)=
 \frac{\E[Z_d(aT)^2(1-u_d(aT)^2)]}{\E Z_d(aT)^2} .
\end{equation}
If the left side is at least $\eta$, take $R$ so large that $1-u_d(R)^2\le\eta/2$. Splitting the numerator at $aT=R$ gives $\E Z_d(aT)^2\le 2 Z_d(R)^2/\eta$. A cap of positive measure gives $Z_d(t)\ge c_d e^{t/2}$ for $t\ge0$. Thus $T$ has a uniform exponential moment. Splitting signed coefficients into their positive and negative parts proves \eqref{eq:blockbound}. Conversely that bound gives $\|T\|_p\le d C_A p$, so the denominator is uniformly bounded for sufficiently small fixed $a>0$ by the exponential series. The second moment puts probability at least $1/2$ on some fixed interval $[0,R']$, where the integrand of the numerator has a strictly positive minimum.
\end{proof}

\begin{proposition}[A pressure criterion]\label{prop:pressure}
For the mark $Z_x=v\cdot S_x$ in Proposition~\ref{prop:cubes}, let $P(t)$ be the limiting log partition function per site in uniform field $t v$ minus its zero-field value. If, for some $b>0$,
\begin{equation}\label{eq:pressure}
 \sup_{n\ge1} n^3 P(b/B_n)<\infty,
\end{equation}
then \eqref{eq:blockbound} holds with $\sqrt p$ in place of $p$. It suffices to check dyadic $n$.
\end{proposition}
\begin{proof}
For any finite real profile $t_x$ we first show
\begin{equation}\label{eq:chesspressure}
 \log\E\exp\Big(\sum_x t_x Z_x\Big)\le\sum_x P(t_x).
\end{equation}
On an even periodic cube $\Lambda$, denote the log moment on the left by $F_\Lambda(t)$. Maximize $F_\Lambda(t)-|\Lambda|^{-1}\sum_x F_\Lambda(t_x\one)$ over profiles taking values in a fixed finite set. Choose a maximizer with the fewest unequal adjacent values. If an unequal edge exists, reflect both halves separately across the bond cut meeting it. Bond reflection positivity and Cauchy--Schwarz bound $F_\Lambda(t)$ by the average of the two reflected values. The subtracted term is unchanged on average. Both copies are therefore maximizers, yet one has fewer unequal edges, a contradiction. Constant profiles give zero. This proves the periodic estimate.

In the given infinite-volume law enclose the support in a cube. By axial bond reflection positivity the square of the exponential expectation is bounded by the expectation for the doubled profile, reflected across an exterior bond plane. Double along all three axes $l$ times to obtain $8^l$ copies in a larger cube. The Gibbs specification allows replacement of its exterior interactions by periodic bonds at a cost in the log expectation bounded by a constant times the surface area, since only boundary interactions change in the numerator and denominator. Apply the periodic estimate and divide by $8^l$. The surface error tends to zero. The uniform pressure limit exists by tiling large cubes with smaller ones and bounding the cost of the intervening bonds by their number. This proves \eqref{eq:chesspressure} for the selected law.

By the nonnegative mark moments on periodic cubes, $P(-t)\le P(t)$ and $P$ is nondecreasing for $t\ge0$. Put $h_n=b/B_n$. Monotonicity extends the dyadic hypothesis to every $n$. For $|t|\le h_n$, $P(t)\le Cn^{-3}$. For $h_{m+1}\le |t|\le h_m$ with $m<n$,
\[
 P(t)\le C m^{-3}\le 8C b^{-2}\chi_{m+1}t^2\le 8C b^{-2}\chi_n t^2.
\]
For $|t|>h_1$ use $P(t)\le |t|$. Taking $t_x=t c_x$ on the support in \eqref{eq:blockbound} bounds the log moment by $C_A+C't^2\chi_n\|c\|_2^2$. Exponential Markov for both signs gives the claimed estimate, first for the mark and then for all components by internal symmetries and linear combinations.
\end{proof}

The scale in \eqref{eq:pressure} also gives a lower bound, with $h_n=b/B_n$ and $d$ as in Proposition~\ref{prop:probes}. Apply \eqref{eq:chesspressure} to $h_n\one_{Q_{2n}}$ and keep the constant and quadratic terms of the exponential, using nonnegative mark moments and the second-moment lower bound of Section~\ref{sec:transfer}. This gives $|Q_{2n}|P(h_n)\ge \log(1+h_n^2|Q_n|\chi_n/(2d))$. The matching upper bound remains a model input. In particular \eqref{eq:pressure} fails if $a_n\to0$ and $P'(0+)>0$.

\subsection{A one-arm estimate at each scale}\label{sec:wired}
Let $\alpha(r)$ be the probability in the wired box $Q_r$ of connection from its center to the inner vertex boundary. It is nonincreasing by domain comparison. Put $\Lambda_n=1\vee\max_{1\le r\le n}r^{3/2}\alpha(r)$.

\begin{proposition}[Wired boundary and free block]\label{prop:arm}
For the free Potts state at finite inverse temperature, the three conditions in Lemma~\ref{lem:quantile} with $v=Y(1)$ are equivalent to
\begin{equation}\label{eq:arm}
 r^3\alpha(r)^2\le C\chi_r\qquad(r\ge1).
\end{equation}
Each gives all conclusions of Proposition~\ref{prop:cubes}.
\end{proposition}
\begin{proof}
Let $T$ be the outer vertex boundary of $D^+$. Given the spins off $D^+$, the spin specification retains the bonds inside $D^+$ and those from $D^+$ to $T$, with the colours on $T$ prescribed. In the bond expansion each cluster missing $T$ has weight $q$, and each cluster meeting $T$ has weight one if the prescribed colours agree and zero otherwise. The conditional probability to open an edge is zero for a conflict. Otherwise it is the usual FK probability computed with $T$ wired, since the change in the number of free clusters is the same. Increasing the comparison configuration can only raise the latter probability. Coupled single-edge updates thus give domination by the fully wired law.

Let $H$ count the sites in $D$ joined to $T$ by open paths. For each $x\in D$, such a path from $x$ first reaches the boundary of $x+Q_L\subset D^+$. Wired comparison gives $\E[H\mid\mathcal G_D]\le L^3\alpha(L)$. Reveal the clusters meeting $T$ and all their incident bonds. The cut edges are closed, so the remaining graph has the free law with independent uniform cluster colours. By free domain comparison and \eqref{eq:colour}, the remaining contribution to $U_D$ has conditional second moment at most
\[
 \frac{1}{q-1}\sum_{x,y\in D}g(y-x)\le \frac{B_L^2}{q-1}.
\]
The explored contribution has modulus at most $H$. Thus $\E[|U_D|\mid\mathcal G_D]\le L^3\alpha(L)+B_L/\sqrt{q-1}$, giving (ii) under \eqref{eq:arm}.

Conversely, $E=\{\sigma_T\equiv1\}\in\mathcal G_D$ has positive probability at finite inverse temperature. Given $E$, the boundary $T$ is wired and $\E[U_D\mid E]=\E[H\mid E]$. For $x\in D$, a path from $x$ to the boundary of $x+Q_{4L}$ must first hit $T$. The induced boundary partition there is dominated by full wiring of $T$. Hence (ii) gives $L^3\alpha(4L)\le C B_L$. For $r\ge4$ take the dyadic $L$ with $4L\le r<8L$. Then $r^3\alpha(r)^2\le 8^3 C^2\chi_L\le 8^3 C^2\chi_r$. The smaller radii cost a constant.
\end{proof}

The bound $\sum_{r=1}^n r^2\alpha(r)^2\le C\chi_n$ implies \eqref{eq:arm} by summing from $\lceil n/2\rceil$ to $n$. In turn \eqref{eq:arm} gives $\Lambda_n^2\le C'\chi_n$ by monotonicity of $\chi_n$. The weighted argument below only needs this last bound at the selected scales.

\begin{proposition}[Weighted masses from wired arms]\label{prop:armweights}
For $w\ge0$ supported in $Q_n$, let $W_C=\sum_{x\in C}w_x$. In finite volume clusters include the identifications prescribed by the boundary partition. Uniformly in the FK boundary partition on $Q_{2n}$, or for the full-lattice free law, for $p\ge4$ one has
\begin{equation}\label{eq:armweights}
 \left(\E\sum_C W_C^p\right)^{1/p}\le C p\,\Lambda_n\|w\|_2 .
\end{equation}
For indicator weights the factor $p$ can be replaced by $\sqrt p$. The corresponding bounds for the maximum hold for $p\ge2$. Consequently $\Lambda_n^2\le C\chi_n$ along any sequence suffices for \eqref{eq:large} on that sequence and for all conclusions of Proposition~\ref{prop:transfer} in the free spin law.
\end{proposition}
\begin{proof}
Fix $n$ and put $L_*=\Lambda_n$ and $b_r=L_* r^{3/2}$. For $S\subset Q_r$ let $D_r(S)$ count its sites reaching $\partial Q_{2r}$ inside $Q_{2r}$ under wired boundary conditions, and put $D_r=D_r(Q_r)$. We use only $1\le r\le n$.

\emph{An exponential moment.} We first prove $\E\exp(c D_r/b_r)\le C$. Indeed $\E D_r\le |Q_r|\alpha(r)\le 27 b_r$. The argument of Lemma~\ref{lem:quantile} applies with the following changes. Fix a large integer $h$ and let $l=\lfloor r/h\rfloor$ for $r\ge2h$. Cover $Q_r$ by translates of $Q_l$ centered on $l\Z^3$ meeting it. The enlarged boxes of radius $2l$ are inside $Q_{2r}$. There are at most $C_0 h^3$ boxes and $J=6^3$ classes by grid indices modulo six. In each class the enlarged boxes are disjoint. Every counted point reaches the boundary of its enlarged box. Conditional on edges outside a given enlarged box, its internal edges are dominated by the wired law. This gives a product upper bound within each class for increasing nonnegative functions of the internal edges, by successive conditioning. Thus for $F_r(s)=\E\exp(sD_r/b_r)$ we have
\[
 F_r(s)\le F_l(Js h^{-3/2})^{C_0 h^3} .
\]
Fix $h$ with $2J h^{-3/2}\le1$. Choose $K$ so large that $(27/K)^{1/2}2^{C_0 h^3/2}\le1/2$. Then fix $s_0>0$ with $e^{Ks_0}\le3/2$ and $F_r(s_0)\le2$ for $r<2h$, possible since $L_*\ge1$. Splitting at $D_r/b_r=K$ and using Cauchy--Schwarz on the tail as above proves $F_r(s_0)\le2$ by induction.

\emph{Density of a subset.} For some absolute $c>0$ we claim
\begin{equation}\label{eq:armdensity}
 \E\big[\exp(cD_r(S)/b_r)-1\big]\le C |S|/r^3 .
\end{equation}
For $r\ge32$ take $a=\lfloor r/4\rfloor$, $V=Q_{r+a}$ and $U=Q_{\lfloor3r/2\rfloor}$. For each $v\in Q_a$, $S+v\subset V\subset U\subset Q_{2r}+v$. Translate the original box and set by $v$, then dominate the count by connections to $\partial U$ in the same wired reference box $U$ for every translate. Write $I_y$ for these indicators and $H=\sum_{y\in V} I_y$. For any increasing convex $f$ with $f(0)=0$,
\[
 \E f(D_r(S))\le |Q_a|^{-1}\sum_{v\in Q_a}\E_U^{\rm w} f\left(\sum_{y\in S+v} I_y\right)
 \le \frac{|S|}{|Q_a|}\E_U^{\rm w}f(H).
\]
Indeed $f(t)\le t f(H)/H$ for $0\le t\le H$ when $H>0$, and each $y$ occurs at most $|S|$ times. Cover $V$ by a bounded number of boxes of radius $\lfloor r/32\rfloor$ with their doubles in $U$. The preceding exponential moment and convexity give $\E_U^{\rm w}\exp(cH/b_r)\le C$ with a smaller $c$. This proves \eqref{eq:armdensity}, the bounded radii being immediate.

\emph{A scale chosen from cardinality.} Write $m=|S|>0$. For $p\ge2$ we have
\begin{equation}\label{eq:armset}
 \|D_r(S)\|_p\le C\sqrt p\, L_*\sqrt m\min\{1,(m/r^3)^{1/(4p)}\} .
\end{equation}
First omit the minimum. For $m\le128^3p$ use the bound $m$. Otherwise choose $l=\lfloor(m/p)^{1/3}/32\rfloor$. Then $l^3\asymp m/p$ and $l\le 3r/32$. Use the same grid and colouring, assigning each point to one covering box to obtain disjoint subsets $S_i$. By conditional domination within classes, convexity across classes and \eqref{eq:armdensity},
\[
 \E e^{cD_r(S)/(Jb_l)}\le J^{-1}\sum_g\prod_{i\in g}(1+C|S_i|/l^3)\le e^{C'p} .
\]
The bound $t^p\le(p/e)^p e^t$ for $t\ge0$ gives $\|D_r(S)\|_p\le Cp b_l$. Interpolate the resulting $2p$ estimate with $\E D_r(S)\le L_* m/r^{3/2}$. The first moment has interpolation weight $1/(2p-1)$, proving \eqref{eq:armset}.

\emph{Diameters and ranks.} Group clusters by the maximum-norm diameter $d$ of their intersection with $Q_n$. Write $M_{p,j}(w)$ for the left side of \eqref{eq:armweights} restricted to $8r\le d<16r$, $r=2^j$, $j\ge0$. Thus $r\le n/4$. Intersect $Q_n$ with a grid of cubes of side $r$. Each nonempty piece $P_i$ lies in $x_i+Q_r$ for any $x_i\in P_i$, with $x_i+Q_{2r}$ strictly inside $Q_{2n}$. Each contributing cluster meets only a bounded number of cells. At each cell it meets, every one of its sites there reaches the boundary of the doubled box, since that box has diameter $4r$. This also holds for connections using exterior wiring. For $w=\one_S$, $m_i=|S\cap P_i|$ and $m=|S|>0$, apply convexity over the cells of each cluster and bound the sum of powers in one cell by the power of its total count. By wired comparison on each doubled box and \eqref{eq:armset},
\[
 M_{p,j}(\one_S)^p\le (C\sqrt p L_*)^p\sum_i m_i^{p/2}\min\{1,(m_i/r^3)^{1/4}\} .
\]
For $m\le r^3$ the sum is at most $m^{p/2}(m/r^3)^{1/4}$. For $m>r^3$ it is at most $m(r^3)^{p/2-1}$. Thus for $p\ge4$,
\[
 M_{p,j}(\one_S)\le C\sqrt p L_*\sqrt m\, h_p(3j-\log_2 m),\qquad
 h_p(t)=\min\{2^{-t/(4p)},2^{t/4}\} .
\]
Summing the $p$th powers gives the indicator claim since the translates of $h_p$ have uniformly bounded $\ell^p$ norms. The omitted clusters with $d<8$ contain at most $8^3$ sites of $Q_n$ each and contribute at most $8^3\|w\|_2$ in norm.

For general $w$, order its entries decreasingly as $w_i^*$ and pad by zeros. Set $a_k=2^{k/2}w_{2^k}^*$ for $k\ge0$ and zero otherwise. By the preceding rank block, $\sum_k a_k^2\le3\|w\|_2^2$. Bound the entries of ranks $2^k$ through $2^{k+1}-1$ by $w_{2^k}^*$. The preceding bound is nondecreasing in $m$, so it applies with $m=2^k$ even for an incomplete block. Minkowski in the joint measure of configurations and cluster counting yields
\[
 M_{p,j}(w)\le C\sqrt p L_* (a*h_p)(3j).
\]
For $s=2p/(p+2)$ we have $\|h_p\|_{\ell^s}\le C p^{1/s}\le C'\sqrt p$. Young's convolution inequality on $\Z$ gives \eqref{eq:armweights} by summing over $j$. Taking the fourth norm also controls the maximum for $2\le p<4$. Finally, partition $Q_{\lceil An\rceil}$ into a bounded number of pieces in translates of $Q_n$ and use subadditivity of the maximum. Proposition~\ref{prop:largest} now applies under the stated bound for $\Lambda_n$.
\end{proof}

\begin{remark}[Dependence on the boundary]
The scale factor in \eqref{eq:armweights} is necessary up to constants if all smaller boxes and all boundary conditions are included. More precisely, let $V_n$ be the supremum of $\|\max_C W_C\|_p/(p\|w\|_2)$ for $p\ge2$, nonzero $w\ge0$ supported in $Q_r$, $1\le r\le n$, and all boundary partitions on $Q_{2r}$. Then $V_n\asymp\Lambda_n$. For the lower bound, one point gives $V_n\ge1/2$. Under wired conditions all sites counted by $D_r$ belong to one cluster, and $\E D_r\ge |Q_r|\alpha(3r)$ by inclusion in the larger box centered at each site. Take $p=2$, $w=\one_{Q_r}$ and $r=\lfloor t/3\rfloor$ for $3\le t\le n$. The upper bound follows from Proposition~\ref{prop:armweights}.
\end{remark}

\subsection{Two separated boxes in the free Potts state}\label{sec:twobox}
We now test the unconditioned magnetization by applying a local field to two boxes. Throughout this subsection $q\ge2$ is an integer, $0\le\beta<\infty$, and $\E$ denotes the zero-field infinite-volume free Potts state. For a finite set $A$ put
\[
 Z_x^{(a)}=Y(a)\cdot S_x=\frac{q\one_{\sigma_x=a}-1}{q-1},\qquad
 U_A^{(a)}=\sum_{x\in A}Z_x^{(a)},\qquad U_A=U_A^{(1)}.
\]
For disjoint finite sets $A,B$ add two auxiliary vertices, both fixed to colour one. Join the first to every site of $A$ and the second to every site of $B$, with FK parameter $1-e^{-qh/(q-1)}$ on each added edge, $h\ge0$. Keep the outer boundary free as the underlying graphs exhaust $\Z^3$. Write $d_h(A,B)$ for the limiting probability that no open path joins the two vertices. Paths may leave $A\cup B$. We use the bond law of the augmented graph, which reweights the original bonds. The two vertices are identified only for computing cluster weights. Connectivity is tested before this identification.

\begin{lemma}[Splitting the field]\label{lem:twoboxsplit}
The disconnection probability is nonincreasing in $h$ and under enlargement of either set. It satisfies
\begin{align}
 d_h(A,B)&=\frac{\E\exp\big(h(U_A+U_B^{(2)})\big)}{\E\exp\big(h(U_A+U_B)\big)}>0,\label{eq:twoboxratio}\\
 \E e^{h(U_A+U_B)}&\le d_h(A,B)^{-1}\,\E e^{hU_A}\,\E e^{hU_B}.\label{eq:twoboxsplit}
\end{align}
\end{lemma}
\begin{proof}
Work first on a finite free graph. Since
\[
 e^{hZ_x^{(a)}}=e^{-h/(q-1)}\big[1+(e^{qh/(q-1)}-1)\one_{\sigma_x=a}\big],
\]
the two expectations in \eqref{eq:twoboxratio} are proportional, with the same factor, to the partition functions with prescribed colours $(1,2)$ and $(1,1)$. Passing from $(1,1)$ to $(1,2)$ removes exactly the bond configurations with a path between the auxiliary vertices. Every other configuration keeps its weight, with a factor $q$ for each cluster missing both vertices. This proves the ratio in finite volume.

With colours $(1,1)$ the FK law with the two vertices wired for counting clusters is increasing in the edge parameters. Introduce new edges at parameter zero. Since connection by actual open edges is increasing, this gives both monotonicities and an increasing coupling along the free exhaustion. Every finite path in the union occurs at a finite stage. The local spin expectations converge by Section~\ref{sec:potts}, so the ratio gives the stated infinite-volume probability.

For the numerator we prove the case of Schonmann's different-colour inequality \cite{Schonmann} needed here. For $R\subseteq A$ and $S\subseteq B$, condition on $\sigma_R\equiv1$ in the original finite graph. Reveal the union $V$ of the clusters meeting $R$ and all their incident bonds. If $V$ meets $S$, then $\sigma_S\equiv2$ is impossible. Otherwise all edges from $V$ to its complement are closed and the complement has free law. The probability of $\sigma_S\equiv2$ there is the expectation of $q^{-k_S}$, where $k_S$ counts the clusters meeting $S$. This function is increasing in the open edges, so free domain comparison gives $\PP(\sigma_S\equiv2\mid\sigma_R\equiv1)\le\PP(\sigma_S\equiv2)$. Expanding the brackets on both sets and using colour symmetry gives
\[
 \E e^{h(U_A+U_B^{(2)})}\le \E e^{hU_A}\,\E e^{hU_B}.
\]
Pass to the free limit and apply \eqref{eq:twoboxratio}.
\end{proof}

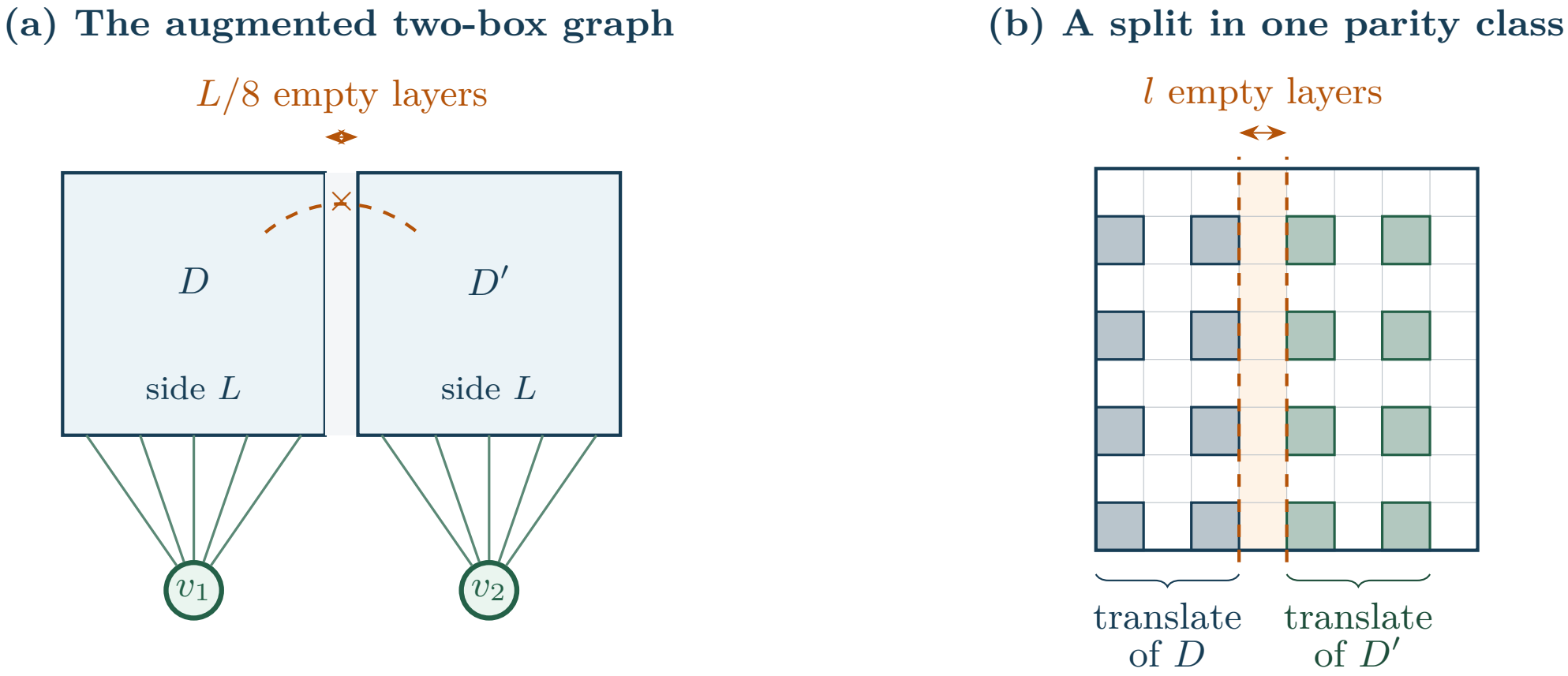
\begin{figure}[tbp]
\centering
\begin{minipage}[t]{0.52\textwidth}
\centering
\panel{(a) The augmented two-box graph}
\begin{tikzpicture}[x=1mm, y=1mm,
  aux/.style={circle, draw=sage, very thick, fill=sagelight, inner sep=1.2pt, text=sage}]
  \fill[inklight, draw=ink, thick] (0,0) rectangle (22,22);
  \fill[slatelight] (22,0) rectangle (24.75,22);
  \fill[inklight, draw=ink, thick] (24.75,0) rectangle (46.75,22);
  \node[ink] at (11,13) {$D$};
  \node[ink] at (35.75,13) {$D'$};
  \draw[<->, accent] (22,25) -- (24.75,25);
  \node[accent, above] at (23.4,25.5) {$L/8$ empty layers};
  \draw[accent, thick, dashed] (17,17) to[out=40, in=140] (29.75,17);
  \node[accent] at (23.4,19.6) {\footnotesize$\times$};
  \node[aux] (v1) at (11,-13) {$v_1$};
  \node[aux] (v2) at (35.75,-13) {$v_2$};
  \foreach \x in {2,6.5,11,15.5,20} \draw[sage!75, semithick] (v1) -- (\x,0);
  \foreach \x in {26.75,31.25,35.75,40.25,44.75} \draw[sage!75, semithick] (v2) -- (\x,0);
  \node[ink] at (11,4) {\scriptsize side $L$};
  \node[ink] at (35.75,4) {\scriptsize side $L$};
\end{tikzpicture}
\end{minipage}\hfill
\begin{minipage}[t]{0.46\textwidth}
\centering
\panel{(b) A split in one parity class}
\begin{tikzpicture}[x=1mm, y=1mm]
  \def\s{4}
  \fill[accentlight] (3*\s,0) rectangle (4*\s,8*\s);
  \draw[slate!40, very thin] (0,0) grid[step=\s] (8*\s,8*\s);
  \foreach \i in {0,2} \foreach \j in {0,2,4,6}
    \fill[ink!30, draw=ink, semithick] (\i*\s,\j*\s) rectangle ({(\i+1)*\s},{(\j+1)*\s});
  \foreach \i in {4,6} \foreach \j in {0,2,4,6}
    \fill[sage!35, draw=sage, semithick] (\i*\s,\j*\s) rectangle ({(\i+1)*\s},{(\j+1)*\s});
  \draw[ink, thick] (0,0) rectangle (8*\s,8*\s);
  \draw[accent, thick, dashed] (3*\s,-1) -- (3*\s,8*\s+1) (4*\s,-1) -- (4*\s,8*\s+1);
  \draw[<->, accent] (3*\s,8*\s+3) -- (4*\s,8*\s+3);
  \node[accent, above] at (3.5*\s,8*\s+3.5) {$l$ empty layers};
  \draw[decorate, decoration={brace, amplitude=3pt, mirror}, ink] (0,-2) -- (3*\s,-2)
    node[midway, below=3pt, text=ink, align=center] {translate\\[-2pt]of $D$};
  \draw[decorate, decoration={brace, amplitude=3pt, mirror}, sage!80!black] (4*\s,-2) -- (7*\s,-2)
    node[midway, below=3pt, text=sage!80!black, align=center] {translate\\[-2pt]of $D'$};
\end{tikzpicture}
\end{minipage}
\caption{\textbf{Two-box criterion (Theorem~\ref{thm:twobox}).}
(a) Two cubes $D,D'$ of side $L$, separated by $L/8$ empty layers, are joined to auxiliary vertices $v_1,v_2$ of colour one, with FK parameter $1-e^{-qh/(q-1)}$ on each added edge. Condition \eqref{eq:twobox} asks that $v_1$ and $v_2$ remain disconnected with probability at least $\delta$ at $h=t/B_L$. It is equivalent to the uniform exponential moment $\sup_L\E e^{aT_D}<\infty$.
(b) A planar slice of one parity class in the tiling of $D$ by $8^3$ cubes of side $l=L/8$. At each binary split the two groups are separated by at least $l$ empty layers and fit in translates of $D$ and $D'$, so Lemma~\ref{lem:twoboxsplit} costs a factor $d_h(D,D')^{-1}$. Each class has $4^3=64$ cubes and needs $63$ splits, which gives \eqref{eq:twoboxrec}.}
\label{fig:twobox}
\end{figure}

\begin{theorem}[Two-box criterion]\label{thm:twobox}
For each dyadic $L\ge1$ take $D=\{0,\ldots,L-1\}^3$. For $L\ge8$ put $D'=D+(L+L/8)e_1$, leaving $L/8$ empty layers. The following conditions are equivalent.
\begin{enumerate}[label=(\roman*)]
\item For some $t,\delta>0$,
\begin{equation}\label{eq:twobox}
 \inf_{L\ge8\ \mathrm{dyadic}} d_{t/B_L}(D,D')\ge\delta.
\end{equation}
\item For some $a>0$, $\sup_{L\ \mathrm{dyadic}}\E e^{aT_D}<\infty$, where $T_D=|U_D|/B_L$.
\item $\|U_D\|_p\le Cp B_L$ for all dyadic $L$ and all real $p\ge2$.
\end{enumerate}
These are also equivalent to \eqref{eq:potts-expmax} on all positive integer scales. Each gives all conclusions of Proposition~\ref{prop:cubes}.
\end{theorem}
\begin{proof}
Write $\Psi_L(s)=\E e^{sU_D/B_L}$. It is nondecreasing for $s\ge0$ by centering and convexity. Jensen's inequality bounds the numerator of \eqref{eq:twoboxratio} below by one. Cauchy--Schwarz and translation invariance bound the denominator above by $\Psi_L(2t)$ at $h=t/B_L$. Thus (ii) gives (i) with $t=a/2$. The equivalence of (ii) and (iii) follows from $x^p\le(p/e)^p e^x$ for $x\ge0$ and, conversely, the exponential series with $k!\ge(k/e)^k$ and $aeC<1$.

To prove (i) implies (ii), take $L\ge8$ and $l=L/8$. We claim that for every $s\ge0$,
\begin{equation}\label{eq:twoboxrec}
 \Psi_L(2s)\le d_{16s/B_L}(D,D')^{-63}\,\Psi_l(16s B_l/B_L)^{64}.
\end{equation}
Tile $D$ by $8^3$ cubes of side $l$ and group their grid indices by the three parities. If $A_1,\ldots,A_8$ are the unions in the eight classes, convexity gives
\[
 \Psi_L(2s)\le \frac18\sum_{i=1}^8\E e^{hU_{A_i}},\qquad h=16s/B_L.
\]
Within each class split the four indices in the first direction into two consecutive pairs, then into singletons. Repeat in each remaining direction. At each split the last layer $b$ of the first group and the first layer of the second differ by at least $l+1$ since the indices have the same parity. Enclose the groups in cubes of side $L$ with respective axial intervals $[b-L+1,b]$ and $[b+l+1,b+l+L]$, keeping the transverse intervals of $D$. These cubes are a common translate and coordinate permutation of the pair $D,D'$. By monotonicity and lattice symmetry, each application of \eqref{eq:twoboxsplit} costs at most $d_h(D,D')^{-1}$. Each class has $4^3=64$ leaves and hence $63$ splits. This proves \eqref{eq:twoboxrec}.

By \eqref{eq:colour}, $\E U_D^2\le B_L^2/(q-1)$, so $\PP(U_D>K B_L)\le K^{-2}$. Split at $U_D=K B_L$ and use Cauchy--Schwarz on the upper tail. By (i) and monotonicity in $h$, for $0\le16s\le t$,
\[
 \Psi_L(s)\le e^{sK}+K^{-1}\Psi_L(2s)^{1/2}
 \le e^{sK}+K^{-1}\delta^{-63/2}\Psi_l(16s B_l/B_L)^{32}.
\]
Choose $K$ so that $K^{-1}\delta^{-63/2}2^{32}\le1/2$, then $s>0$ so small that $16s\le t$, $e^{sK}\le3/2$ and $\Psi_L(s)\le2$ for $L<8$, using $T_D\le L^{3/2}$. Since $16B_l/B_L\le16/8^{3/2}<1$, induction gives $\Psi_L(s)\le2$ at every dyadic scale. All odd moments of $U_D$ are nonnegative by \eqref{eq:colour}, so $\Psi_L(-s)\le\Psi_L(s)$ and $\E e^{sT_D}\le4$.

By translation invariance (iii) is \eqref{eq:unweighted} with $\gamma=1$. The proof of Proposition~\ref{prop:cubes} encloses $Q_n$ in a dyadic cube with $B_L\le C B_n$, giving the uniform version of \eqref{eq:endpointbox}. Conversely, enclose $D$ in $Q_L$ and use the same monomial positivity at the next even order. Theorem~\ref{thm:endpoint} gives the equivalence with \eqref{eq:potts-expmax}, using suprema over all scales. See Figure~\ref{fig:twobox} for the augmented graph and the $8^3$ parity splitting.
\end{proof}

\begin{corollary}[Dependence on the field strength]\label{cor:twoboxgrowth}
The bound \eqref{eq:unweighted} for some $0\le\gamma<1$ is equivalent to the existence of finite $C,m>0$ such that
\begin{equation}\label{eq:twoboxgrowth}
 -\log d_{u/B_L}(D,D')\le C(1+u)^m
 \qquad(u\ge0,\ L\ge8\ \mathrm{dyadic}).
\end{equation}
\end{corollary}
\begin{proof}
Assume \eqref{eq:twoboxgrowth}. By Theorem~\ref{thm:twobox}, $f_L(s)=\log\Psi_L(s)$ is uniformly bounded on some $[0,s_0]$ with $s_0>0$. By \eqref{eq:twoboxrec} and $8B_{L/8}/B_L\le1/\sqrt8$,
\[
 f_L(s)\le63C(1+8s)^m+64 f_{L/8}(s/\sqrt8).
\]
For $r>\max\{4,m\}$ this gives $f_L(s)\le K s^r$ for $s\ge s_0$ by induction on $L$. For $L<8$ use $f_L(s)\le s L^{3/2}$. When $s/\sqrt8<s_0$ the last term is bounded, and otherwise the induction bound contributes $64\cdot8^{-r/2}K s^r$ with $64\cdot8^{-r/2}<1$. The first term divided by $s^r$ is bounded on $[s_0,\infty)$. Using $\E e^{sT_D}\le2\Psi_L(s)$ and $x^p\le(p/e)^p e^x$ at $s=s_0 p^{1/r}$ gives \eqref{eq:unweighted} with $\gamma=1-1/r$.

Conversely, if $\|T_D\|_p\le C p^\gamma$ with $\gamma<1$, increase $C$ to include $p=1$. For $u>0$ the $k$th term of $\E e^{2uT_D}$, $k\ge1$, is bounded by
\[
 (2eCu/k^{1-\gamma})^k\le 2^{-k}\exp\big(C' u^{1/(1-\gamma)}\big),
\]
by maximizing $x\log(4eCu/x^{1-\gamma})$ over $x>0$. Sum and use $-\log d_{u/B_L}(D,D')\le\log\Psi_L(2u)$ from the proof of Theorem~\ref{thm:twobox}.
\end{proof}

At criticality, Proposition~\ref{prop:infrared-input} below with $c=\one_D$, $e=Y(1)$ and $\langle c,Gc\rangle\le C L^5$ gives
\[
 0\le-\log d_{u/B_L}(D,D')\le\log\Psi_L(2u)\le C_q u^2 L^2/\chi_L .
\]
If \eqref{eq:twobox} fails, the infimum is zero for each $t=1/j$. Since each fixed pair has positive disconnection probability, we can choose strictly increasing dyadic sides $L_j$ with $d_{1/(j B_{L_j})}(D,D')\le e^{-j}$ for the corresponding pairs. Then $\chi_{L_j}/L_j^2\le C_q j^{-3}$ and, by monotonicity, $d_{u/B_{L_j}}(D,D')\to0$ for every fixed $u>0$. Establishing \eqref{eq:twobox} for general free critical Potts states with $q\ge3$ remains open.

\section{Scales with quadratic susceptibility growth}\label{sec:infrared}
\begin{proposition}[Gaussian domination at the susceptibility scale]
\label{prop:infrared-input}
For nearest-neighbour interactions consider either a zero-field sphere
state of any finite spin dimension obtained as a local limit of even periodic
cubes at $0<\beta<\infty$, with $a_n\to0$, or the free Potts state in
unit simplex coordinates $S_x=Y(\sigma_x)$ at $0<\beta\le\beta_c$ for integer $q\ge2$.
Set $J=\beta$ and $J=\beta(q-1)/q$, respectively.
Let $G$ be the Green kernel of $Lu(x)=\sum_{y\sim x}(u(x)-u(y))$.
For finitely supported real $c$, a unit vector $e$ and real $t$,
\begin{equation}\label{eq:infrared-input}
 \mathbb E\exp\!\left(t\sum_x c_x e\cdot S_x\right)
 \le \exp\!\left(\frac{t^2}{2J}\langle c,Gc\rangle\right).
\end{equation}
In particular $\chi_n\le C n^2$ and the free critical FK measure does
not percolate. On scales with $\chi_n\ge\delta n^2$, $\delta>0$, we have
$\|\sum_x c_x e\cdot S_x\|_p\le C_{A,\delta}\sqrt{p\chi_n}\,\|c\|_2$
for $p\ge2$ and $c$ supported in $Q_{\lceil An\rceil}$, $A\ge1$.
\end{proposition}
\begin{proof}
Both bond weights are proportional to $\exp(J S_x\cdot S_y)$ since
$\mathbf1_{a=b}=q^{-1}+(1-q^{-1})Y(a)\cdot Y(b)$ for unit simplex vertices.
Here is the bond-reflection argument of Fr\"ohlich, Simon and Spencer \cite{FSS}, with the constants for unordered bonds. On an even periodic cube, for vector shifts $h_x$ set
\[
 Z(h)=\int \exp\left(-\frac J2\sum_{\{x,y\}}|S_x-h_x-S_y+h_y|^2\right)\prod_x\dd\nu(S_x),
\]
with the appropriate single-site measure. After fixing one shift to zero there is a maximizer, since the spins are bounded and the graph connected. Choose one with the fewest edges of unequal shifts. Across a coordinate bond cut the crossing kernel $\exp(-J|u-v|^2/2)$ for $u=S_x-h_x$ and $v=S_y-h_y$ is positive definite by its expansion. Thus Cauchy--Schwarz bounds $Z(h)^2$ by the product of the two partition functions obtained by reflecting each half. Both copies are maximizers. If the cut meets an unequal edge, one copy has fewer unequal edges, since the crossing differences disappear and the interior counts double separately. Consequently $Z(h)\le Z(0)$.

For $\sum_x c_x=0$, take $h=(t/J)e L_{\rm tor}^{-1} c$ with the inverse on mean-zero functions. Expansion of the square and summation by parts give \eqref{eq:infrared-input} with the torus Green form.
The Fourier sums converge in every such periodic limit since
$|\widehat c(k)|^2/\lambda(k)$ is bounded near zero, where
$\lambda(k)=2\sum_{i=1}^3(1-\cos k_i)$.
For arbitrary $c$ supported in $Q_{\lceil An\rceil}$, splitting the Fourier
integral at $|k|=1/n$ and using Parseval gives
\[
 \langle c,Gc\rangle\le C\big(n^{-1}\|c\|_1^2+n^2\|c\|_2^2\big)
 \le C_A n^2\|c\|_2^2 .
\]

Whenever $a_n\to0$, put $u_R=\mathbf1_{Q_R}/|Q_R|$. The preceding bound
gives $\langle u_R,Gu_R\rangle=O(R^{-1})$, while
$\mathbb E|\sum_x u_R(x)S_x|^2\le\chi_{2R}/|Q_R|\to0$ by $g\ge0$
(from the sphere bond expansion or FK connectivity).
Apply the zero-sum estimate to $c-(\sum_x c_x)u_R$ and pass to the limit
by boundedness of the spins. This avoids the ergodicity assumption of
\cite[Cor.~2.5]{FSS}.

For Potts at $\beta<\beta_c$, the wired arm bound \cite[Thm.~1.2]{DRT}
gives summability and identifies the periodic limit with the free law.
Indeed, exploring the wired boundary cluster couples all induced boundary
conditions off that cluster, which misses any fixed support with probability
tending to one. Now let $\beta\uparrow\beta_c$. Each joint connection
probability in the free state is left continuous as the supremum of increasing
continuous finite free box probabilities. Inclusion--exclusion and independent
cluster colouring \cite{ES} therefore give the free critical spin law.

Taking moments yields $\|\sum_x c_x e\cdot S_x\|_p\le
C_A\sqrt{p/J}\,n\|c\|_2$ for $p\ge2$, proving the block assertion.
Summing the second moments over an orthonormal basis gives
$|Q_n|\chi_n\le\mathbb E|\sum_{Q_{2n}}S_x|^2\le C n^5$.
For Potts, FKG and uniqueness of the infinite cluster when present
\cite[Thm.~4.33(c)]{G} give $g(x)\ge\mathbb P^{\rm f}(0\leftrightarrow\infty)^2$,
so the latter probability vanishes.
\end{proof}

In the Potts case for $0<\beta\le\beta_c$, let $W_i$ be the decreasing FK cluster masses for finitely
supported weights $w\ge0$. Then $\|\sum_{i\le r}W_i\|_r\le
C_q\sqrt{r\langle w,Gw\rangle/J}$ for integers $r\ge2$. Indeed, given the
bonds the first $r$ contributing clusters all have colour one with
probability at least $q^{-r}$, counting only those present. Apply Jensen's
inequality to the remaining colours and use \eqref{eq:infrared-input}
with $e=Y(1)$ and $c=w$. At $\beta=0$ the spin block bound follows
directly from independence and $\chi_n=1$.

Thus Proposition~\ref{prop:transfer} applies to both classes on the indicated scales, using Proposition~\ref{prop:oblique} for sphere spins. For the latter, $a_n$ has a limit by Lemma~\ref{lem:regimes}. A positive limit gives a spatially constant field. In fact such a limit is forced whenever $\beta>N G(0,0)$ for even periodic cube limits, since \eqref{eq:infrared-input} with $c=\one_{\{0\}}$ and a sum over components would otherwise give $1\le N G(0,0)/\beta$. The infrared estimate alone gives no lower bound of order $n^2$ on $\chi_n$. This completes the stated Potts and infrared applications.

\section{Scope and open questions}\label{sec:scope}
The angular proof needs a single law that is reflection positive for all the planes used. A separate state for each normal would give incompatible real data on the overlapping angular intervals. We also distinguish a theorem about weak field limits from a comparison of individual lattice values. The latter needs the additional estimates of Section~\ref{sec:raw}. In the Potts application the remaining problem is to establish, or replace, a bound such as \eqref{eq:maxlimsup} when the free susceptibility diverges without percolation. For sphere spins with $N\ge5$ the missing estimate for general ferromagnetic limits is a uniform bound on block moments.

Even for the critical Ising field, rotation invariance holds separately on each subsequence. Comparing $\chi_{2n}/\chi_n$ and $\chi_{3n}/\chi_n$ along different subsequences is a separate problem about scales. Conformal covariance would require further identities beyond these ratios.

\paragraph{Preparation.} AI tools were used extensively in developing, checking and writing the proofs. The arguments presented here are analytic; unlike \cite{Qiu}, we do not pursue a formal verification in this manuscript.

\end{document}